\documentclass[11pt,reqno]{amsart}
\usepackage[T1]{fontenc}
\usepackage{lmodern,amsmath,amssymb,mathtools,booktabs,array}
\usepackage[letterpaper,left=1.04in,right=1.04in,top=1.05in,bottom=1.02in,headheight=14pt,headsep=18pt]{geometry}
\usepackage[expansion=false]{microtype}
\usepackage{needspace}
\usepackage{tikz}
\usetikzlibrary{arrows.meta,calc,positioning}
\definecolor{navy}{HTML}{173653}
\definecolor{sea}{HTML}{007975}
\definecolor{redink}{HTML}{B2384D}
\definecolor{blueink}{HTML}{2365AB}
\usepackage[colorlinks=true,linkcolor=blueink,citecolor=sea,urlcolor=blueink,bookmarksnumbered]{hyperref}
\hypersetup{pdftitle={Homotopy four-spheres I. Stein splittings and torus surgeries},pdfauthor={Selman Akbulut, Anar Akhmedov, B. Doug Park, Eylem Zeliha Yildiz}}
\newcommand{\Z}{\mathbb Z}
\newcommand{\Int}{\operatorname{int}}
\newcommand{\id}{\mathrm{id}}
\newtheorem{mainthm}{Theorem}

\newtheorem{theorem}{Theorem}[section]
\newtheorem{lemma}[theorem]{Lemma}
\newtheorem{proposition}[theorem]{Proposition}
\newtheorem{corollary}[theorem]{Corollary}
\theoremstyle{definition}
\newtheorem{example}[theorem]{Example}
\numberwithin{equation}{section}
\title[Homotopy four-spheres I]{Homotopy four-spheres I.\\ Stein splittings and torus surgeries}
\author[S. Akbulut]{Selman Akbulut}
\author[A. Akhmedov]{Anar Akhmedov}
\author[B. D. Park]{B. Doug Park}
\author[E. Z. Y{\i}ld{\i}z]{Eylem Zeliha Y{\i}ld{\i}z}
\date{December 18, 2026. Draft for discussion.}
\begin{document}
\begin{abstract}
For any finite list of oriented smooth homotopy four-spheres
$\Sigma_1,\ldots,\Sigma_r$, there exist pairwise absolutely exotic
contractible Stein domains $P,Q_1,\ldots,Q_r$ with common boundary
an irreducible integral homology three-sphere such that
$P\cup_g(-Q_j)\cong\Sigma_j$ for every orientation-preserving
boundary identification $g$. A contact representative of the
longitudinal twist on the figure-eight cork gives infinite families
of fillings on a single boundary, with a fixed contact structure
in each family. The sphere obtained by gluing can be prescribed
independently for every pair of distinct families.

A common exterior of eight tori gives a homotopy four-sphere
precisely when every filling has multiplicity one. Each such sphere
admits a handle decomposition with sixty-two two-handles.
Varying the two companion knots gives a two-parameter family.
If each of four specified longitudes bounds a framed compression
disk in the companion exterior, all members of the family are
diffeomorphic.

Near any embedded torus in a homotopy four-sphere, braids give
infinitely many triples of tori with pairwise nonisomorphic
exterior groups. Every proper sublink is isotopic to parallel
copies of the original torus. The exterior groups obstruct
simultaneous Lagrangian realization of the three components in
the punctured sphere with standard symplectic end.
\end{abstract}
\maketitle

\section{Introduction}

How much of the smooth structure of a homotopy four-sphere is
determined by the pieces of a decomposition and how much by
the gluing map? For a splitting along an integral homology
three-sphere, suitable contractible Stein pieces give the
same prescribed sphere for every orientation-preserving
boundary identification. For a decomposition along three-tori,
a single exterior gives a family of homotopy four-spheres by
varying the disk slopes. In the companion family, framed
compressions of the preferred longitudes give a sufficient
condition for the smooth type to remain unchanged.

\subsection{Splittings along an irreducible homology sphere}
Even in the standard $S^4$, a fixed contractible Stein domain
can have infinitely many smooth embeddings with pairwise
nondiffeomorphic complements. The first two theorems establish
corresponding results for every smooth homotopy four-sphere.

Let $P$ and $Q$ be compact contractible Stein domains with
diffeomorphic oriented boundaries. For an orientation-preserving
diffeomorphism $g\colon\partial P\to\partial Q$, let
\[
                   X_g(P,Q)=P\cup_g(-Q).
\]
The orientations of $P$ and $Q$ are the complex orientations,
and $-Q$ denotes $Q$ with the opposite orientation. The gluing
requires no compatibility between the induced contact structures.
The Seifert--van Kampen theorem and the Mayer--Vietoris sequence
imply that $X_g(P,Q)$ is a simply connected integral homology
four-sphere. The Hurewicz and Whitehead theorems give a homotopy
equivalence $X_g(P,Q)\simeq S^4$. By Freedman's theorem
\cite{Freedman}, $X_g(P,Q)$ is homeomorphic to $S^4$.

Two compact manifolds are \emph{absolutely exotic} if the
manifolds are homeomorphic but nondiffeomorphic even without
orientations or boundary markings. Akbulut and Matveyev
\cite{SteinAM} obtained both $S^4$ and a prescribed homotopy
four-sphere by varying the boundary identification between two
fixed contractible Stein domains. Akbulut, Akhmedov and
Y{\i}ld{\i}z \cite[Theorems~A--C]{SteinAAY} realized any finite
list of homotopy four-spheres by varying the identification
between two fixed absolutely exotic contractible Stein domains.
In Theorem~C of \cite{SteinAAY} the identifications are given
by powers of a single cyclic action.

Theorem~B of \cite{AAPY} prescribes an arbitrary finite rectangular
array of homotopy four-spheres by gluing contractible manifolds
from the corresponding rows and columns. Each entry is independent
of the orientation-compatible gluing map. For $S^4$,
Theorem~A$'$ of \cite{AAPY} gives infinitely many irreducible
splitting homology spheres of strictly increasing simplicial
volume.

Theorems~\ref{main:stein} and~\ref{main:uniform} combine the
Stein condition and pairwise absolute exoticity with irreducibility
of the common boundary and independence of the gluing map.
In Theorem~\ref{main:stein} the complementary filling $Q_j$
determines the sphere for a fixed $P$.

\begin{mainthm}\label{main:stein}
Let $\Sigma_1,\ldots,\Sigma_r$ be oriented smooth homotopy
four-spheres, with $r\ge1$. There are infinitely many pairwise
nonhomeomorphic irreducible integral homology three-spheres $Y$,
each admitting contractible Stein fillings $P,Q_1,\ldots,Q_r$,
such that
\[
                  P\cup_g(-Q_j)\cong\Sigma_j
                 \quad (1\le j\le r)
\]
for every orientation-preserving boundary identification $g$.
The $r+1$ domains are homeomorphic and pairwise nondiffeomorphic,
even without orientations or markings. Every orientation-preserving
self-diffeomorphism of $Y$ extends over each of the $r+1$ fillings.
\end{mainthm}

Taking $\Sigma_1=\cdots=\Sigma_r=\Sigma$ gives $r$ embeddings of
$Y$ in $\Sigma$ with $P$ on one side and pairwise nondiffeomorphic
complements on the other side. In particular, the choice
$\Sigma=S^4$ shows that absolute exoticity of the two Stein domains
alone cannot detect exoticity of the union.

Passing from Theorem~\ref{main:stein} to infinitely many
splittings along a single boundary requires uniform control of
the Stein handle framings. Proposition~\ref{prop:contacttwist}
constructs a Stein structure on the figure-eight cork for
which the smooth isotopy class of the longitudinal twist
contains a contactomorphism. A single Legendrian attaching
link then suffices for all powers of the contactomorphism.

\begin{mainthm}\label{main:uniform}
Let $\Sigma$ be an oriented smooth homotopy four-sphere. There exist
an irreducible integral homology sphere $Y$ and two infinite
families of contractible Stein domains $P_i,Q_j$, $i,j\in\Z$,
with common boundary $Y$. There exist contact structures $\xi_P$
and $\xi_Q$ on $Y$ such that, under the chosen boundary
identifications, every $P_i$ is a Stein filling of $(Y,\xi_P)$
and every $Q_j$ is a Stein filling of $(Y,\xi_Q)$. The contact
structures $\xi_P$ and $\xi_Q$ may be different.

All the domains in the two families are pairwise absolutely
exotic. For all $i,j$ and every orientation-preserving
diffeomorphism $g\colon\partial P_i\to\partial Q_j$,
\[
                    P_i\cup_g(-Q_j)\cong\Sigma .
\]
For $\Sigma=S^4$ a single family of Stein fillings $P_i$ of
$(Y,\xi_P)$ suffices. In particular, $P_i\cup_g(-P_j)\cong S^4$
for all $i,j$, including $i=j$, and every orientation-preserving
diffeomorphism $g\colon\partial P_i\to\partial P_j$.
\end{mainthm}

Theorem~\ref{thm:contact-infinite} treats $S^4$ and
Corollary~\ref{cor:contact-two} treats an arbitrary $\Sigma$.
More generally, Theorem~\ref{cor:contactarray} permits a separate
prescription for \emph{every unordered pair} of distinct families.
Given $\Sigma_{ab}$ for $1\le a<b\le r$, a single irreducible
homology sphere admits $r$ infinite families of pairwise absolutely
exotic contractible Stein fillings $P_{a,i}$, with a fixed contact
structure in each family. For $a<b$,
$P_{a,i}\cup_g(-P_{b,j})\cong\Sigma_{ab}$ for all $i,j$ and
every orientation-preserving boundary identification~$g$.

\subsection{Torus exteriors and braided multisections}

A common exterior permits a comparison of several closed manifolds
by changing only the attaching maps of the surgery caps. The
fundamental group of the exterior and the images of the peripheral
curves determine whether the resulting fillings are simply connected.

Anar Akhmedov \cite[\S3, Theorem~4.1 and Corollaries~4.2--4.3]{AkhZ}
studied tori in $S^4$ with infinite cyclic exterior group. In the
Boyle and Matsumoto--Fukaya examples, a meridian generates the
group and both chosen longitudes are nullhomotopic. Gluing a
knot exterior times a circle to the torus exterior gives a
homotopy four-sphere when the knot meridian and the circle
factor map to the two longitudes and the knot longitude maps
to the torus meridian. Anar Akhmedov and Azer Akhmedov
\cite[Definition~2.2 and Theorem~6.3]{AkhAkh} extended the
construction to nonabelian exterior groups. Normal generation
by the meridian suffices when both longitudes are nullhomotopic.

The bundle used in the surgery construction arises from braided
multisections. An earlier braid construction is due to Fintushel
and Stern \cite[\S5]{FSBraids}. For a connected closed
$2m$-strand braid $B$ in a solid torus, the product $S^1\times B$
in a neighborhood of a symplectic torus $T$ gives a symplectic
torus representing $2m[T]$ in the product model.
In the 2007 preprint \cite[\S3]{APodd}, Akhmedov
and Park used a connected two-strand braid to construct a torus
in $T^4$. In 2015 Akhmedov and Zhang
\cite[proof of Proposition~4.1 and Figure~4]{AZ} constructed a
braided torus representing $p[T^2\times\{\mathrm{pt}\}]$ in
$T^2\times S^2$. Over a surface of genus $g$, removal of a tubular
neighborhood of a cyclic multisection of degree $p$ gives a bundle
with fiber a sphere with $p$ holes \cite[Proposition~2.1]{AkhCyclic}.
More generally, the pullback of the tautological cover of a
configuration space along a braid gives a multisection
\cite[\S2]{APY}.

By varying the braid for $g\ge2$ and $p\ge4$, Akhmedov
\cite[Theorems~1.1--1.2 and Lemma~5.1]{AkhStein} obtained
infinitely many pairwise nonhomeomorphic aspherical Stein
fillings of a fixed contact boundary. In degree four the
monodromy consists of a cyclic permutation of the four holes
and a full twist about two holes raised to an integer power.
In the bundle of \cite[\S2]{Kh}, a half-twist and a full twist
give three orbits of sizes $2,1,1$. Thus the bundle is the
complement of a connected double section and two sections over
a pair of pants \cite[p.~3]{AP}.

In \cite[Propositions~5.2 and~6.1]{AAPY} the full twist varies
and the four tori are parallel to the cores of the polygon caps.
Here the bundle and the polygon markings of \cite[\S\S2--3]{Kh}
remain fixed. For odd $p$, let $K(p)$ denote the satellite knot
with companion $T(2,p)$ of Section~\ref{sec:companion-curves}.

The companion surgeries use the braid axis and a small meridian
in each of the two knot bars. Akhmedov and Park
\cite[proof of Corollary~3.2, pp.~8--9]{AP} used the four circles
with twist exponents $u,-4u$ and $v,-4v$. The split-unlink
calculation and a Seifert surface disjoint from the surgery
circles preserve the preferred longitudes and give homotopy
four-spheres at the intermediate stages. For the corresponding
change of longitude by $d^2$ per full twist on $d$ moving
strands with fixed gluing, see \cite[Proposition~9.4]{APBraided}.
The capped braid description of the two marked knot bars appears
in \cite[\S12.1]{APBraided}.

Taking the product of each companion circle with the circle
factor of the corresponding knot bar gives four tori disjoint
from the cores of the four polygon caps. Removing neighborhoods
of all eight tori allows the companion and polygon slopes to
vary independently.
On each boundary three-torus fix a meridian and two longitudes
as in Section~\ref{sec:pattern}. A filling attaches $T^2\times D^2$
by an orientation-reversing boundary identification. The image
of the disk boundary is the \emph{disk slope}. The absolute value
of the meridional coefficient of the slope is the \emph{multiplicity}.

\begin{mainthm}\label{main:drill}
There is a compact connected oriented smooth four-manifold
$\widehat R$ of Euler characteristic two with eight three-torus
boundary components. For suitable basing paths the eight
meridians freely generate $\pi_1\widehat R$, and both longitudes
on each component have trivial image. Let $\widehat R(\mathbf s)$
denote the simultaneous filling along primitive disk slopes
$\mathbf s$ with meridional coefficients $d_j$. Then
\[
 \pi_1\bigl(\widehat R(\mathbf s)\bigr)
   \cong \mathop{\ast}\limits_{j=1}^{8}\Z/d_j\Z,
 \qquad \Z/0\Z=\Z .
\]
The filling is a homotopy four-sphere precisely when $|d_j|=1$
for every $j$. Each such filling admits a handle decomposition
with counts $(1,27,62,42,8)$ in increasing order of index.

Filling along the four polygon meridians gives a manifold $R$
with four boundary components. In the companion coordinates of
Section~\ref{sec:pattern}, the slopes $\mu_j+k_j\lambda_j$ with
$(k_1,k_2,k_3,k_4)=(-u,4u,-v,4v)$ give
$X(K(2u+1),K(2v+1))$ for all $u,v\in\Z$, using the satellite
construction of \cite[\S3.1]{Kh} extended to all odd parameters
in Section~\ref{sec:companion-curves}.
\end{mainthm}

After any seven multiplicity-one fillings, the remaining
meridian generates the infinite cyclic group of the partial
filling and both longitudes are nullhomotopic. Thus the
peripheral system of \cite{AkhZ} occurs at every boundary.
The argument following Example~\ref{ex:57} treats simultaneous
knot replacement at the four companion tori.

Let $R[k_1,k_2,k_3,k_4]$ denote the filling of $R$ with slopes
$\mu_j+k_j\lambda_j$, and let
\[
 X(u,v)=R[-u,4u,-v,4v],\qquad X_*=X(0,0).
\]
The principal example is
$X_{5,7}=X(K(5),K(7))\cong X(2,3)=R[-2,8,-3,12]$.
The genus-eight construction of
Proposition~\ref{prop:patterncounts} gives the handle counts in
Theorem~\ref{main:drill}.

The two braids with closures $T(2,1)$ and $T(2,-1)$ both
represent the unknot. The compensating twists preserve the
preferred longitudes, so the four choices $u,v\in\{0,-1\}$
all give $X_*$. By Proposition~\ref{prop:fourcompression},
if each of the four longitudes $\lambda_j$ bounds a smoothly
embedded proper disk in $R$ of framing difference zero, then
$X(u,v)\cong X_*$ for all $u,v$.
The disks need not be disjoint.

\subsection{Braided tori and the companion fillings}

There is also considerable freedom in the choice of surgery
tori for a fixed filling. C\^ot\'e and Dimitroglou Rizell
\cite[\S1.2.1 and Corollary~1.11]{CDR} used spun links and
exterior groups to construct pairs of totally real tori in
$\mathbb R^4$ that cannot be smoothly isotoped to Lagrangian
links. Theorem~\ref{thm:brunnian} constructs infinitely many
triples near any smoothly embedded oriented torus in a
homotopy four-sphere. Every proper sublink is isotopic to
parallel copies of the original torus. For the exterior group
$G$ of a triple, the quotient $\Gamma_3G/\Gamma_4G$ of the
lower central series distinguishes the triples even when the
original torus has nonabelian exterior group. By
Corollary~\ref{cor:no-lagrangian}, a symplectic form on the
punctured sphere standard on the outer collar cannot make
all three components Lagrangian.

For $X_{5,7}$, Section~\ref{sec:fourth-braid} gives triples
in a polygon cap and a second construction realizing the fourth
companion attachment of coefficient $12$ by three surgeries of
coefficient $4$. Section~\ref{sec:conditional} combines the
surgery and Stein constructions on a common irreducible boundary.
Part~II \cite{PartII} studies the smooth type of $X_{5,7}$ by means of the
marked handle decomposition and symplectic forms on the
punctured sphere.

\section{Contractible Stein pieces with irreducible boundary}
\label{sec:steinpieces}

The first step toward Theorem~\ref{main:stein} is to realize
one prescribed homotopy sphere by a pair of contractible Stein
domains for every orientation-preserving gluing map.

\begin{theorem}\label{thm:steinall}
Let $\Sigma$ be any oriented smooth homotopy four-sphere.
There exist infinitely many pairs $P_n,Q_n$ of absolutely exotic
contractible Stein domains with the following properties.
\begin{enumerate}
\item The common oriented boundary $Y_n$ of $P_n$ and $Q_n$ is an
irreducible integral homology sphere admitting no orientation-reversing
self-homeomorphism. The manifolds $Y_n$ are pairwise nonhomeomorphic.
\item Every orientation-preserving self-diffeomorphism of $Y_n$
extends over each of $P_n,Q_n$ in the given markings. For every
orientation-preserving identification $d\colon\partial P_n\to\partial Q_n$,
\[
                         X_d(P_n,Q_n)\cong\Sigma .
\]
\end{enumerate}
\end{theorem}

The construction has two steps. First choose a boundary
diffeomorphism giving $\Sigma$ that does not extend between the
Stein pieces. Then attach a common cobordism so that every
orientation-preserving diffeomorphism of the new boundary extends
over the cobordism relative to the incoming end. Reflection must
recover the original gluing.

The passage from relative to absolute exoticity follows the
method of Akbulut and Ruberman \cite{SteinAR} and Yasui
\cite[Theorem~3.9 and Corollary~3.13]{YasuiCorks}.
Yasui \cite[Remark~3.12(1)]{YasuiCorks} observed that the reverse
of the Akbulut--Ruberman cobordism serves as an inverse relative
to both ends. See also \cite[discussion preceding Lemma~2.1]{AAPY}.
The cobordism below combines an asymmetric link with the
knot modification of \cite[Proposition~4.6 and Lemma~4.7]{SteinAAY}.
A single framing parameter must work on every link component for
all the prescribed incoming Stein domains.

\subsection{A boundary identification admitting no extension}

\begin{lemma}\label{lem:markedpieces}
For every oriented smooth homotopy four-sphere $\Sigma$, there exist
contractible Stein domains $C,D$ and an orientation-preserving
diffeomorphism $c\colon\partial C\to\partial D$ such that
$X_c(C,D)\cong\Sigma$ and no diffeomorphism $C\to D$ restricts to $c$.
\end{lemma}

\begin{proof}
To exclude a smooth extension even when $\Sigma\cong S^4$, add
a cork summand with standard ordinary and twisted doubles.

The coordinate punctures of $S^4$ and $\Sigma$ are contractible
with boundary $S^3$. Apply Wall's construction as in
\cite[proof of Theorem~1.16]{SteinMS} and cap the lateral cylinder
of the relative $h$-cobordism by $B^4\times I$. The convex
decomposition theorem of Akbulut and Matveyev
\cite[Theorems~4 and~5]{SteinAM} applied to the resulting smooth
$h$-cobordism gives Stein domains $A,B$ and markings
$a_0,a\colon\partial A\to\partial B$ satisfying
\[
                   X_{a_0}(A,B)\cong S^4,\qquad X_a(A,B)\cong\Sigma.
\]
The cork is contractible and the complement is simply connected.
In the Mayer--Vietoris sequence for the standard gluing, the
connecting map sends $[S^4]$ to a generator of $H_3(\partial A;\Z)$.
Hence the complement is acyclic and therefore contractible.
The marked pair also follows directly from
\cite[Lemma~4.5]{SteinAAY} applied to the list $S^4,\Sigma$.

Let $(W,\tau)=(W_1,f_1)$ in the notation of Akbulut and Yasui
\cite[Definition~2.3]{SteinAKY}. The domain $W$ is Stein and
the boundary involution $\tau$ admits no smooth extension over
$W$ by \cite[Theorem~2.4 and Corollary~3.5(3)]{SteinAKY}.
Since $(W,\tau)$ is of Mazur type,
$X_{\id}(W,W)\cong X_\tau(W,W)\cong S^4$ by
\cite[Definition~2.5 and Lemma~2.6]{SteinAKY}.
Let
\[
       C=A\natural W,\qquad D=B\natural W,\qquad c=a\#\tau .
\]
Choose parametrized three-balls for the boundary sums and isotope
the boundary maps to respect the parametrizations. Isotopy preserves
extendibility. Each joining handle is a Stein one-handle, and both
sums remain contractible. The two joining handles meet along
$I\times S^2$ to form $I\times S^3$. Consequently,
$X_c(C,D)\cong\Sigma\#S^4\cong\Sigma$.

\smallskip\noindent\emph{The capping argument.}
Suppose that $c$ extends to a diffeomorphism $C\to D$.
Cap the punctured $\partial A$ and $\partial B$ summands by
the same $-B$, using $a_0$ and $a_0a^{-1}$, respectively, as in
\cite[Lemma~3.1]{SteinAAY}. Since $c$ restricts to $a$ on the
punctured $\partial A$ summand and $(a_0a^{-1})a=a_0$, the
extension, straightened in a boundary collar, glues to the
identity on $-B$.

In each case the gluing locus omits the parametrized three-ball
used for the boundary sum. Thickening the three-ball in a
bicollar of the gluing hypersurface and rounding the corners
gives the coordinate four-ball removed from the closed summand.
The joining handle connects the punctured summand to $W$.
Thus capping gives a diffeomorphism
\[
 W\# X_{a_0}(A,B)\longrightarrow W\# T,
 \qquad T=X_{a_0a^{-1}}(B,B),
\]
with boundary value isotopic to $\tau$. No condition on the
image of the cocore of the joining handle is needed.

A coordinate four-ball in $S^4$ can be shrunk inside a chart
and carried by an ambient isotopy to a round ball. Since
$X_{a_0}(A,B)\cong S^4$, it follows that
\[
             W\# X_{a_0}(A,B)\cong W
             \qquad\text{relative to }\partial W.
\]
The identification requires no appeal to the smooth
Schoenflies conjecture.

A collar isotopy now gives a
diffeomorphism $W\to W\#T$ with boundary value $\tau$.
Attach $-W$ by the identity on the source and by $\tau^{-1}$
on the target. Since $\tau^{-1}\tau=\id$, the identity on
$-W$ extends the diffeomorphism to the closed manifolds.
Since $\tau^{-1}$ is isotopic to the original cork involution,
the ordinary and twisted doubles of $W$ are standard by
\cite[Lemma~2.6]{SteinAKY}. Hence
\[
 S^4\cong X_{\id}(W,W)
     \cong X_{\tau^{-1}}(W,W)\# T
     \cong S^4\# T\cong T .
\]
Consequently $W\#T\cong W$ relative to $\partial W$, so
$\tau$ would extend smoothly over $W$, a contradiction.
The argument uses no cancellation law for connected sums of
homotopy four-spheres.
\end{proof}

\subsection{Changing the boundary of both pieces}

A primitive knot gives homotopically canceling handle pairs.
Tying a positive torus knot into a short arc adjusts the contact
framing without changing the homotopy class of the knot.

Identify the two boundaries of Lemma~\ref{lem:markedpieces} with
$M=\partial C$, using $c^{-1}$ on $\partial D$. By
\cite[Corollary~2.5 and the subsequent sentence]{SteinAR},
choose a link $L\subset M$ with $p\ge4$ components and hyperbolic
exterior $E$ with trivial symmetry group. Fix framings of all
components. Let $k_0\subset S^1\times S^2$ be the knot with
hyperbolic exterior in \cite[Figure~1 and Proposition~4]{SteinAY}.
The concordance to $S^1\times\{\mathrm{pt}\}$ in
\cite[Figure~4]{SteinAY} shows that $k_0$ represents a generator
of $\pi_1(S^1\times S^2)$. Choose any framing of $k_0$.
Following the local modification in
\cite[proof of Proposition~4.6, pp.~15--17]{SteinAAY}, for $n\ge1$
let
\[
        J_n=T(2,2n+1),\qquad k_n=k_0\#J_n .
\]
Form the framed connected sum in a ball using the Seifert zero
framing on the positive torus knot $J_n$.

Attach $p$ copies of $S^1\times D^3$ to the outgoing end of
$M\times I$. Identify the framed solid torus $\nu L_i$ with
$\nu k_n$ in the boundary of the $i$th copy by the
orientation-reversing map $(s,z)\mapsto(-s,z)$ in additive
circle coordinates. After rounding corners, let $H_n$ denote
the resulting cobordism from $M$ to $Y_n$. The outgoing boundary
$Y_n$ is obtained from $E$ by attaching a copy of the exterior
of $k_n$ to each boundary torus. Let
\[
                 P_n=C\cup_M H_n,\qquad Q_n=D\cup_M H_n .
\]

\begin{lemma}\label{lem:reflectionH}
The incoming inclusion $M\to H_n$ is a homotopy equivalence and
\[
                   H_n\cup_{\id_{Y_n}}(-H_n)\cong M\times I
\]
relative to both parametrized ends. For all sufficiently large $n$
the manifolds $P_n,Q_n$ are contractible Stein domains.
\end{lemma}

\begin{proof}
Since $k_n$ represents a generator of $\pi_1(S^1\times D^3)$,
the inclusion of each attaching solid torus into $S^1\times D^3$
is a homotopy equivalence and a cofibration. Hence $M\to H_n$ is a
homotopy equivalence, and $P_n,Q_n$ are contractible.

Insert a product bridge across each attaching solid torus. A
zero-handle and a one-handle of the solid torus, crossed with an
interval relative to both ends, give a joining one-handle and a
two-handle. The attaching circle of the two-handle follows the two
core circles with opposite parametrizations. The joining one-handle
cancels the zero-handle of the new copy of $S^1\times D^3$.
The relative handle decomposition thus contains $p$ one-handles
and $p$ two-handles. Up to conjugation, the attaching words are
$g_i x_i^{\pm1}$ in $\pi_1(M)*F(x_1,\ldots,x_p)$, where $g_i$ is
represented by $L_i$ and $x_i$ passes through the $i$th new handle.
Orient the $i$th tube so that the exponent of $x_i$ is $+1$.
A representative of $g_i x_i$ follows a loop in the original
boundary representing $g_i$, passes once through the $i$th
tube and misses all other tubes. General position in the
three-dimensional boundary gives disjoint representatives
with the same belt-sphere intersections. The attaching link is
homotopic to the resulting link, since the free homotopy
classes agree componentwise. Thus the handle pairs are
homotopically canceling in the sense of
\cite[Definition~3.3]{YasuiCorks}. Yasui's reflected product
lemma \cite[Lemma~3.4]{YasuiCorks} gives the asserted
diffeomorphism relative to both ends. See also
\cite[Lemma~4.1 and the proof of Lemma~4.2]{SteinAAY}.

For the Stein structures, attach the joining one-handles first,
using the standard Stein structure on each $S^1\times D^3$.
The attaching knots of the bridge two-handles are the framed
connected sums of $L_i$ and $k_n$. Indeed, the core of the
one-handle of each solid torus gives the two long arcs, and the
product across the ball supplies the joining band. A local knot
inserted in the $S^1\times S^2$ arc occurs once in the attaching
knot, with the same handedness.

Apply the framing calculation of
\cite[proof of Proposition~4.6, p.~17]{SteinAAY} on every component.
Before inserting the local knots, choose a Legendrian representative
of the full attaching link separately on each side. Let $t_{i,C}$
and $t_{i,D}$ denote the contact framing minus the transported
smooth framing on the respective attaching circles. The comparison
of two trivializations along a circle requires no Seifert surface
for an essential knot. The positive two-strand Legendrian front of
$J_n$ has $2n+1$ crossings and four cusps. Hence the contact framing
relative to the Seifert framing is $(2n+1)-4/2=2n-1$. A local
Legendrian connected sum in a Darboux ball removes two cusps and
introduces no crossing, increasing the framing difference by a
further unit. The resulting differences are $t_{i,C}+2n$ and
$t_{i,D}+2n$. Choose $n$ sufficiently large that every difference
is at least one. Independent Legendrian stabilizations reduce each
difference to one, as required by the Stein handle criterion
\cite[Theorem~1.3]{SteinGompf}.
\end{proof}

\begin{lemma}\label{lem:extensionH}
The boundaries $Y_n$ satisfy part~\textup{(1)} of
Theorem~\ref{thm:steinall}. Every orientation-preserving
self-diffeomorphism of $Y_n$ extends over $H_n$ by a diffeomorphism
equal to the identity on the incoming end.
\end{lemma}

\begin{proof}
The JSJ decomposition of $Y_n$ distinguishes the link exterior
$E$ from the knot exteriors. Asymmetry of $E$ then reduces the
extension problem to the individual copies of $S^1\times D^3$.

Since $P_n$ is contractible, $Y_n$ is an integral homology sphere.
For the JSJ decomposition use the calculation of
\cite[proof of Proposition~4.6 and Lemma~4.7, pp.~15--19]{SteinAAY}
at each boundary torus of $E$. The exterior of $k_0\#J_n$
decomposes into the exteriors of $k_0$ and $J_n$ and a product
of a pair of pants with $S^1$. The product
piece is a regular neighborhood of the meridional decomposing
annulus together with the peripheral torus. The product fibers are
meridians. On the $J_n$ side the regular Seifert fiber has slope
$d\mu+\lambda$ with $|d|=2(2n+1)$ in the basis given by the meridian
and preferred longitude. Thus the two fiber slopes are distinct.
All pieces are irreducible with incompressible boundary, so $Y_n$
is irreducible and the indicated tori give the JSJ decomposition
of $Y_n$. The only hyperbolic piece with $p$ boundary tori is $E$.

The Seifert pieces with one boundary torus are precisely the
$p$ copies of the exterior of $J_n$. The central quotient and
orientation calculations of \cite[proof of Lemma~4.7, p.~18]{SteinAAY}
apply to any one copy. Let $q=2n+1$. The fundamental group of each
such exterior is $\langle u,v\mid u^2=v^q\rangle$. The regular
fiber generates the center, since the quotient $\Z/2*\Z/q$ has
trivial center. The abelianization of the quotient has order $2q$
and hence determines $n$. An orientation-reversing homeomorphism
of the exterior would preserve the kernel of the inclusion on first
homology, generated by the longitude. The induced map on the
boundary would therefore have the form
$\mu\mapsto e\mu+b\lambda$, $\lambda\mapsto-e\lambda$ with $e=\pm1$.
The image of the central slope would be $de\mu+(db-e)\lambda$.
Preservation of the slope up to sign forces $db-e=e$, or $db=2e$,
contrary to $|d|=2(2n+1)\ge6$. All $p$ copies carry the same
orientation. By uniqueness of the JSJ decomposition, an
orientation-reversing self-homeomorphism of $Y_n$ would restrict
after isotopy to an orientation-reversing map between two such
exteriors. The calculation of $2q$ also distinguishes the $Y_n$
up to homeomorphism.

Isotope a given orientation-preserving diffeomorphism of $Y_n$
to preserve $E$. By asymmetry of $E$ and isotopy extension, as in
\cite[proof of Theorem~A]{SteinAR}, a further isotopy makes the
restriction to $E$ the identity. The isotopy need not fix
$\partial E$. After straightening the collars, each restriction to
an exterior of $k_n$ is the identity near the boundary and extends
by the identity across $\nu k_n$ to $S^1\times S^2$.
The theorem of Laudenbach--Po\'enaru \cite{SteinLP} provides an
extension over each $S^1\times D^3$. Choose the extensions to be
product maps in collars. Since the extensions fix the attaching
solid tori pointwise, the extensions agree with the identity on
$M\times I$ along the attaching regions. Reversing the initial
boundary isotopy in an outgoing collar gives the required extension.
\end{proof}

\begin{proof}[Proof of Theorem~\ref{thm:steinall}]
Choose $n$ as in Lemma~\ref{lem:reflectionH}. The contractible
manifolds $P_n,Q_n$ are homeomorphic by the relative classification
recalled in \cite[footnote to Theorem~1.16]{SteinMS}. In the outgoing
markings, Lemma~\ref{lem:reflectionH} identifies the identity gluing
with $X_c(C,D)\cong\Sigma$. By Lemma~\ref{lem:extensionH}, every
orientation-preserving change of marking extends over either copy
of $H_n$ relative to the incoming boundary. Hence every prescribed
gluing gives $\Sigma$.

Any diffeomorphism $P_n\to Q_n$ would preserve orientation by
chirality of $Y_n$. Composition with an extension of the inverse
boundary map would give a diffeomorphism restricting to the
identity on $Y_n$. Attaching $-H_n$ by the identity to both
manifolds and applying the relative product diffeomorphism of
Lemma~\ref{lem:reflectionH} would give a diffeomorphism $C\to D$
restricting to $c$, contrary to Lemma~\ref{lem:markedpieces}.
\end{proof}

\subsection{A finite collection on one irreducible boundary}

To realize a prescribed list of spheres, assign a separate summand
to each entry. For the gluing yielding $\Sigma_i$, all summands
except the $i$th must give $S^4$. Additional cork summands prevent
extensions between distinct markings even when the prescribed list
contains repetitions.

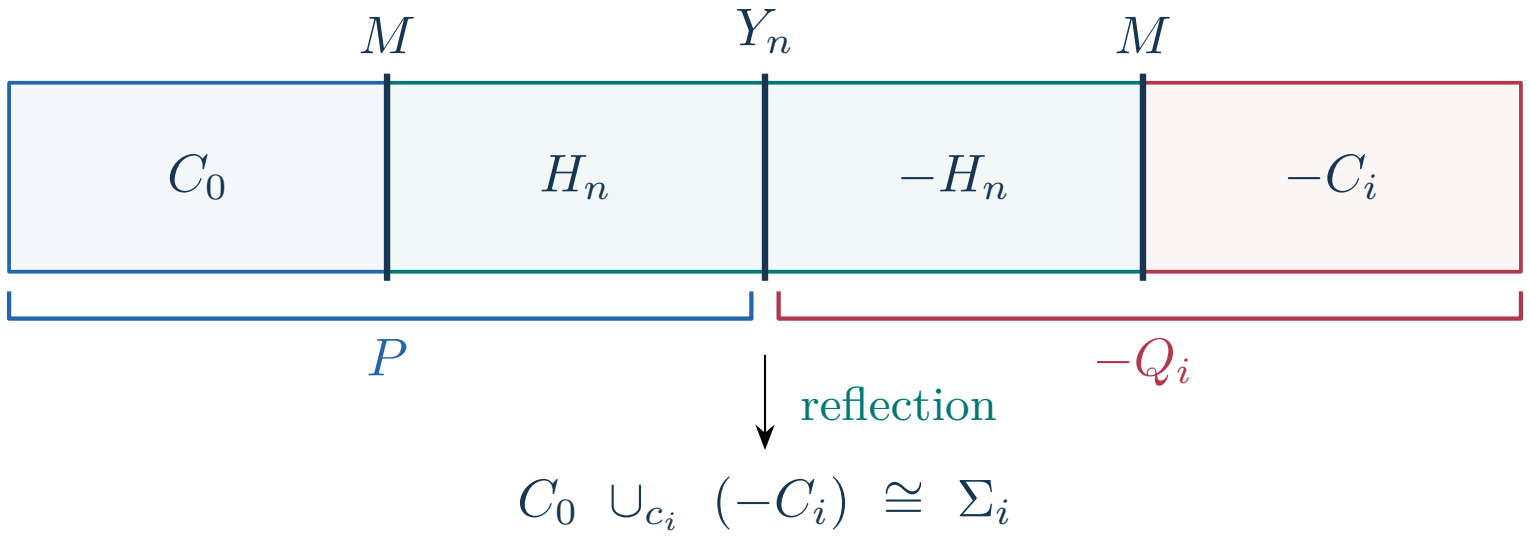
\begin{figure}[htbp]
\centering
\begin{tikzpicture}[x=1cm,y=1cm,font=\small,text=navy,>=Stealth,line join=round]
\foreach \x/\txt/\col in {0/{C_0}/blueink,2.5/{H_n}/sea,5/{-H_n}/sea,7.5/{-C_i}/redink}{
\filldraw[draw=\col,line width=.7pt,fill=\col!5] (\x,0) rectangle ++(2.5,1.25);
\node at (\x+1.25,.625) {$\txt$};}
\foreach \x/\lab in {2.5/M,5/Y_n,7.5/M}{\draw[navy,very thick] (\x,-.06)--(\x,1.31);\node[above] at (\x,1.31) {$\lab$};}
\draw[blueink,thick] (0,-.13)--(0,-.31)--(4.91,-.31)--(4.91,-.13);
\draw[redink,thick] (5.09,-.13)--(5.09,-.31)--(10,-.31)--(10,-.13);
\node[below,blueink] at (2.5,-.31) {$P$};\node[below,redink] at (7.5,-.31) {$-Q_i$};
\draw[->] (5,-.55)--(5,-1.18);
\node[right,sea] at (5.1,-.87) {\footnotesize reflection};
\node at (5,-1.53) {$C_0\ \cup_{c_i}\ (-C_i)\ \cong\ \Sigma_i$};
\end{tikzpicture}
\caption{After extension of the boundary map over $-H_n$,
the two middle cobordisms form a product relative to both ends.
The remaining gluing map is $c_i$.}\label{fig:reflect}
\end{figure}

\begin{proof}[Proof of Theorem~\ref{main:stein}]
For the $j$th entry choose $A_j,B_j,a_j^0,a_j^1$ by the convex
decomposition theorem as in Lemma~\ref{lem:markedpieces}, with
$a_j^0$ giving $S^4$ and $a_j^1$ giving $\Sigma_j$. Let $C_0$
be the boundary sum of all $A_j$ and $r$ copies $W_j$ of $W$.
Let $M=\partial C_0$ and $c_0=\id$. For $1\le i\le r$, let
$C_i$ be the boundary sum of all $B_j$ and $r$ copies $W_j$ of $W$.
Use the same tree of joining one-handles for all the sums.
Choose a star centered at $A_1$ in $C_0$ and at $B_1$ in each
$C_i$ for $i\ge1$. Every cork summand $W_k$ is then a leaf.

For $1\le i\le r$, let $c_i\colon M\to\partial C_i$ be the connected sum of the
maps $a_j^0$ for $j\ne i$, the map $a_i^1$ for $j=i$, the
identity on $\partial W_j$ for $j\ne i$, and $\tau$ on
$\partial W_i$. Choose compatible parametrizations of the summing
balls and use the identity in product coordinates on each
$I\times S^2$ joining the punctured boundaries. The gluing
calculation in Lemma~\ref{lem:markedpieces} gives
$X_{c_i}(C_0,C_i)\cong\Sigma_i$.

For $0\le i,j\le r$ with $i\ne j$, choose a nonzero index
$k\in\{i,j\}$. A single joining handle connects $W_k$ to the
connected boundary sum of the remaining summands. On the punctured
$\partial W_k$, the map $c_jc_i^{-1}$ extends across the omitted
three-ball by the identity to a map isotopic to $\tau$.
Suppose that $c_jc_i^{-1}$ extends to a diffeomorphism $C_i\to C_j$.
Cap the complementary punctured boundary of $C_i$ by the boundary
sum of the negatives of the corresponding partners. More precisely,
pair each $A_l$ with $-B_l$ by $a_l^0$, each $B_l$ with $-A_l$
by $(a_l^0)^{-1}$, and each $W_l$ for $l\ne k$ with $-W_l$ by
the identity. Each pair gives a standard sphere. Use the same cap on
the target, transporting the attaching map by the boundary
identification. The capping argument of Lemma~\ref{lem:markedpieces}
would give a diffeomorphism $W\to W\# T$ inducing $\tau$ for some
homotopy sphere $T$. The two standard doubles force $T\cong S^4$,
contradicting nonextendibility of $\tau$.

Attach $H_n$ to $C_i$ by $c_i^{-1}\colon\partial C_i\to M$
for $0\le i\le r$. Choose $n$ large enough for all the framing
inequalities in Lemma~\ref{lem:reflectionH}. Reflection recovers
the gluing by $c_i$ for the pair $C_0,C_i$, as indicated
in Figure~\ref{fig:reflect}.
Lemma~\ref{lem:extensionH} and the proof of
Theorem~\ref{thm:steinall} now give the conclusion for
$P=C_0\cup H_n$ and $Q_i=C_i\cup_{c_i^{-1}}H_n$.
\end{proof}

\smallskip\noindent\emph{Remark on the cyclic construction.}
A shorter choice of the marked domains follows from
\cite[Theorem~C]{SteinAAY} applied to $(S^4,\Sigma_1,\ldots,\Sigma_r)$.
Let $U,V$ be the resulting absolutely exotic contractible Stein
domains, let $\alpha\colon\partial U\to N$ and
$\beta\colon\partial V\to N$ be the markings, and let $f$ generate
the action of order $r+1$ on $N$. Take $C_0=U$, $M=\partial U$,
$c_0=\id$ and, for $1\le i\le r$, let
\[
        C_i=V_i,\qquad c_i=\beta^{-1}f^i\alpha,
\]
where $V_i$ is a copy of $V$. Then $X_{c_i}(U,V_i)\cong\Sigma_i$.
For distinct $i,j\in\{1,\ldots,r\}$ the transition
$c_jc_i^{-1}=\beta^{-1}f^{j-i}\beta$ does not extend over $V$
by the same theorem, since $0<|j-i|<r+1$. Absolute exoticity
excludes a diffeomorphism between $U$ and any $V_i$. The last
paragraph of the proof applies without change, even for repeated
entries in the list. The direct proof of Theorem~\ref{main:stein}
requires neither the cyclic action theorem nor a contact
representative of the cork twist.

\begin{corollary}\label{cor:embedding}
For each oriented homotopy four-sphere $\Sigma$ and each $r\ge1$,
there are $r$ pairwise inequivalent smooth splittings of $\Sigma$
along a single irreducible integral homology sphere, with a fixed
contractible Stein domain on one side. All $r$ splittings are
topologically equivalent.
\end{corollary}
\begin{proof}
Apply Theorem~\ref{main:stein} to a list of $r$ copies of $\Sigma$.
A diffeomorphism of splittings cannot exchange the two sides, since
$P$ is not diffeomorphic to any $Q_j$. For $i\ne j$, no
diffeomorphism $Q_i\to Q_j$ exists either. By the relative
classification of contractible fillings, the given boundary
identification extends to a homeomorphism $Q_i\to Q_j$.
Gluing the extension to the identity on $P$ gives a topological
equivalence of the splittings.
\end{proof}

\section{One contact boundary and infinitely many Stein fillings}
\label{sec:contact-cork}

For a finite list of markings, the largest of the required
framing bounds in Lemma~\ref{lem:reflectionH} suffices. For all
powers of a cork twist, a uniform bound follows if the twist
preserves the contact structure on the incoming boundary.

Akbulut \cite[Theorem~1.1, Figures~3--4 and Remark~2.1]{ContactAkDelta}
introduced the \emph{$\delta$-move} to describe the boundary
automorphism of the figure-eight cork $C(1,1;-1)$. The move
restores the original surgery diagram and changes the boundary
marking. To describe the change, let $P$ be the exterior of
the figure-eight knot $K$. In Gompf's product description
\cite[\S3, p.~2875, Figures~11--13]{GompfT}, let $\lambda$ and
$\mu$ be a preferred longitude and a meridian meeting once on
$T=\{0\}\times\partial P$. Akbulut's curve $\delta$ bounds a
regular neighborhood of $\lambda\cup\mu$ in $T$. The neighborhood
is a punctured torus, so the complementary disk in $T$ exhibits
$\delta$ as an unknot.

The curve $\delta$ is a band sum of two parallel copies of
$\lambda$ along a band following $\mu$. Attach a zero-framed
two-handle along $\delta$. The core of the two-handle and the
complementary disk form the attaching sphere of a canceling
three-handle. Blow up along one parallel of
$\lambda$, slide the resulting framed circle over the new
two-handle to the other parallel, and blow down. After
cancellation of the auxiliary handle pair,
the slide becomes an isotopy across the complementary disk.
An arc crossing $T$ once acquires one turn parallel to $\lambda$.
Thus the $\delta$-move gives the longitudinal torus twist up to
inversion \cite[proof of Proposition~5.2 and Figure~19]{GompfT}.
A meridional twist extends over the cork
\cite[Corollary~4.2]{GompfT}. For the fixed embedding of
\cite[Theorems~1.2 and~1.5]{ContactGompf}, regluing by distinct
powers of the longitudinal twist gives pairwise nondiffeomorphic
four-manifolds.

Akbulut later described the same boundary action by adjoining
to a ribbon disk for $K\#(-K)$ the concordance traced by a
swallow--follow isotopy \cite[Figures~2--3]{ContactAkAuto}.
A pair of Dehn twists along two tori induces the concordance
\cite[proof of Theorem~2 and Figures~7--9]{ContactAkRibbon}.

The definition of a \emph{loose cork} in \cite{ContactAkDelta}
imposes no Stein condition on the contractible manifold.
Akbulut \cite[p.~58, final paragraph]{ContactAkCorks} recalls
the problem of constructing an infinite order Stein cork,
already considered in a 2014 lecture. Teng \cite[pp.~1--2]{ContactTeng}
constructed a Stein structure on $C(1,1;-1)$ by means of a
Legendrian handle diagram and asked whether the cork
diffeomorphism preserves the induced contact structure.
The knot fibration provides a way to choose a Stein structure
and a contact representative of the longitudinal twist
simultaneously.

\Needspace{5\baselineskip}
\begin{proposition}\label{prop:contacttwist}
Let $K$ be a fibered knot in $S^3$, and let $P$ be the compact
exterior of $K$. Let $G(K)$ be obtained from $[-1,1]\times P$ by
attaching a two-handle along the meridian in $\{1\}\times P$ with
framing $-1$ relative to the torus framing. There is a Stein
structure on $G(K)$ for which the smooth mapping class of the
longitudinal torus twist of
\cite[Theorem~1.5 and the preceding construction]{ContactGompf}
contains a coorientation-preserving contactomorphism.
\end{proposition}

\begin{proof}
The knot fibration makes $[-1,1]\times P$ a surface bundle over
an annulus. As a bordered Lefschetz fibration without singular
fibers, the bundle is allowable. The existence of a supported
almost Stein structure follows from Lisi, Van Horn-Morris and Wendl
\cite[Theorem~1.24]{LVW}. The explicit Weinstein structure below
serves two purposes. On one torus the meridian must be Legendrian
with contact framing equal to the torus framing. On a disjoint
subcollar the boundary form must admit a contact representative
of the longitudinal twist.

All circles have period one. Trivialize the knot fibration near
$\partial P$, with page boundary coordinate $s$ along the preferred
longitude and base coordinate $\theta$ along the meridian. Orient the
page $F$ so that the base orientation followed by the page orientation
gives the orientation of $P$. Choose a Weinstein surface
$(F,\lambda_F,\psi)$ with $\lambda_F|_{\partial F}=c\,ds$, $c>0$.
Use the mapping torus convention $(x,1)\sim(\phi x,0)$, where
$\phi$ is the identity near $\partial F$.

Giroux's exactness lemma, in the form given by van Koert
\cite[Lemma~2.13]{VanKoert}, gives a monodromy representative
satisfying
\[
                       \phi^*\lambda_F-\lambda_F=dG
\]
for a function $G$ vanishing near the boundary. The following
calculation records the support of the correction. The forms
$d\lambda_F$ and $\phi^*d\lambda_F$ agree near $\partial F$ and
have equal integral. The relative Moser argument therefore gives
an area-preserving representative.
For such a representative let $\beta=\phi^*\lambda_F-\lambda_F$.
Let $V$ be the compactly supported vector field determined by
$\iota_V d\lambda_F=-\beta$, and let $v_\sigma$ denote the flow of
$V$. Since $\beta(V)=0$ and $d\beta=0$, Cartan's formula gives
$\mathcal L_V\beta=0$ and hence $v_\sigma^*\beta=\beta$.
Integration of the Lie derivative gives
\[
 \begin{aligned}
 \frac{d}{d\sigma}v_\sigma^*\lambda_F
   &=-\beta+d\bigl(v_\sigma^*(\lambda_F(V))\bigr),\\
 (\phi\circ v_1)^*\lambda_F-\lambda_F
   &=v_1^*\lambda_F-\lambda_F+\beta
     =d\int_0^1 v_\sigma^*(\lambda_F(V))\,d\sigma .
 \end{aligned}
\]
Replace $\phi$ by $\phi\circ v_1$, preserving the boundary marking,
and let $G$ be the displayed integral. Compact support of $V$ in
$\Int F$ gives $G=0$ near $\partial F$.

Let $t\in[-1,1]$, let $u(\theta)=\sin(2\pi\theta)$, and choose
$\epsilon$ with $0<2\pi\epsilon<1$. On the annulus let
\[
 \lambda_B=t\,d\theta-\epsilon\,d(tu),\qquad
 b=t^2-\cos(2\pi\theta).
\]
The Liouville field
$Z_B=(1-\epsilon u')t\partial_t+\epsilon u\partial_\theta$
is gradient-like for $b$. Choose a smooth nondecreasing function
$\rho$ on $[0,1]$ equal to zero on $[0,1/8]$ and to one on
$[3/8,1]$. On the mapping cylinder let
\[
 \Lambda=\lambda_F+d(\rho G)+R\lambda_B,\qquad
 \Psi=A b+(1-\rho)\psi+\rho\,\psi\circ\phi .
\]
The identity $\phi^*\lambda_F=\lambda_F+dG$ ensures that $\Lambda$
descends under the mapping torus identification. The function
$\Psi$ also descends. The symplectic form is
$d\Lambda=d\lambda_F+R\,dt\wedge d\theta$. The Liouville field
projects to $Z_B+R^{-1}\rho'G\partial_t$ and has vertical part
dual to $\lambda_F+\rho\,dG$ under $d\lambda_F$. Let
$C=\|\rho'G\|_\infty$ and choose $R>0$ so large that
\[
 \frac{C}{R}<1-2\pi\epsilon,\qquad
 \frac{2C}{R}<\pi\epsilon .
\]
The first inequality gives outward transversality at $t=\pm1$
since $1-\epsilon u'\ge1-2\pi\epsilon$. Near $\partial F$, the
vertical part is the outward Liouville field of the page because
$G=0$. On the transition strip $1/8\le\theta\le3/8$, the bound
$u^2\ge1/2$ gives
\[
 db(Z_B+R^{-1}\rho'G\partial_t)
 =2(1-\epsilon u')t^2+2\pi\epsilon u^2+2tR^{-1}\rho'G
 \ge\pi\epsilon-2C/R>0 .
\]
For fixed $R$, compactness of the strip gives strict increase of
$\Psi$ along the Liouville field for all sufficiently large $A$.
Outside the strip the data are products in the coordinates $x$
or $\phi x$. In particular, all critical points are Morse with
gradient-like local models.

Round the corners away from $|t|\le3/4$. In a short inner collar
of the rounded boundary, use the outward Liouville flow to
parametrize the collar with the boundary at time zero. Modify
only $\Psi$ by interpolating to a strictly increasing function
of flow time alone near time zero. Choose the new function above
the maximum of $\Psi$ on the collar. A nondecreasing cutoff
preserves strict increase along the flow. The resulting Weinstein
domain has the same form $\Lambda$, and the rounded boundary is
a regular level of the modified function.

On $\partial F\times S^1\times[-3/4,3/4]$ let
$s'=s-R\epsilon tu/c$. The contact form becomes
\[
                        c\,ds'+Rt\,d\theta .
\]
First move the support of the smooth longitudinal twist into
a small interval $I_-$ about $t=-1/2$ in $(-3/4,0)$. In the
original coordinates the twist adds to $s$ a smooth function of
$t$ equal to zero near $-1$ and one near $1$. Interpolate
linearly to a function with the same end values and derivative
supported in $I_-$. The resulting isotopy of torus translations
is fixed near both ends of the collar.

Now slide the meridian in $\{1\}\times P$ around the rounded
corner to $t=0$, carrying the torus push-off along the slide.
The slide and the attaching neighborhood are disjoint from
$I_-\times\partial P$. Since $s'=s$ at $t=0$, the resulting
meridian $\mu$ at constant $s'$ is Legendrian.
In the original coordinates the contact normal along $\mu$ is
\[
 \left.\partial_t\right|_{s',\theta}
     =\partial_t+(R\epsilon/c)u(\theta)\,\partial_s .
\]
Scaling the $\partial_s$ coefficient to zero gives a homotopy
through nonzero normals to the product normal $\partial_t$.
A constant quarter-turn carries $\partial_t$ to the normal
$\partial_s$ in the torus. Hence the contact and torus framings
agree. Parallel meridians bound disjoint disks in $\nu K$, so
the push-off has linking number zero with the meridian in $S^3$.
The Weinstein two-handle therefore has framing $-1$ relative to
the torus framing. Figure~\ref{fig:corkhandle} shows the
twist region and the framed meridian.

\begin{figure}[htbp]
\centering
\begin{tikzpicture}[x=1cm,y=1cm,font=\small,text=navy,line cap=round,>=Stealth]
\draw[draw=navy,fill=blueink!3] (0,0) rectangle (7.2,2.18);
\filldraw[draw=sea,fill=sea!15] (.69,0) rectangle (1.71,2.18);
\foreach \x/\n in {0/{-\frac34},1.2/{-\frac12},3.6/0,7.2/{\frac34}}{
\draw[navy] (\x,-.09)--(\x,.03);
\node[below] at (\x,-.11) {$\n$};}
\draw[navy,->] (7.2,0)--(7.8,0)node[right]{$t$};
\draw[navy,->] (-.14,.51)--(-.14,1.7)node[midway,left]{$\theta$};
\draw[very thick,redink] (3.6,0)--(3.6,2.18);
\draw[very thick,redink,->] (3.6,.6)--(3.6,1.45);
\node[above,sea] at (1.2,2.24) {twist};
\node[above,redink] at (3.6,2.24) {$\mu$};
\draw[navy,->] (3.6,1.1)--(4.51,1.1)node[right]{$\partial_t$};
\node at (5.86,1.85) {$s'=\mathrm{const.}$};
\begin{scope}[shift={(9,0)}]
\draw[navy,fill=blueink!3] (0,0) rectangle (2.85,2.18);
\draw[redink,line width=1.25pt] (1.12,0)--(1.12,2.18);
\draw[redink,dashed,thick] (1.59,0)--(1.59,2.18);
\draw[navy,->] (.52,-.15)--(2.22,-.15)node[midway,below]{$s'$};
\draw[navy,->] (-.15,.42)--(-.15,1.76)node[midway,left]{$\theta$};
\node[above] at (1.425,2.24) {$t=0$};
\end{scope}
\end{tikzpicture}
\caption{The longitudinal twist and the meridional handle.
The top and bottom edges are identified on the left, and both
pairs of opposite edges are identified on the right. The shaded
band contains the support of the twist. The dashed circle is the
torus push-off of $\mu$. The handle framing is one less than the
torus framing.}\label{fig:corkhandle}
\end{figure}
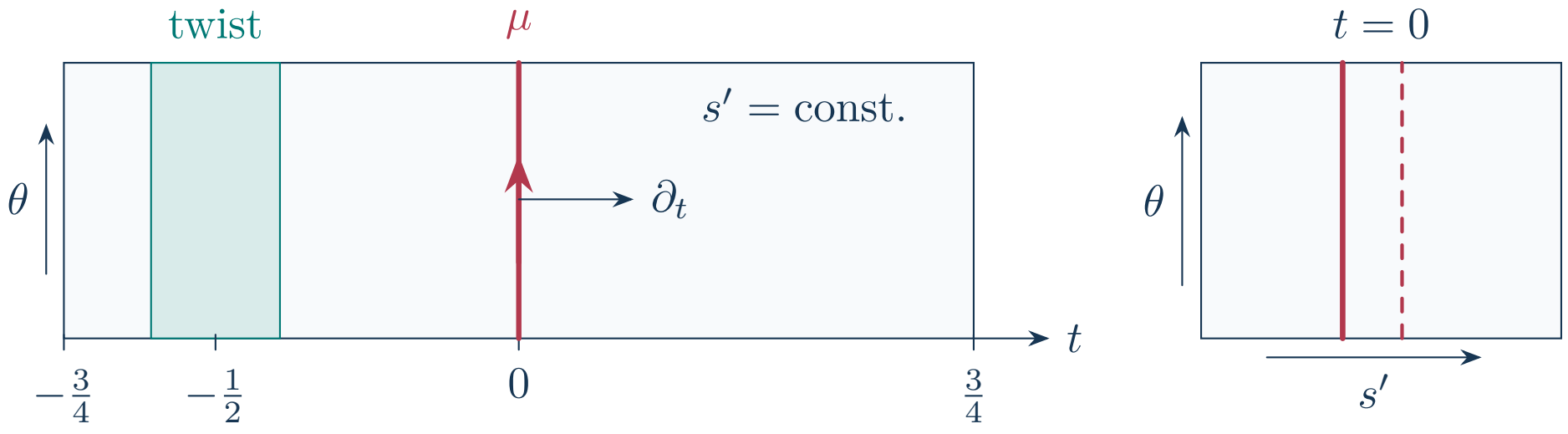

For the local model near a prelagrangian torus and the use of
torus translations and Gray stability to realize a Dehn twist,
see Massot \cite[Lemma~7 and proof of Corollary~2]{Massot}.
Here a translation supported over $I_-$ can be chosen to preserve
the displayed contact form. Choose a smooth function $k$ supported
in $I_-$ with $\int k\,dt=c/R$. Let $h$ satisfy
\[
                 h'=-(R/c)t k',\qquad h(-3/4)=0 .
\]
Integration by parts gives $h(3/4)=(R/c)\int k\,dt=1$. The map
\[
       (s',\theta,t)\longmapsto (s'+h(t),\,\theta+k(t),\,t)
\]
is the identity outside the chosen interval modulo integral
translations. The pullback of the contact form differs from the
original form by $(ch'+Rt k')\,dt=0$. The path of torus
translations has winding $(1,0)$. Linear interpolation of the
lifted translation paths with endpoints $(0,0)$ and $(1,0)$
identifies the smooth mapping class with the longitudinal twist
supported over $I_-$. Conjugating by the coordinate changes
$s\mapsto s-\sigma R\epsilon tu/c$ for $0\le\sigma\le1$ gives
an isotopy supported over $I_-$ throughout.
Extension by the identity therefore
gives a contactomorphism of the boundary after handle attachment.

The Weinstein-to-Stein deformation \cite[\S13.2]{ContactCE}
induces a path of cooriented contact structures on $\partial G(K)$.
By Gray stability a diffeomorphism isotopic to the identity
carries the initial contact structure to the final contact
structure. Conjugation by the diffeomorphism gives the required
contact representative in the original smooth mapping class,
still equal to the identity on a nonempty open set.
\end{proof}

\smallskip\noindent\emph{Remark on Teng's question.}
For the figure-eight cork, Proposition~\ref{prop:contacttwist}
gives an affirmative answer to the existence question if the
Stein structure is allowed to vary and the boundary
diffeomorphism is considered up to smooth isotopy.
Let $G=G(4_1)=C(1,1;-1)$ and let $f_0$ denote Gompf's
longitudinal twist. Since the figure-eight knot $4_1$ is
fibered with page a once-punctured torus, the proposition
gives a Stein structure on $G$ with induced contact structure
$\xi_G$ on $\partial G$ and a coorientation-preserving
contactomorphism
\[
       f\colon(\partial G,\xi_G)\longrightarrow(\partial G,\xi_G)
       \qquad\text{smoothly isotopic to } f_0 .
\]
For every $j\in\Z$, the power $f^j$ represents the smooth
isotopy class of $f_0^j$ and preserves the same contact
structure $\xi_G$. Thus a single Legendrian attaching link
suffices for all the markings in Theorem~\ref{thm:contact-infinite}.
The construction leaves open whether the longitudinal twist
admits a contact representative for the particular contact
structure induced by Teng's Legendrian diagram.

\subsection{Contractible fillings of a fixed contact manifold}

Akhmedov, Etnyre, Mark and Smith \cite[Theorem~1.1]{AEMS} gave
the first examples of infinitely many pairwise exotic simply
connected Stein fillings of a fixed contact three-manifold.
Akbulut and Yasui \cite[Theorem~1.1 and Proposition~4.1]{AYSmall}
obtained such fillings with $b_2=2$ for a contact homology
sphere. Yasui \cite[Theorem~1.4]{YasuiPartial} obtained the
same conclusion for infinitely many pairwise nonhomeomorphic
hyperbolic homology spheres.

Ozbagci \cite{Ozbagci} attached a Weinstein two-handle to the disk
cotangent bundle of the Klein bottle along the images of a
Legendrian knot under powers of a boundary contactomorphism.
No positive power extends over the disk bundle, and the resulting
fillings of a fixed contact manifold are pairwise nonhomeomorphic.
In the construction below powers of a contactomorphism change
the marking of a contractible cork. Nonextendibility distinguishes
the fillings, while standardness of the twisted doubles determines
every pairwise gluing, including the self-gluings.

\Needspace{7\baselineskip}
\begin{theorem}\label{thm:contact-infinite}
There are infinitely many pairwise nonhomeomorphic irreducible
integral homology spheres $Y$ with the following property.
There is a contact structure $\xi$ on $Y$ such that $(Y,\xi)$
admits infinitely many pairwise absolutely exotic contractible
Stein fillings $P_j$, $j\in\Z$. For all $i,j$, including $i=j$,
and every orientation-preserving boundary identification $d$,
\[
                             X_d(P_i,P_j)\cong S^4 .
\]
\end{theorem}

\begin{proof}
Retain the notation of the remark following
Proposition~\ref{prop:contacttwist}. By the effective embedding in
\cite[Theorems~1.2 and~1.5]{ContactGompf}, no nonzero power of
$f_0$ extends smoothly over $G$. A boundary isotopy extends
over a collar, so the same conclusion holds for $f$. The
figure-eight knot has unknotting number one. Hence for every
$a\in\Z$,
\[
              X_{f^a}(G,G)\cong X_{f_0^a}(G,G)\cong S^4
\]
by smooth isotopy and \cite[Corollary~2.6]{ContactNS},
respectively. See also \cite{ContactAk,AAPY} for the figure-eight
doubles and the use of contractible fillings in embeddings of
homology spheres.

Let $\alpha$ be a contact form for $\xi_G$ on $M=\partial G$.
Mark the $j$th copy of $G$ by $f^j\colon\partial G\to M$.
Since $(f^j)^*\alpha=u_j\alpha$ for a positive function $u_j$,
the map
\[
             (t,x)\longmapsto(t-\log u_j(x),f^j(x))
\]
preserves $e^t\alpha$ on the symplectization. The collar length
may depend on $j$. Since every marking preserves $\ker\alpha$,
a single Legendrian attaching link, one sufficiently large $n$
and fixed stabilizations in Lemmas~\ref{lem:reflectionH}
and~\ref{lem:extensionH} give the same Weinstein cobordism
$H_n$ for all copies.
After Stein deformation, Gray stability identifies the outgoing
contact structures with a fixed contact structure $\xi$ on $Y_n$
by boundary isotopies. Extend the isotopies across collars to
retain the original smooth markings up to isotopy.

Let $P_j=G\cup_{f^j}H_n$. Reflection identifies the gluing in the
outgoing markings with $X_{f^{i-j}}(G,G)$. By
Lemma~\ref{lem:extensionH}, every other orientation-preserving
identification gives the same closed manifold. Chirality of $Y_n$
forces any diffeomorphism $P_i\to P_j$ to preserve orientation.
After correction of the boundary value by Lemma~\ref{lem:extensionH},
attachment of $-H_n$ would give an extension of $f^{i-j}$ over $G$,
forcing $i=j$. The fillings are homeomorphic by the relative
topological classification. Varying $n$ gives the claimed pairwise
nonhomeomorphic boundaries.
\end{proof}

\begin{corollary}\label{cor:contact-two}
For every oriented smooth homotopy four-sphere $\Sigma$, there
exist an irreducible integral homology sphere $Y$, two possibly
different contact structures $\xi_P$ and $\xi_Q$ on $Y$ and two
sequences of contractible Stein domains $P_i,Q_j$, $i,j\in\Z$.
Under the chosen boundary identifications, every $P_i$ is a Stein
filling of $(Y,\xi_P)$ and every $Q_j$ is a Stein filling of
$(Y,\xi_Q)$.

All the domains in the two sequences are pairwise absolutely
exotic. For all $i,j$ and every orientation-preserving
diffeomorphism $d\colon\partial P_i\to\partial Q_j$,
\[
                        X_d(P_i,Q_j)\cong\Sigma .
\]
\end{corollary}

\begin{proof}
To obtain $\Sigma$ in every mixed gluing, use the two pieces of
a convex decomposition of $\Sigma$ and assign even and odd powers
of $f$ to the two sequences.

Let $A,B$ and $a_0,a$ be the Stein domains and markings from the
proof of Lemma~\ref{lem:markedpieces}. Let $M=\partial(B\natural G)$.
Choose a Darboux ball in the open subset of $\partial G$ fixed
pointwise by $f$. Use the same ball for all boundary sums with
$G$. Mark $A\natural G$ by $a\# f^{2i}$ and $B\natural G$ by
$\id\# f^{2j+1}$. Fixed Stein one-handles within each sequence
give at most two incoming contact structures on $M$, without any
contact condition on $a$. Choose $n$ sufficiently large for both
incoming contact structures, as in Lemma~\ref{lem:reflectionH}.
The smooth cobordism $H_n$ is common to both sequences. Choose
the Legendrian attaching link and the stabilizations separately
for the two sequences and keep the choices fixed within each
sequence. Let $Y=Y_n$ and let
\[
 P_i=(A\natural G)\cup_{a\# f^{2i}}H_n,\qquad
 Q_j=(B\natural G)\cup_{\id\# f^{2j+1}}H_n .
\]
As in Theorem~\ref{thm:contact-infinite}, apply Gray stability
separately to the two sequences to adjust the outgoing boundary
identifications by isotopies. Let $\xi_P$ and $\xi_Q$ denote
the resulting contact structures on $Y$ for the fillings $P_i$
and $Q_j$, respectively. The construction requires no equality
between $\xi_P$ and $\xi_Q$.

Before enlargement the mixed gluing is
\[
 X_a(A,B)\# X_{f^{2i-2j-1}}(G,G)\cong\Sigma .
\]

For any two distinct labels the transition on $\partial G$ is a
nonzero power $f^\ell$. An extension of the transition map would
give, by the punctured capping argument of
Lemma~\ref{lem:markedpieces}, a diffeomorphism $G\to G\#T$
restricting to $f^\ell$ for some homotopy sphere $T$. Indeed, cap
the other source summand by $-B$ using $a_0$ or by $-A$ using
$a_0^{-1}$, and use the same cap on the target with the transported
marking. Attach $-G$ by the identity on the source and by
$f^{-\ell}$ on the target. Standardness of the twisted doubles
implies $T\cong S^4$, contradicting nonextendibility of $f^\ell$
over $G$. Lemmas~\ref{lem:reflectionH} and~\ref{lem:extensionH}
now give the conclusion as in Theorem~\ref{thm:contact-infinite}.
\end{proof}

\subsection{Prescribing several gluings simultaneously}

\begin{theorem}\label{cor:contactarray}
Fix $r\ge2$. For each $1\le a<b\le r$ prescribe a smooth oriented homotopy
four-sphere $\Sigma_{ab}$. There is a single closed irreducible integral
homology sphere $Y$ and, for each $a$, a contact structure $\xi_a$ on
$Y$ with infinitely many contractible Stein fillings $P_{a,i}$, $i\in\Z$.
The fillings are pairwise absolutely exotic over all indices $(a,i)$.
For $a<b$, every $i,j$ and every orientation-preserving boundary
identification $d$,
\[
                  X_d(P_{a,i},P_{b,j})\cong\Sigma_{ab}.
\]
\end{theorem}

\begin{proof}
The construction uses an array of marked fillings with a column
for each pair $(a,b)$, $a<b$. In column $(a,b)$ only the gluing
of rows $a$ and $b$ may yield a nonstandard sphere. An additional
row labeled $*$ provides a standard gluing partner for every row,
as required in the capping argument.

Fix a column $(a,b)$. Apply the relative cork theorem
\cite[Theorem~1.16]{SteinMS} to the coordinate punctures of $S^4$
and $\Sigma_{ab}$, as in \cite[proof of Lemma~4.4]{SteinAAY}.
Let $(T,\tau)$ be the resulting tight simple involutory cork in the
standard ball. After capping, let $N_0=S^4\setminus\Int T$.
By tightness, the complement before capping is built from a collar
of $S^3$ by adding one- and two-handles, with the inclusion of
$S^3$ surjective on fundamental groups
\cite[Definition~1.8 and Remark~1.9]{SteinMS}. Hence $N_0$ is
simply connected and has a handle presentation with indices at
most two. The Mayer--Vietoris sequence gives acyclicity and
therefore contractibility of $N_0$. Simplicity gives a handle
presentation of $T$ with indices at most two and standard ordinary
and twisted doubles \cite[Definition~1.3]{SteinMS}. Reversing
orientation preserves the handle indices.

Mark the pieces by the boundary of $N_0$. Assign $N_0$ to row
$a$, a copy of $-T$ marked by $\tau$ to row $b$, and a separate
copy of $-T$ marked by the identity to each remaining row,
including $*$. Since $\partial N_0=\partial(-T)$ and
$\tau^{-1}=\tau$, the gluing of rows $a$ and $b$ gives
$\Sigma_{ab}$.
Gluing row $a$ to any row other than $a,b$ gives $S^4$. All
remaining pairs of distinct rows give ordinary or twisted doubles
of the simple cork, both standard. Apply
\cite[Proposition~4.3]{SteinAAY} simultaneously to all $r+1$
labels in column $(a,b)$, retaining distinct labels even for
identically marked copies of $-T$. The resulting contractible
Stein pieces preserve every gluing of two distinct labels.

Take boundary sums over all columns in each row to obtain
$D_1,\ldots,D_r,D_*$ on a common marked boundary.
For $a<b$, only column $(a,b)$ contributes a possibly nonstandard
summand to the gluing $X(D_a,D_b)$ in the prescribed markings.
Consequently,
\[
 X(D_a,D_b)\cong\Sigma_{ab},\qquad
 X(D_a,D_*)\cong S^4\quad (1\le a\le r).
\]
The use of $D_*$ avoids any assumption on ordinary doubles of
the modified pieces.

For $1\le a\le r$ and $i\in\Z$, mark $D_a\natural G$ by the
given marking on $D_a$ and $f^{ri+a}$ on $G$. The exponents
$ri+a$ are distinct for distinct pairs $(a,i)$. As in
Corollary~\ref{cor:contact-two}, only finitely many incoming
contact structures occur, so a common $H_n$ suffices. The capping
argument with the standard partner $D_*$ excludes every extension
between distinct labels. The additional twisted double of $G$
is standard in each mixed gluing, giving the stated formula.
\end{proof}

\section{A common exterior for eight torus surgeries}\label{sec:pattern}
Each of the two knot bars contains a pair of surgery tori.
The first surgery changes the companion and the second corrects
the framing of the preferred longitude. Leaving the four polygon
caps unattached during the group calculation permits simultaneous
variation of all eight slopes. The main point is to keep track
of the four polygon circuits before imposing any disk relation.

\subsection{The pieces and the boundary markings}
Use the peripheral parametrizations of \cite[\S2]{Kh}.
For a knot $D$, let $E(D)=S^3\setminus\Int\nu D$, and let
$\mu_D,\lambda_D$ denote the meridian and Seifert longitude,
respectively.

Consider a bundle over a pair of pants with fiber a sphere with
four holes labeled $p,q,y,z$. Regard $z$ as the outer boundary
component. Let $B,C$ be the two positive base generators acting
by $\sigma_1,\sigma_2^2$, respectively, on $p,q,y$.
As in \cite[Lemma~5.1]{AkhStein}, take peripheral loops $x_q,x_y$
about the enclosed holes, based outside the twist curve. Choose
the joining arcs so that the twist curve represents $w=x_qx_y$.
With the convention of the cited lemma, the full twist acts by
\[
  x_q\longmapsto wx_qw^{-1},\qquad x_y\longmapsto wx_yw^{-1}
\]
and fixes the two outside loops. Reversing the twist replaces
$w$ by $w^{-1}$. The permutation image of the bundle
monodromy is generated by $(p\,q)$ and has three orbits
$\{p,q\},\{y\},\{z\}$, as in \cite[p.~3]{AP}.
For the family obtained by replacing $\sigma_2^2$ by
$\sigma_2^{2k}$, see \cite[\S5]{AAPY}. The present construction
corresponds to $k=1$.

The three orbits of the holes determine boundary pieces $0,1,2$,
in the order listed above. The base loop $(BC)^{-1}$ determines
piece $3$. Over $B,C$ the stationary regions give pieces $4,5$
and the rotating regions give pieces $6,7$, respectively.
At the $q$-corner over $C$, attach $D^2\times S^1\times I$ with
disk slope $x_7+2x_0$, where $x_0$ is the hole meridian and
$x_7$ is the circle following the full rotation. Let $O$ denote
the resulting four-manifold.

Before the corner attachment the orbit surface of piece $0$ is
the connected double cover of the base with four boundary
circles. The disk slope projects with degree one on the orbit
surface of piece $0$ and degree two on the orbit surface of
piece $7$. The attachment therefore caps one boundary circle
of the double cover and introduces an exceptional fiber of
order two in piece $7$. The half-turn over $B$ already gives
an exceptional fiber of order two in piece $6$. Thus each of
pieces $0$ through $5$ is the product of a circle with a pair
of pants, and pieces $6,7$ are Seifert manifolds with annulus
base and one exceptional fiber of order two \cite[\S2.1]{Kh}.

A \emph{bar} joins two boundary pieces of $O$. The label of a bar
records the two pieces. For bar $67$ use the product cobordism
between the two cable spaces. For bar $45$ use
$S^1\times F_{1,1}\times I$, where $F_{1,1}$ is a once-punctured
torus. Cut the two ends of $F_{1,1}\times I$ along curves meeting
once under projection to $F_{1,1}$. For the \emph{knot bars}
$03$ and $12$ use $S^1_\theta\times H(D)$, where $H(D)$ is the
exterior in a ball of two zero-framed parallel copies of a long
knot with closure $D$ in $S^3$.

Let $P$ be a disk with two holes and outer boundary $\partial_oP$.
Inside the common tube of the two strands the exterior is $P\times I$.
The exterior of the tube is $E(D)$, since closing the long knot
adds only an annular collar. Choose based strand meridians $a,b$
so that the outer circle of $P$ represents $ab$. Then
\begin{equation}\label{eq:barpath}
 H(D)=(P\times I)\cup_{\partial_oP\times I} E(D),
 \qquad
 \pi_1H(D)=F(a,b)*_{ab=\mu_D}\pi_1E(D).
\end{equation}

The two strand annuli in the genus-two surface $\partial H(D)$
have cores $a,b$.
The complement of the open annuli is a four-holed sphere.
To specify the separating curve, use the zero framing of $D$.
Let $\gamma$ be the basing arc for $a$ in $P$ from a point
$p\in\partial_oP$ to the first inner boundary circle.
In the annulus of $\partial E(D)$ complementary to
$\partial_oP\times I$, choose a spanning arc from $(p,0)$
to $(p,1)$ whose closure along $\{p\}\times I$ represents
$\lambda_D$ up to orientation. The spanning arc and the two
copies of $\gamma$ in $P\times\{0,1\}$ join the two end
circles of the first strand.
The third boundary circle of a regular neighborhood of the
joined arc and the two end circles in the four-holed sphere
is the core of the separating annulus. The end meridians occur
with opposite orientations. Sliding the basing arcs across
$\gamma\times I$ shows that the two basing paths differ by
$\lambda_D^{\pm1}$. Hence the separating circle represents
\[
             a\lambda_D^{\pm1}a^{-1}\lambda_D^{\mp1}
              =[a,\lambda_D^{\pm1}]
\]
up to conjugacy and inversion \cite[\S2.4]{Kh}. Removing the
interiors of the three annuli leaves the two attaching pairs
of pants.

\subsection{Shear coefficients of the attaching maps}\label{sec:marking-table}
The following choice of shears realizes the data in
\cite[Tables~1--2]{Kh}. Let $x_i$ denote the fiber of piece $i$.
At an ordinary leg take the neighboring fiber as section. At
$13,23$ use $x_8=(x_1+x_3)/2$ and $x_9=(x_2+x_3)/2$,
respectively, from either side. The adjacent primitive fibers
have determinant of absolute value two and agree modulo two.
Hence $x_8$ and $x_9$ are integral. For pieces $6,7$ remove
the exceptional fibers first. Use sections $x_{10},x_{11}$ for
which $2x_{10}-x_6$ and $2x_{11}-x_7$ are the meridians to
be restored.

In the table, the triple $(r,s,t)$ gives the indices of the
sections in leg order. The product sections are $x_r-h_r x_i$,
$x_s-h_s x_i$ and $x_t-h_t x_i$. For each of bars $03,12,45$,
join the first two legs within each row and join the last legs
across the two rows. For bar $67$, join corresponding legs in
the two rows.
\[
\begin{array}{c@{\qquad}c@{\qquad}c@{\qquad}c}
\toprule
\text{bar}&i&(r,s,t)&(h_r,h_s,h_t)\\
\midrule
03&0&(3,6,5)&(2,0,1)\\
  &3&(8,9,0)&(1,0,0)\\[2pt]
12&1&(4,7,8)&(1,0,0)\\
  &2&(4,5,9)&(0,0,1)\\[2pt]
45&4&(1,6,2)&(1,0,1)\\
  &5&(0,7,2)&(2,0,-1)\\[2pt]
67&6&(0,4,10)&(0,0,1)\\
  &7&(5,1,11)&(1,1,0)\\
\bottomrule
\end{array}
\]
The sums of the shear coefficients equal the relative Euler
numbers $3,1,1,1,2,1,1,2$ in the indicated order. Thus the change
from an arbitrary product section to the prescribed product
section has total boundary degree zero. Consequently a map from
the pair of pants to the circle realizes the change.
If leg $r$ on $i$ meets leg $s$ on $j$, let
$k=h_r^{(i)}+h_s^{(j)}$. The attaching map sends
\[
        x_i\mapsto\varepsilon x_j,\qquad
        x_r\mapsto\varepsilon(k x_j-x_s).
\]
The sign is $\varepsilon=1$ for identifications within a single
piece and for the identification across $03$, and
$\varepsilon=-1$ otherwise. In the order of the two self-matches
followed by the external match, the twists on $03,12,45$ are
$(2,1,1)$, $(1,0,1)$ and $(1,2,0)$, respectively. All three
twists on $67$ are one. The last identification sends
$2x_{10}-x_6$ to $2(x_{11}-x_7)+x_7=2x_{11}-x_7$ and thus extends
over the exceptional solid tori without contributing a strip
to the boundary.

The remaining strips form four circuits with successive interfaces
\[
 (03,06,57,05),\quad (13,23),\quad (14,17,46),\quad (24,25).
\]
In the ordered bases $(x_r,x_i)$ and $(x_j,x_s)$ the matrix of a
match is $\varepsilon T(k)$, where
$T(k)=\left(\begin{smallmatrix}k&1\\-1&0\end{smallmatrix}\right)$.
At $13,23$ the half-sum relations give the intermediate change
of basis $T(2)$. Omitting signs, the four products in circuit
order, up to cyclic permutation, are
\[
 (T(2)T(1))^2,\quad (T(1)T(2))^2,\quad T(1)^3,\quad T(0)^2 .
\]
Both $T(2)T(1)$ and $T(1)T(2)$ have trace zero and determinant
one, so both squares equal $-I$. Direct multiplication gives
$T(1)^3=T(0)^2=-I$. The single negative match in each circuit
therefore gives return matrix $I$ \cite[(2.2)--(2.3)]{Kh}.

The return matrix alone does not determine the disk slope.
As in \cite[p.~15]{Kh}, fix product coordinates on each strip,
including the origins, and an isotopy from each end map to the
corresponding linear representative. Perform the isotopies in
disjoint end collars. In the resulting trivialization the disk
slope is the circuit traced by a fixed point of the torus.
Inserting a loop of translations in a straightening path can
change the disk slope by a torus class. All comparisons use
the same representatives and isotopy paths, transported through
the unchanged portions of the bars.

Let $X(D_0,D_1)$ denote the closed four-manifold obtained by
using $D_0$ at $03$ and $D_1$ at $12$ and filling the four
circuits in the fixed trivializations. The four copies of
$T^2\times D^2$ are called \emph{polygon caps}.

\subsection{The two surgery curves at each site}\label{sec:companion-curves}
The satellite construction in \cite[\S3.1]{Kh} starts with an
unknot $D_*$ and a crossing circle $J$ of algebraic linking number
zero with $D_*$. Use the four-plat with upper pairings $12,34$,
lower pairings $14,23$ and two positive full twists on $23$.
Place $J$ around $12$ below the twists. Let $U=T(2,1)$ and
replace $\nu J$ by $E(U)$ using
\[
                \mu_J=\lambda_U,\qquad\lambda_J=\mu_U.
\]
Since $U$ and $J$ are unknots, the exchange identifies the solid
torus $E(U)$ with $\nu J$ and extends over the complementary
solid tori. The resulting ambient three-sphere is therefore
identified with the companion $S^3$. For every odd integer $p$,
let $K(p)$ denote the satellite obtained by replacing $U$ by
$T(2,p)$. The definition in \cite[\S3.1]{Kh} treats odd primes
$p\ge5$ and the unknot $K(1)$. Since $\lambda_J$ bounds a disk in $E(J)$
and is identified with the meridian of $T(2,p)$, the ambient
manifold is $S^3$ for every odd $p$.

In $E(U)$ let $A$ be the axis of the two-braid
and $B$ a small meridian of one strand. Choose the meridian disk
away from a page spanning $A$. The link $A\sqcup B$ is therefore
an unlink in $S^3$. With the chosen orientations,
$\operatorname{lk}(A,U)=2$ and $\operatorname{lk}(B,U)=1$.

In each of the two knot bars of $X_*=X(K(1),K(1))$ drill out
$S^1_\theta\times A$ and $S^1_\theta\times B$. Let $R$ denote
the resulting four-manifold and let $\widehat R$ be obtained
from $R$ by removing the interiors of the four polygon caps.
On each companion boundary use the three directions
\[
                   (m,a',b')=(\mu,\theta,\lambda),
\]
where $\lambda$ is the zero longitude in the companion $S^3$.
In the order $A_0,B_0,A_1,B_1$, the first two boundary components
come from bar $03$ and the last two from bar $12$.
Number the polygon circuits $0,1,2,3$ in the order of
Section~\ref{sec:marking-table}. Let $p_i$ be the meridian of
polygon $i$, traced by a fixed point in the chosen product
trivialization. For the two longitudes use a basis of the torus
at the initial interface of the circuit.

\subsection{The fundamental group after drilling}
Drilling a nullhomotopic torus can change the fundamental
group. To compute $\pi_1\widehat R$, first
consider the two bars unaffected by drilling. The relations from
bars $45$ and $67$ suffice to prove that the image of $\pi_1O$
is abelian. The remaining relations can then be evaluated in
additive notation on the image of $\pi_1O$.

\begin{lemma}\label{lem:unchanged}
The image of $\pi_1O$ in the fundamental group of the manifold
obtained by attaching bars $45$ and $67$ to $O$ is abelian.
\end{lemma}
\begin{proof}
The calculation follows \cite[Lemma~2.1]{Kh}. The first step
establishes a commutation relation for squares in the subgroup
generated by $q,y$. The cable identification then gives equality
of the squares of $p$ and $q$. The last step uses the square of
the fiber on piece $5$.

Choose a basepoint near $z$ in the stationary region and ordered
paths to the meridians $p,q,y$ so that the two rotating disks
have boundary words $pq$ and $qy$. Let $b=x_4$ denote the lift
of the first base generator in the calculation on $O$.
As in \cite[(2.4)--(2.5)]{Kh}, the two braid actions and the
corner filling give
\[
 b^{-1}qb=p,\quad b^{-1}pb=pqp^{-1},\quad [b,y]=1,\quad
 x_7=x_5 qy=q^{-2},\quad [q^2,y]=[x_5,p]=1 .
\]
In particular $x_5=(q^3 y)^{-1}$. The four elements $p,q,y,b$
generate the image. The first two relations also give $[b,pq]=1$.

For the duration of the group calculation, let $J=\langle q,y\rangle$.
The first claim is that every square in $J$ commutes with every
conjugate of $y$ in $J$.
The relation $[x_5,p]=1$ gives $ypy^{-1}=q^{-3}pq^3$, and
conjugating $[q^2,y]=1$ by $b^{-1}$ gives $[p^2,y]=1$.
Consequently $[p^2,q^3]=1$. Conjugating the latter relation
by $b^{-1}$ gives $[(pqp^{-1})^2,p^3]=1$, or
$[q^2,p^3]=1$. Thus $p^6$ commutes with both $q^2$ and $q^3$,
hence with $q$. The same argument gives $[q^6,p]=1$.
Both $p^6$ and $q^6$ are central in $\langle p,q,y\rangle$.

Let $t=q^{-3}p^{-3}$. Conjugation by $y$ agrees with conjugation
by $t$ on $p$ and on $pqp^{-1}$, hence on $\langle p,q\rangle$.
Indeed, conjugating $ypy^{-1}=q^{-3}pq^3$ by $b^{-1}$ gives
$y(pqp^{-1})y^{-1}=p^{-2}qp^2$. Also,
$t(pqp^{-1})t^{-1}=q^{-3}p^{-2}qp^2q^3=p^{-2}qp^2$
since $[p^2,q^3]=1$. Thus $t^{-1}y$ commutes with $p,q$
and hence with $t$. In particular, $t^{-1}y$ is central in
$\langle p,q,y\rangle$.
Since $q^2$ commutes with $t$,
\[
 qtq^{-1}=q^3tq^{-3}=p^{-3}q^{-3},
 \qquad (qtq^{-1})t=t(qtq^{-1})=p^{-6}q^{-6}.
\]
Consequently $[qyq^{-1},y]=1$. The elements $q^2,y,qyq^{-1}$
generate an abelian normal subgroup of $J$ of index at most two.
The subgroup contains every square in $J$ and every conjugate of
$y$ in $J$, proving the claim.

The two inner meridians $q,y$ and the regular fiber
$x_7=q^{-2}$ generate the image of piece $7$, so the image is
$J$. The image of piece $6$ contains
$p,q$ and the lift $b$ obtained by moving the base loop to the
rotating disk along a path in the stationary region. Conjugation
along the cable bar identifies the image of piece $6$ with $J$.
The match from leg $4$ of piece $6$ to leg $1$ of piece $7$ has
$k=1$ and $\varepsilon=-1$, so $b$ maps to a conjugate of
$yx_7^{-1}$ in $J$. Since $x_7^{-1}=q^2$ is central in $J$, the commutation
relation for squares gives $[b,p^2]=1$. Consequently
$p^2=b^{-1}q^2b$ and $bp^2b^{-1}=p^2$ imply $p^2=q^2$.
The common square is central in the entire image.

The image of piece $4$ is abelian. The generators reduce to
$b,y,pq$ because the outer meridian is $z=(pqy)^{-1}$ and
the rotating fiber is $b^2pq$. Only the relation $[y,pq]=1$
remains to be checked. The element $t=q^{-3}p^{-3}$ is a central
multiple of $qp$, and $qp$ commutes with $pq$ since $p^2=q^2$
is central. On piece $5$ the equality $x_5^{-1}z=q^2p^{-1}=p$
shows that the image is also abelian, generated by $x_5,p$.

In bar $45$ choose a loop based on the external annulus and
crossing the cut on piece $5$ once. Since the two cutting curves
meet once, the loop can follow a parallel of the cutting curve
on piece $4$, approached from the boundary along an arc avoiding
both cuts. At the opposite end the parallel lies in the pair of
pants on piece $4$. Thus the loop belongs to the transported
image of piece $4$, up to a circle fiber in the same image.
The external strip places $x_5,z$ in the same abelian subgroup.
Consequently conjugation by the loop fixes $x_5,z$ and hence $p$.
Changing the approach paths within piece $5$ has no effect since
the image of piece $5$ is abelian. The self-identification on
piece $5$ sends $p$ to $x_5^2x_7^{-1}$, giving
$p=x_5^2p^2$ and $p=x_5^{-2}$.
Since $p$ is a square in $J$,
$p$ commutes with $y$. The relation $ypy^{-1}=q^{-3}pq^3$
now shows that $p$ commutes with $q^3$, hence with $q$.
Conjugating $[p,y]=1$ by $b$ gives $[q,y]=1$. Finally
$p=x_5^{-2}=q^6y^2$ commutes with $b$, since $q^2$ is
central. Thus $p=q$, and the image is abelian.
\end{proof}

\begin{proposition}\label{prop:free}
For suitable basing paths the eight meridians give a free basis
\[
 \pi_1\widehat R
   = F(m_{A_0},m_{B_0},m_{A_1},m_{B_1},p_0,p_1,p_2,p_3).
\]
The two specified longitudes at each boundary component have
trivial image. After multiplicity-one fillings on any subset of
the components, the remaining meridians freely generate the
fundamental group. In particular,
$\pi_1R=F(m_{A_0},m_{B_0},m_{A_1},m_{B_1})$.
\end{proposition}
\begin{proof}
The calculation separates the relations in the boundary pieces
from the relations arising from the four polygon caps. Before
the caps are attached, the goal is to show that the two drilled
bars contribute a free group of rank four and that the incidence
graph of the bars contributes four additional free generators.

By Lemma~\ref{lem:unchanged}, additive notation is valid in the
image of $\pi_1O$. Let $x$ be the common image of $p,q$, retain
$y$ for the third hole class and let $b=x_4$ and $s=x_2=-2x-y$.
The relevant entries of \cite[Table~1]{Kh} are
\[
\begin{aligned}
 x_3&=4x+y-2b,& x_5&=-3x-y,& x_7&=-2x,\\
 x_8&=2x+y-b,& x_9&=x-b,& x_{10}&=b+x,\qquad x_{11}=-x .
\end{aligned}
\]

Following \cite[proof of Theorem~2.2]{Kh}, call conjugation along
a strip joining two legs of the same piece, with return path
inside the piece, \emph{self-transport}. On piece $5$,
self-transport fixes $s$ and $x_5$. Since $x=s-x_5$, the
attaching map gives
\[
 x=s-x_5=2x_5-x_7=2s.
\]
Consequently $y=-5s$ and $x_5=-s$. Self-transport on piece $2$
fixes $s$ and sends $b$ to $-x_5=s$. Injectivity of conjugation
gives $b=s$. The image of $\pi_1O$ is now cyclic, with
\[
        x_3=s,\qquad x_8=-2s,\qquad x_9=s.
\]
Self-transport on piece $3$ fixes the generator $x_3$, hence
also $x_8$. The attaching map sends $x_8$ to $x_3-x_9=x_8+x$.
Thus $x=2s=0$, so $x_7=x_{11}=0$. The cable identification
sends $x_{10}=3s$ to $x_{11}-x_7=0$. The two relations
$2s=3s=0$ imply $s=0$, proving triviality of the image of
$\pi_1O$. Only the boundary annuli of the two variable bars
enter the calculation.

Either attaching piece generates the group of bar $67$, and
the circle fiber and the two cutting curves generate the group
of bar $45$. Thus both unchanged bar groups have trivial image.
In each drilled bar the attaching pairs of pants kill the circle
factor and the strand meridians $a,b$ of \eqref{eq:barpath}.
In particular, $ab=\mu_{K(1)}$ becomes trivial. Meridional
filling of $K(1)$ gives
\[
 \pi_1\bigl(E(K(1))\setminus\Int\nu(A\sqcup B)\bigr)/
        \langle\!\langle\mu_{K(1)}\rangle\!\rangle
       \cong\pi_1(S^3\setminus(A\sqcup B)).
\]
The ambient identification by the meridian--longitude exchange
carries $A\sqcup B$ to the two-component unlink in the companion
sphere. The quotient is therefore free of rank two.

To exclude further relations, consider the original genus-two
boundary of the three-dimensional factor. The four end meridians
generate the fundamental group of the four-holed sphere and
are trivial after meridional filling. Each strand annulus adds
a path between two end circles. Close each path by an arc on
the four-holed sphere. After filling, the two loops follow
parallels of $D_*$ in the solid torus $E(J)$. Since linking
with $J$ identifies $\pi_1E(J)$ with $\Z$ and
$\operatorname{lk}(D_*,J)=0$, both loops contract in $E(J)$,
away from the drilled curves. Thus the entire original boundary
has trivial image in the unlink group.

The incidence graph has five vertices and eight edges, two for
each bar. A maximal tree containing one edge at each bar leaves
$8-5+1=4$ independent cycles. Let $t_{ij}$ denote passage
through the bar from piece $i$ to piece $j$ for $i<j$. Choose
the standard basing arcs in the two unlink exteriors. The
Seifert--van Kampen theorem gives
\[
 \pi_1\widehat R=
 F(m_{A_0},m_{B_0},m_{A_1},m_{B_1})*
 F(t_{03},t_{12},t_{45},t_{67}).
\]
The companion circle factors are trivial by the attaching
relations, and the zero longitudes are trivial in the unlink
groups.

Choose the connecting paths and the paths around each polygon
in the original boundaries. Since the original boundary groups
have trivial image, the polygon words contain no vertex group
elements. With the orientations of \cite[Theorem~2.2]{Kh},
\[
 (p_0,p_1,p_2,p_3)
       =(t_{67}t_{03},\,t_{12}^{-1},\,t_{67}^{-1},\,t_{45}^{-1}).
\]
The inverse substitutions are
$t_{03}=p_2p_0$, $t_{12}=p_1^{-1}$, $t_{45}=p_3^{-1}$ and
$t_{67}=p_2^{-1}$. Thus the polygon meridians freely generate
the second factor. The two torus directions on each initial
interface lie in the image of $\pi_1O$ and hence are trivial.

On each boundary the inclusion into the cap is surjective on
fundamental groups with kernel generated by the disk slope.
A multiplicity-one filling therefore kills precisely the
corresponding free generator and imposes no other relation.
Filling the four polygon meridians recovers $R$.
\end{proof}

\begin{proof}[Proof of Theorem~\ref{main:drill}]
The bundle has Euler characteristic $(-2)(-1)=2$. All bars,
corner attachments, torus tubes, caps and attaching regions
have Euler characteristic zero. Thus $\widehat R$ and all
closed fillings have Euler characteristic two.

On boundary $j$ denote the meridian and the two longitudes by
$m_j,a_j,b_j$. By Proposition~\ref{prop:free} a primitive disk
slope $d_jm_j+\alpha_ja_j+\beta_jb_j$ maps to $m_j^{d_j}$.
Consequently the group of the filling has the eight generators
$m_j$ and the eight relations $m_j^{d_j}=1$. The asserted free
product follows. A coefficient $d_j=0$ leaves an infinite
cyclic factor, and $|d_j|>1$ leaves a nontrivial finite cyclic
factor. Thus simple connectivity is equivalent to $|d_j|=1$
for every $j$.

Suppose all eight multiplicities are one.
Poincar\'e duality and the universal coefficient theorem give
$H_3=0$ and torsion-free $H_2$. Since the Euler characteristic
is two, $H_2=0$. The Hurewicz theorem gives a degree-one map
from $S^4$, and the homological Whitehead theorem gives a
homotopy equivalence.

Restore the four polygon caps in the fixed markings.
For the fillings $R[k_1,k_2,k_3,k_4]$ the identification
of the companion family requires
control of both the knot type and the preferred longitude.
The following calculation uses the two twists of
\cite[\S3.1]{Kh} with the marking of
\cite[proof of Corollary~3.2]{AP}.
In the convention that $-1/u$ surgery adds $u$ right-handed
full twists, the slopes $\mu_A-u\lambda_A,\mu_B+4u\lambda_B$
for the curves in Figure~\ref{fig:patternlinks} change $U$
to $T(2,2u+1)$. Indeed the first operation appends $2u$
crossings, and the second twists a single strand in a ball.
For an axis of linking number $\ell$, the change in linking
number between the knot and a parallel under $u$ full twists
is $u\ell^2$. Indeed, the signed count of pairs of intersections
of the knot and the parallel with a spanning disk for the axis
is $\ell\cdot\ell$ for each full twist.
The change from the twist about $A$ is $u\cdot 2^2=4u$.
The compensating twist about $B$ contributes $-4u\cdot 1^2=-4u$.
The two changes cancel, so the original gluing to the pattern
uses the preferred longitude after surgery. Both operations are
products with the bar circle and are disjoint from the original
attachments.

The outer longitude is also preserved. In the exterior of
$D_*\cup J$,
$[\lambda_{D_*}]=\operatorname{lk}(D_*,J)[\mu_J]=0$.
The class remains zero after insertion of any companion exterior.
Hence the original outer parallel is still the preferred longitude.
Keep the longitude path and the annular collars fixed as specified
in Section~\ref{sec:pattern}. Applying the same argument at the
second site gives
\begin{equation}\label{eq:family}
 R[-u,4u,-v,4v]\cong X(K(2u+1),K(2v+1)).
\end{equation}
The handle counts for simultaneous multiplicity-one fillings
of $\widehat R$ follow from Proposition~\ref{prop:patterncounts} below.
The construction uses a fixed Heegaard surface in each drilled
knot bar and is independent of the fundamental group of the
closed filling.
\end{proof}

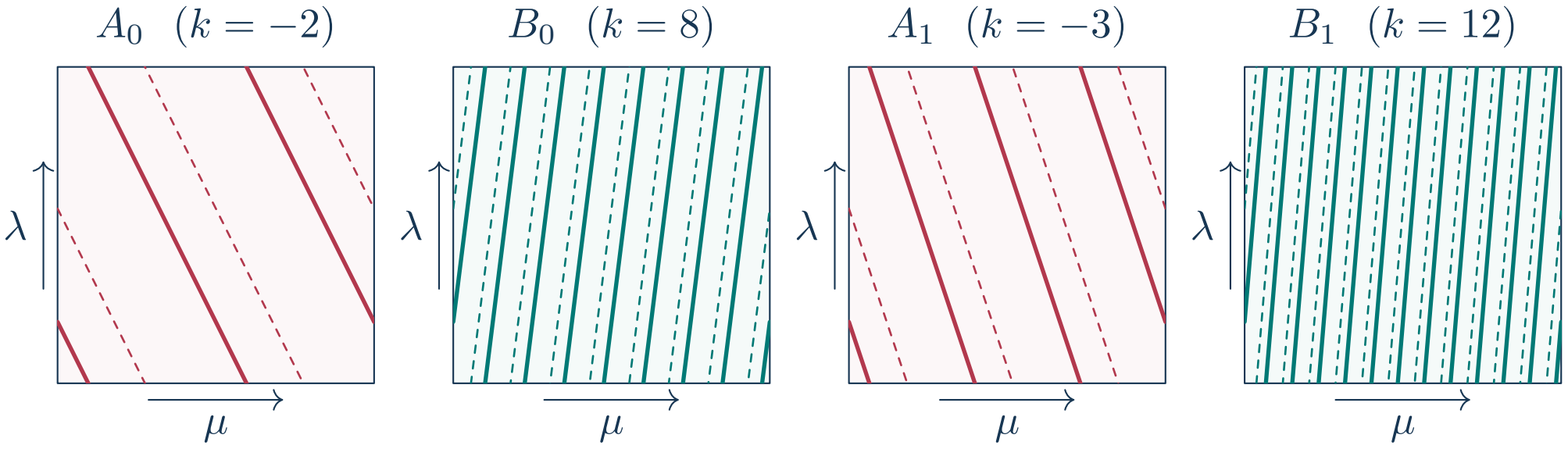
\begin{figure}[htbp]
\centering
\begin{tikzpicture}[x=1cm,y=1cm,font=\small,text=navy,line join=round,line cap=round]
\foreach \pos/\k/\c/\nm in {0/-2/redink/A_0,3.35/8/sea/B_0,6.7/-3/redink/A_1,10.05/12/sea/B_1}{
\begin{scope}[shift={(\pos,0)}]
\node at (1.34,3.02) {$\nm\ \ (k=\k)$};
\draw[draw=navy,fill=\c!4] (0,0) rectangle (2.68,2.68);
\begin{scope}
\clip (0,0) rectangle (2.68,2.68);
\foreach \j in {-12,...,3}{
\draw[\c,line width=1pt] (0,{.52+2.68*\j})--++(2.68,{2.68*\k});
\draw[\c,line width=.5pt,dash pattern=on 1.8pt off 2pt] (0,{1.48+2.68*\j})--++(2.68,{2.68*\k});}
\end{scope}
\draw[->,navy] (.77,-.14)--(1.91,-.14) node[midway,below] {$\mu$};
\draw[->,navy] (-.12,.8)--(-.12,1.88) node[midway,left] {$\lambda$};
\end{scope}}
\end{tikzpicture}
\caption{The four relative two-handles of the $(5,7)$ filling.
Each square lies at constant $\theta$. After identification
of opposite sides, the solid segments form a single circle.
The dashed parallel represents a displacement in the constant
$\lambda$ direction. The second normal is the $\theta$ direction.}
\label{fig:fivehandles}
\end{figure}

\begin{example}\label{ex:57}
With $u=2$ and $v=3$ the four disk slopes, in order, are
\[
 \mu_{A_0}-2\lambda_{A_0},\quad \mu_{B_0}+8\lambda_{B_0},
 \quad \mu_{A_1}-3\lambda_{A_1},\quad \mu_{B_1}+12\lambda_{B_1}.
\]
Figure~\ref{fig:fivehandles} shows the corresponding framed
attaching circles. Omitting the compensating twists would
require a new identification at the companion tori.
\end{example}

\smallskip
\noindent\emph{Comparison with knot replacement in $S^4$.}
Let $E$ be the manifold obtained from $R$ by filling the first three
boundary components as in Example~\ref{ex:57}. Let $(\mu,\theta,\lambda)$
denote the basis at $B_1$. Proposition~\ref{prop:free} gives
\[
 \pi_1 E=\langle\mu\rangle\cong\mathbb Z,\qquad
 \ker\bigl(\pi_1(\partial E)\longrightarrow\pi_1 E\bigr)
       =\mathbb Z\theta\oplus\mathbb Z\lambda .
\]
The first three disk relations eliminate precisely the first
three free generators. The peripheral homomorphism therefore
agrees with the homomorphism in \cite[Theorem~4.1]{AkhZ}.
The normal generation argument of \cite[Theorem~6.3]{AkhAkh}
also applies to all four components of $R$ simultaneously.

For each $i$ choose a knot $D_i\subset S^3$. Attach
$E(D_i)\times S^1_{x_i}$ at the $i$th boundary of $R$ by
\[
 \mu_{D_i}\mapsto\pm\theta_i,\qquad
 x_i\mapsto\lambda_i,\qquad
 \lambda_{D_i}\mapsto m_i+k_i\lambda_i,
\]
where the sign is chosen to reverse boundary orientation and
$k_i$ is any integer. Both the knot meridian and the circle
factor are trivial in the fundamental group of the union.
Since the meridian normally generates the knot group, the entire
knot group has trivial image. The last relation therefore makes
$m_i$ trivial for every $i$. By van Kampen's theorem the union
is simply connected. The Euler characteristic remains two, so
the union is a homotopy four-sphere. For unknots the preferred
longitudes bound meridian disks of the solid torus exteriors.
The construction then recovers $R[k_1,k_2,k_3,k_4]$ with the
specified disk slopes. The argument requires no identification
of $E$ with an exterior in the standard $S^4$.

\section{Framed attaching circles and a periodicity test}
\label{sec:handle-tests}

Let $E$ be a compact oriented four-manifold with a marked boundary
component $T^3$. Let $(m,a,b)$ denote both the coordinates of
period one on $T^3$ and the corresponding coordinate circles.
Let $\Sigma_k$ be the filling of $E$ along $m+kb$. The slope
determines the filling up to diffeomorphism. Indeed, two gluing
maps with the same unoriented disk slope differ on the cap side
by a diffeomorphism of $T^3$ preserving the meridian up to sign.
After isotopy to a linear map, the diffeomorphism extends over
$T^2\times D^2$ by a torus automorphism, a rotation of each
disk depending on the torus coordinates and, for the negative
sign, complex conjugation on the disk \cite[\S2.2]{Larson}.
For the handle description, the marking also determines a
specific normal framing of the attaching circle.

\subsection{The relative handle decomposition of the cap}
Give $N=T^2_{u,v}\times D^2_c$ the product handle decomposition
induced by a disk, two bands and a final disk on the torus.
Glue $\partial N$ to the marked component of $\partial E$ by
$(u,v,c)\mapsto(\pm a,b,m+kb)$ on coordinate circles, choosing
the sign to reverse the boundary orientation. The dual of the
last handle is a relative two-handle. For a choice of origin
$x_0$, the attaching map of the solid torus is
\begin{equation}\label{eq:capchart}
 (s,x,y)\longmapsto x_0+s(m+kb)\pm x a+y b,\qquad
 s\in\mathbb R/\mathbb Z,\quad x^2+y^2\le\epsilon^2.
\end{equation}
The dashed parallel in Figure~\ref{fig:relcap} is obtained by
increasing $y$. In particular, $k$ records winding in the boundary
and contributes no extra twist to the displayed frame.

\definecolor{hink}{HTML}{20354A}
\definecolor{hred}{HTML}{AF364B}
\definecolor{hblue}{HTML}{1B629D}
\definecolor{hteal}{HTML}{00776C}
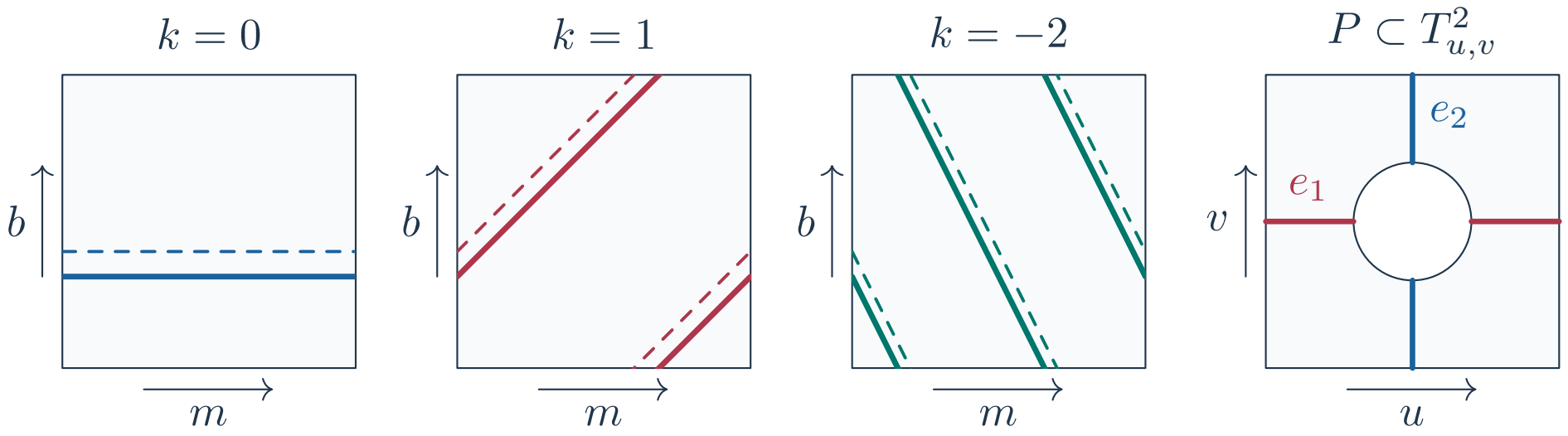
\begin{figure}[htbp]
\centering
\begin{tikzpicture}[x=1cm,y=1cm,font=\small,draw=hink,text=hink,
 line cap=round,line join=round]
\foreach \xx/\kk/\cc in {0/0/hblue,3.15/1/hred,6.3/-2/hteal}{
 \begin{scope}[shift={(\xx,0)}]
  \node at (1.17,2.67) {$k=\kk$};
  \draw[fill=hblue!3] (0,0) rectangle (2.34,2.34);
  \begin{scope}
   \clip (0,0) rectangle (2.34,2.34);
   \foreach \j in {-1,0,1,2}{
    \draw[\cc,line width=1.3pt] (0,{.73+2.34*\j}) -- ++(2.34,{2.34*\kk});
    \draw[\cc,dashed,line width=.72pt] (0,{.93+2.34*\j}) -- ++(2.34,{2.34*\kk});
   }
  \end{scope}
  \draw[->] (.65,-.17)--(1.68,-.17) node[midway,below] {$m$};
  \draw[->] (-.16,.73)--(-.16,1.62) node[midway,left] {$b$};
 \end{scope}
}
\begin{scope}[shift={(9.6,0)}]
 \node at (1.17,2.67) {$P\subset T^2_{u,v}$};
 \draw[fill=hblue!3] (0,0) rectangle (2.34,2.34);
 \draw[fill=white] (1.17,1.17) circle (.47);
 \draw[hred,line width=1.25pt] (0,1.17)--(.7,1.17)
   (1.64,1.17)--(2.34,1.17);
 \draw[hblue,line width=1.25pt] (1.17,0)--(1.17,.7)
    (1.17,1.64)--(1.17,2.34);
 \node[hred,above] at (.34,1.2) {$e_1$};
 \node[hblue,right] at (1.17,2.02) {$e_2$};
 \draw[->] (.65,-.17)--(1.68,-.17) node[midway,below] {$u$};
 \draw[->] (-.16,.73)--(-.16,1.62) node[midway,left] {$v$};
\end{scope}
\end{tikzpicture}
\caption{Relative handles on a marked three-torus. Identify opposite
edges of each square. The first three panels show the framed
attaching circle at fixed $a$. The fourth shows the two arcs
determining the attaching spheres after the two-handle.}
\label{fig:relcap}
\end{figure}

Let $P$ be the torus minus the interior of the final disk. After
attachment of the relative two-handle, the new boundary is
$\partial(P\times D^2_c)$. For the disjoint proper arcs $e_1,e_2$
of Figure~\ref{fig:relcap}, attach the three-handles on
\[
 S_i=\partial(e_i\times D^2_c)
   =(e_i\times S^1_c)\cup(\partial e_i\times D^2_c).
\]
Strips about the arcs in $P$ supply the normal intervals of
$S_i$. Cutting $P$ along both arcs gives a disk. The resulting
boundary is $S^3$, so one four-handle completes the relative
handle decomposition.

For the marked example in \cite[\S10]{SteinAAY}, let
$m=z$, $a=\mu$ and $b=\delta-4z$. In the $(\delta,z)$ plane
the circle and parallel displacement in \eqref{eq:capchart}
have vectors $(k,1-4k)$ and $(1,-4)$, with determinant
$-4k-(1-4k)=-1$. At $k=1$ the circle thus represents $\delta-3z$.
The calculation specifies the cap independently of any identification of the
exterior with a particular handlebody.

\subsection{Periodicity of the surgery coefficient}
A boundary shear sending $m$ to $m+db$ and fixing $a,b$
changes the filling coefficient from $k$ to $k+d$. An extension
of the shear over $E$ therefore yields a diffeomorphism of the
two fillings. The next proposition gives geometric conditions
for an extension with $d=1$ or $d=2$.

Let $T$ denote the coordinate torus $m=0$ in $\partial E$.

\begin{proposition}\label{prop:period-two}
Suppose the $b$-circle on $T$ bounds a smoothly embedded proper
disk in $E$, and the boundary normal framing given by the $a,m$
directions extends over the disk. Then $\Sigma_{k+1}$ is
obtained from $\Sigma_k$ by a Gluck twist along the square-zero
sphere obtained by compressing $T$ along the disk. In particular
$\Sigma_{k+2}\cong \Sigma_{k}$ for every integer $k$. If $T$ bounds a
properly embedded solid torus in $E$ with $b$ as a product
longitude, then $\Sigma_{k+1}\cong \Sigma_{k}$ for all $k$.
\end{proposition}
\begin{proof}
The construction uses a loop of diffeomorphisms of an embedded
three-manifold with boundary component $T$. For a framed
compression, the three-manifold has an additional spherical
boundary component. The induced rotation along the sphere
accounts for the Gluck twist.

Let $V$ be a cooriented three-manifold embedded in $E$
with one boundary component $T$ and possibly other boundary
components in the interior. Use a product neighborhood
$V\times[-1,1]$ meeting $\partial E$ in a strip about $T$, with
the interval increasing in the $m$ direction. Suppose a based
loop $R_t$ of diffeomorphisms of $V$, fixed near all interior
boundary components, acts on $T$ by translation through $dt$ in
the $b$ coordinate. Take a smooth function $\rho$ increasing
from $0$ to $1$ and constant near the endpoints. The map
\[
       (p,s)\longmapsto(R_{\rho(s)}p,s)
\]
extends by the identity over $E$. The boundary restriction is isotopic
to the shear fixing $a,b$ and taking $m$ to $m+db$. Indeed,
the translation function of $m$ has degree $d$ and can be
deformed to the linear function through circle-valued functions
of degree $d$. Every intermediate map is a translation on each
torus. Extending the isotopy over a collar identifies the fillings
with parameters $k$ and $k+d$. For a solid torus with longitude
$b$, rotation in the circle factor gives $d=1$.

Now assume the framed disk hypothesis. Straighten the disk in
a boundary collar. At the inner end of $T\times[0,\eta]$ in
the collar, attach the truncated disk thickened along the
extended $a$ direction. The other frame vector supplies a
coorientation. Compression along the primitive curve $b$
gives, after rounding corners, a solid torus with an open ball
removed. The meridian of the solid torus is $b$. Thus $V$ has
a model $D_b^2\times S_a^1$ with a small round ball removed
about a point of the core, after an interior isotopy of the ball.

Let $S$ be the spherical boundary of $V$. The inward normal in
$V$ and the coorientation of $V$ frame $S$ in $E$. Remove a small
open normal tube of $S$. The truncated $V$ meets the resulting
boundary $S^2\times S^1$ in a single copy of $S^2$ at constant
normal angle. The spherical end now lies on the boundary of
the drilled exterior, so the rotation need not fix the spherical
end. Rotation of $D_b^2$ through angle $2\pi t$ also
rotates the concentric spheres near the puncture through angle
$2\pi t$. Apply the preceding product construction to the
truncated $V$, taking a short arc of the normal circle as the
interval at the spherical end.

The resulting diffeomorphism of the drilled exterior adds $b$
to $m$ on $\partial E$. On $S^2\times S^1$ the sphere rotates
once as the normal parameter traverses the chosen arc, with
the identity on the complement of the arc. A reparametrization
of the rotation by a homotopy gives the Gluck map or the inverse
Gluck map. Thus after attachment of the torus caps the two
sphere exteriors are diffeomorphic with a Gluck twist as the
change of marking. Since $\pi_1(\mathrm{SO}(3))=\mathbb Z/2$,
the two signs give isotopic maps and the square is isotopic
to the identity. Hence $\Sigma_{k+2}\cong\Sigma_k$.
\end{proof}

An infinite family of distinct smooth types obtained by varying
$k$ would therefore preclude a framed compression along $b$.
The triviality of $b$ in $\pi_1E$ alone does not imply the
existence of a framed disk.

Suppose instead that the disk framing differs from the product
framing by one twist. Adjoining a neighborhood of the disk to
the original torus neighborhood gives a fishtail neighborhood,
possibly with reversed orientation, with vanishing cycle $b$.
Gompf's fishtail theorem \cite[Corollary~4.3]{GompfT}, also
stated in \cite[Theorem~2.4]{Larson}, identifies all
multiplicity-one surgeries in the $b$ direction relative to
the boundary of the fishtail neighborhood. Consequently all
$\Sigma_k$ are diffeomorphic.

\subsection{Framings in the drilled companion exteriors}
On each of the four boundary components of $R$ in
Section~\ref{sec:pattern}, consider the longitude $\lambda$ at
constant $\theta$ and fixed meridional angle. Assume that each
proper disk under consideration is straight in the boundary
collar. The \emph{framing difference} of a disk bounded by
$\lambda$ is the winding number of the boundary normal frame
$(\partial_\theta,\partial_\mu)$ relative to a trivialization of
the normal bundle of the disk. Only the parity and the vanishing
of the framing difference will be relevant.

With a framed compression, Proposition~\ref{prop:period-two}
allows changes of slope by even multiples of $\lambda$.
To compare the resulting parity classes, choose $0$ and $-1$
as representatives modulo two. At either companion site the
corresponding braids close to the unknots $T(2,1)$ and $T(2,-1)$.
The comparison must preserve the pattern markings.

At the first site, the two twists for $u=-1$ change the
companion framing by $-4+4=0$ according to the calculation
preceding \eqref{eq:family}. The identity on the pattern side
therefore identifies the preferred longitudes of the two
companions. Each preferred longitude bounds a meridian disk
of the corresponding solid torus exterior. Hence the induced
boundary identification extends to an orientation-preserving
diffeomorphism of the solid tori. Choose the extension to be
a product in a collar. Taking the product with the identity
on $S^1_\theta$ leaves the pattern, the attaching collars and
the polygon straightening paths fixed. The same construction
at the second site is independent of the first. Thus
\begin{equation}\label{eq:unknot-representatives}
 X(0,0)\cong X(-1,0)\cong X(0,-1)\cong X(-1,-1)
\end{equation}
by orientation-preserving diffeomorphisms, without any
compression hypothesis.

\begin{proposition}\label{prop:fourcompression}
On each of the four boundary components the framing difference
of every smoothly embedded proper disk bounded by $\lambda$ is
even. The parity assertion also holds after arbitrary
multiplicity-one fillings of the other components.
If all four longitudes bound smoothly embedded proper disks
of framing difference zero in $R$, every $X(u,v)$ is
orientation-preservingly diffeomorphic to $X_*$. The disks
need not be disjoint.
\end{proposition}
\begin{proof}
The parity can be determined without constructing a compression
disk. A single twist of a normal framing changes the spin structure
induced on the boundary circle. The comparison therefore reduces
to computing the spin structure induced on $\lambda$ by the
specified boundary frame.

Restrict the spin structure of $X_*=R[0,0,0,0]$ to a
constant-$\theta$ copy of $E(K(1))$ in a knot bar, using the circle
direction as normal. The difference from the spin structure
inherited from the ambient $S^3$ lies in $H^1(E(K(1));\Z/2)$ and
vanishes on the entire companion solid torus $E(U)$. Indeed,
the generator $\mu_U$ of $H_1(E(U))$ is identified with
$\lambda_J$, and $\lambda_J$ has linking number zero with $D_*$.
The ambient diffeomorphism induced by the meridian--longitude
exchange therefore identifies the restricted spin structure on
$E(U)$ with the restriction of the standard spin structure of the
companion $S^3$.

Both $A$ and $B$ are unknots in the companion $S^3$. For each
unknot, the zero longitude with the radial and meridional
directions of the tube as transverse frame carries the bounding
spin structure. The Seifert framing on a spanning disk in $S^3$
gives the assertion. The spanning disk need not lie in the
drilled exterior. Restoring the constant $\theta$ direction
gives the four-dimensional frame along $\lambda$. Since
$\lambda$ is zero in $H_1(R)$ by Proposition~\ref{prop:free},
all spin structures on $R$ induce the same spin structure on
$\lambda$ with the specified framing. Every partial filling
under consideration admits a spin structure by completion to a
homotopy sphere, so the same conclusion holds after partial
filling.

A normal framing extending over a proper disk also induces the
bounding spin structure on $\lambda$. The homomorphism
$\pi_1\mathrm{SO}(2)\to\pi_1\mathrm{SO}(4)$ is reduction modulo
two. Hence the two normal framings differ by an even number
of twists.

Suppose now that the four framing differences are zero.
Choose $u_0,v_0\in\{0,-1\}$ congruent to $u,v$, respectively,
modulo two. The change of the four coefficients from $X(u,v)$
to $X(u_0,v_0)$ is
\[
  \bigl(u-u_0,\,4(u_0-u),\,v-v_0,\,4(v_0-v)\bigr).
\]
Every entry is even. Apply Proposition~\ref{prop:period-two}
successively at the four components, filling the other three
at the current slopes. Each step uses only the disk at the
chosen component. Thus $X(u,v)\cong X(u_0,v_0)$, and
\eqref{eq:unknot-representatives} gives $X(u_0,v_0)\cong X_*$.
\end{proof}

For example, under the four disk hypotheses,
\[
 X_{5,7}\cong R[-2,8,-3,12]\cong R[0,0,1,-4]
          =X(0,-1)\cong X_* .
\]
If two members of the companion family have distinct
oriented smooth types, at least one of the four fixed longitudes
admits no smoothly embedded proper disk in $R$ of framing
difference $0$ or $\pm1$. Indeed, parity excludes both unit
differences, and four zero-framed compressions would identify
every member with $X_*$.

\subsection{The unknotted torus}
For comparison, consider the Clifford torus in the equator
$S^3\subset S^4$. The two complementary solid tori in $S^3$
determine the two zero-linking directions. Let $b$ be a product
longitude of a chosen solid torus. Removing an open normal
neighborhood of the Clifford torus leaves a smaller solid torus
with boundary $T$ in the exterior $E_U$.
Proposition~\ref{prop:period-two} therefore identifies every
filling $E_U(m+kb)$ with $E_U(m)=S^4$, recovering the special
case of Montesinos' theorem \cite{Montesinos} discussed in
\cite[Theorem~5.1]{Larson}.

\begin{figure}[htbp]
\centering
\begin{tikzpicture}[x=1cm,y=1cm,font=\small,draw=hink,text=hink,
 line cap=round,line join=round,
 over/.style={preaction={draw=white,line width=4.7pt}}]
\foreach \dx in {0,6.4} {
 \begin{scope}[shift={(\dx,0)}]
  % At both crossings of each pair, upper beats left, left beats
  % right, and right beats upper.
  \draw[hblue,line width=1.25pt] (-.866,-.5) circle (1.225);
  \draw[hblue,line width=1.25pt,over] (.866,-.5) circle (1.225);
  \draw[hred,line width=1.25pt,over] (0,1) circle (1.225);
  \begin{scope}
   \clip (-.13,-1.65) rectangle (.13,.58);
   \draw[hblue,line width=1.25pt,over] (-.866,-.5) circle (1.225);
  \end{scope}
  \begin{scope}
   \clip (1.01,.10) rectangle (1.50,1.03)
    (-.62,-.43) rectangle (-.12,.07);
   \draw[hblue,line width=1.25pt,over] (.866,-.5) circle (1.225);
  \end{scope}
  \fill[hink] (-.866,-1.725) circle (2.7pt);
  \fill[hink] (.866,-1.725) circle (2.7pt);
  \node[hred,right] at (.65,2.14) {$0$};
  \node[hblue,below] at (-.866,-1.82) {$u$};
  \node[hblue,below] at (.866,-1.82) {$v$};
 \end{scope}
}
\begin{scope}[shift={(6.4,0)}]
 \foreach \side in {-1,1} {
   \draw[hteal,line width=1.18pt] ({2.09*\side},-.5)
        ellipse (.49 and .22);
   \draw[hteal,line width=1.18pt,over] ({2.09*\side},-.5)
      ++(0,.22) arc[start angle=90,end angle=155,x radius=.49,y radius=.22];
   \draw[hteal,line width=1.18pt,over] ({2.09*\side},-.5)
      ++(0,.22) arc[start angle=90,end angle=25,x radius=.49,y radius=.22];
   \begin{scope}
    \clip ({2.09*\side-.14},-.94) rectangle ({2.09*\side+.14},-.59);
    \draw[hblue,line width=1.25pt,over] ({.866*\side},-.5) circle (1.225);
   \end{scope}
   \node[hteal] at ({2.52*\side},-.06) {$0$};
 }
\end{scope}
\draw[->,thick] (2.46,.36)--(3.58,.36);
\node at (0,-2.58) {$T^2\times D^2$};
\node at (6.4,-2.58) {One three-handle and one four-handle};
\end{tikzpicture}
\caption{Handle decomposition for the unknotted torus, beginning
with the cap, following
\cite[Figure~4]{Larson}. Dots indicate one-handles. The red
commutator has framing zero. On the right the two small meridians
also have framing zero. The higher handles are specified in the
text.}
\label{fig:clifford-control}
\end{figure}
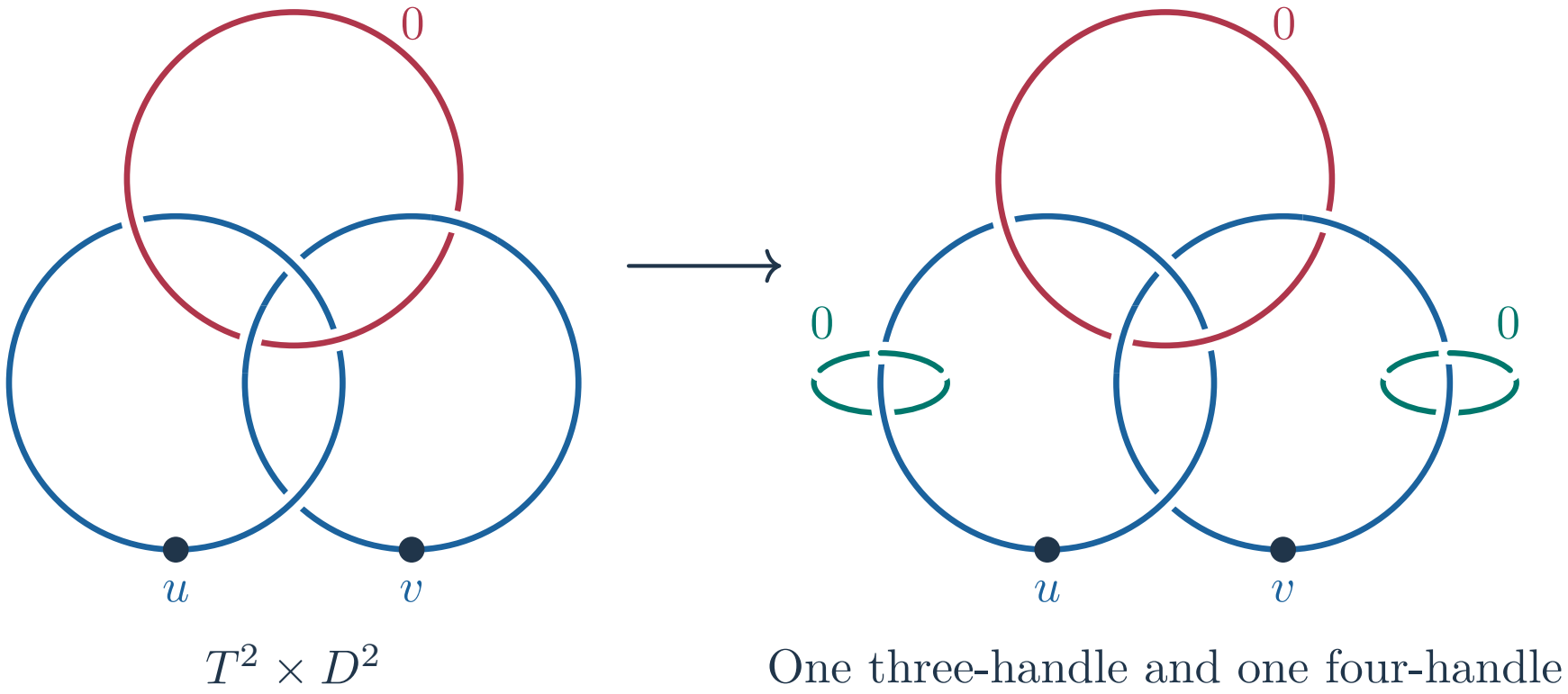

Figure~\ref{fig:clifford-control} gives the corresponding
absolute handle presentation. In the left diagram, two components
of the Borromean rings are dotted. The third component closes
the bands of the punctured torus with the surface framing.
Add a small zero-framed meridian to each dotted circle. Before
cancelling each one-handle with the corresponding meridian
two-handle, slide all other strands passing through the foot over
the small meridian to remove the passages through the foot.
Cancellation deletes the dotted circle and meridian, preserving
the framing of the remaining component. The result is a
zero-framed unknot. Attach a three-handle along
$\{*\}\times S^2$ in the resulting $S^1\times S^2$ and a final
four-handle. The handles dual to the two meridian handles and
the last two handles give an exterior with a single zero-handle,
a single one-handle and two two-handles. A general marked exterior
need not admit the same presentation.

\section{Uniform handle decompositions}\label{sec:patternhandles}

To bound the number of handles uniformly, choose a Heegaard
splitting of the three-dimensional factor of each drilled knot
bar before varying the filling slopes. Only two compression
disks in each bar depend on the slopes. Attaching the pair of
pants directly along the outer annulus gives genus eight. A
second decomposition of genus nine keeps the cutting disks of
the pair of pants separate. For the companion family,
Part~II \cite[\S3.1]{PartII} uses the genus-nine presentation
to specify the sixty-six two-handle attaching maps.

The construction uses the marked pieces of
\cite[\S\S2.1--2.4]{Kh}. For a related construction from a cyclic
multisection complement $M_{g,p}$, see Akbulut, Akhmedov and
Y{\i}ld{\i}z \cite[Theorem~1.1]{AAYHandles}. For the present
bundle over a pair of pants, the handle count also includes the
corner and the four bars.

\begin{proposition}\label{prop:patterncounts}
Fill the four companion boundaries of $\widehat R$ along
arbitrary multiplicity-one slopes and the four polygon
boundaries along arbitrary primitive slopes. The resulting
manifold admits product handle presentations with counts
\[
                     (1,2g+11,4g+30,2g+26,8)
\]
in increasing order of index for both $g=8$ and $g=9$.
In particular, the counts $(1,27,62,42,8)$ suffice for all
members of the companion family.
\end{proposition}

The product of a handle of index $j$ with an interval has
index $j+1$ relative to both ends and index $j$ with both ends
free. The product with a circle contributes one handle of
index $j$ and one handle of index $j+1$. For example, relative to both ends of $I$, the
attaching region of $D^j\times D^l\times I$ is
\[
 \big((\partial D^j\times I)\cup(D^j\times\partial I)\big)
                  \times D^l.
\]
Transporting the entire $D^l$ factor through the end maps
specifies the framed parallel of each attaching circle.

\subsection{The bundle and the corner attachment}
Cut a disk with three holes along the arcs of
Figure~\ref{fig:patternproducts}. The arcs are the cocores of
the three fiber bands. Use narrow rectangular neighborhoods of
the arcs as bands. In each rectangle the core runs transversely
between the two copies of the cut, meeting the green arc once.
Use the resulting disk and three bands over the base disk, then
attach the fiber over the two base bands.
At the first foot of either band use the identity. At the second
foot rotate the indicated subdisk through $\pi$ or $2\pi$
counterclockwise, reducing the rotation smoothly to zero across
the outer collar of the subdisk. The rotations give the return
maps at $B$ and $C$, respectively. The product of the core of a
base band and the core of a fiber band is a rectangle. The end
edges are the transverse core and the transported core. The
other two edges follow the feet through the base band. The two
band widths determine the framing. The three fiber bands and
two base bands contribute five one-handles, and the six
rectangles contribute six two-handles, giving the counts
$(1,5,6,0,0)$.

\definecolor{patink}{HTML}{243952}
\definecolor{patblue}{HTML}{1B629D}
\definecolor{patred}{HTML}{AF364B}
\definecolor{patgreen}{HTML}{00776C}
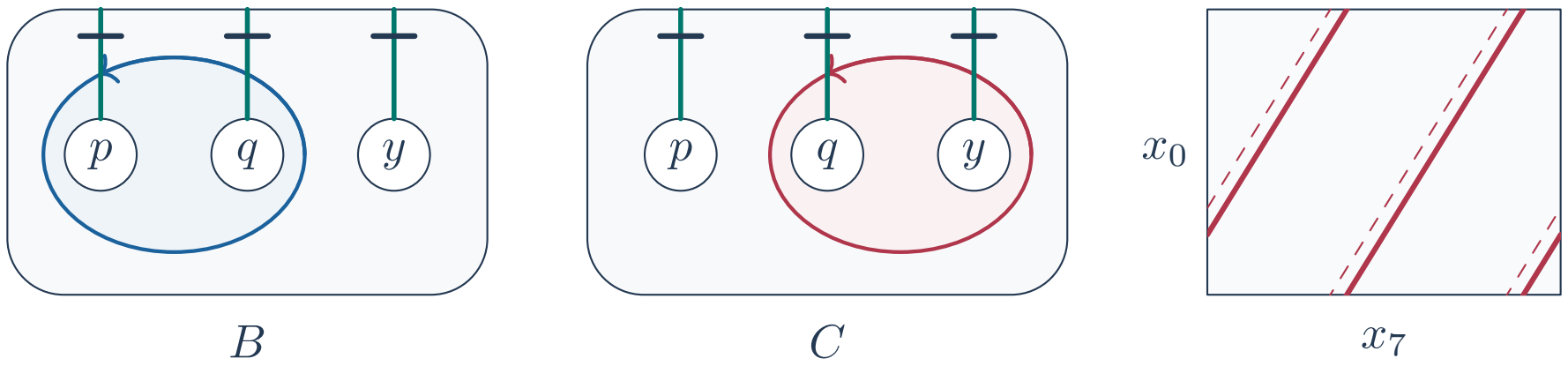
\begin{figure}[htbp]
\centering
\begin{tikzpicture}[x=1cm,y=1cm,font=\small,draw=patink,text=patink,
 line cap=round,line join=round]
\foreach \dx/\cx/\col/\lab in {0/1.25/patblue/B,4.35/2.35/patred/C}{
\begin{scope}[shift={(\dx,0)}]
 \draw[rounded corners=12pt,fill=patink!3] (0,0) rectangle (3.6,2.14);
 \draw[\col,fill=\col!7,thick] (\cx,1.05) ellipse (.98 and .73);
 \draw[\col,->,thick] ({\cx+.98},1.05)
   arc[start angle=0,end angle=125,x radius=.98,y radius=.73];
 \foreach \x/\nam in {.7/p,1.8/q,2.9/y}{
   \draw[fill=white] (\x,1.05) circle (.27);
   \node at (\x,1.05) {$\nam$};
   \draw[patgreen,line width=1.05pt] (\x,1.32)--(\x,2.14);
   \draw[patink,line width=1.2pt] ({\x-.155},1.94)--({\x+.155},1.94);
 }
 \node at (1.8,-.35) {$\lab$};
\end{scope}}
\begin{scope}[shift={(9,0)}]
  \draw[fill=patblue!3] (0,0) rectangle (2.65,2.14);
  \begin{scope}
   \clip (0,0) rectangle (2.65,2.14);
   \foreach \n in {0,1,2}{
    \draw[patred,line width=1.15pt] (0,{.45-2.14*\n})--++(2.65,4.28);
    \draw[patred,dashed] (0,{.65-2.14*\n})--++(2.65,4.28);
   }
  \end{scope}
  \node at (1.33,-.35) {$x_7$};
  \node[left] at (0,1.07) {$x_0$};
\end{scope}
\end{tikzpicture}
\caption{The green arcs are band cocores. The short dark
segments are transverse cores. The motion at $B$ is a half-turn
and the motion at $C$ is a full turn. In the corner on the
right, opposite sides are identified and the dashed parallel
uses the $x_0$ direction.}
\label{fig:patternproducts}
\end{figure}

In the rotating coordinates at the $q$-corner of $C$ attach
$D^2\times S^1\times I$ along $\partial D^2\times S^1\times I$.
Use $x_7+2x_0$ for the disk boundary and $x_0$ for the circle.
The free interval thickens the interface. The attachment adds
a two-handle and a three-handle, completing the construction of $O$.

\subsection{Attaching the bars}
Use the ordered legs, shears and exceptional meridians of
Section~\ref{sec:marking-table}. For bar $67$ the product of a
circle with a pair of pants has counts $(1,3,2,0)$. Filling the
exceptional solid torus along $2x_{10}-x_6$ adds a two-handle
and a three-handle, giving $(1,3,3,1)$. The product of the
resulting cable space with an interval relative to both ends
contributes $(0,1,3,3,1)$.

For each remaining bar let $H$ denote the three-dimensional
factor, with the boundary decomposition into two attaching
pairs of pants and three annuli specified in
Section~\ref{sec:pattern}. In particular, the external annulus
of a knot bar has the separating core described after
\eqref{eq:barpath}. Choose a Heegaard splitting of genus $g$
with $\partial H$ the entire negative boundary of one compression
body and a handlebody on the other side.

First complete the collars of the two attaching pairs of pants
to a collar of $\partial H$. Each annulus is $S^1\times I$
relative to both ends, thickened by a free interval. The three
annuli contribute three one-handles and three two-handles.
Next attach the $g-2$ one-handles of the compression body,
followed by the $g$ two-handles along a complete meridian
system of the upper handlebody with the surface framings and
the final three-ball. The counts relative to the two pairs of
pants are $(0,g+1,g+3,1)$. Taking the circle product gives
\begin{equation}\label{eq:barcount}
                   (0,g+1,2g+4,g+4,1).
\end{equation}
For the product bar $45$ use $g=2$.

\subsection{The fixed Heegaard surface}
In $H(K(1))$ remove neighborhoods of the braid axis and the
small meridian of the companion as in \cite[\S3.1]{Kh}. Let
$R_3$ denote the resulting three-manifold, with boundary
components of genera $2,1,1$. The drilled bar is
$S^1_\theta\times R_3$. First reduce the companion fillings
to products with $S^1_\theta$. Write the two disk slopes as
\[
           m_i+\alpha_i\theta+\beta_i\lambda_i,\qquad i=A,B,
\]
using the local labels in either bar and orienting each slope
to have meridional coefficient one. In the proof of
Proposition~\ref{prop:free}, the quotient of $\pi_1 R_3$
onto the unlink group kills the entire genus-two boundary
group and both $\lambda_i$. The images of $m_A,m_B$ freely
generate the quotient. Sending the two generators to
$-\alpha_A,-\alpha_B$ gives an integral cohomology class
on $R_3$. Represent the class by a smooth map
$h\colon R_3\to\mathbb R/\Z$. On the genus-two boundary the
restriction is nullhomotopic, and on each torus the restriction
is homotopic to the linear map of degrees $(-\alpha_i,0)$
in the basis $(m_i,\lambda_i)$. Realize the homotopies in
disjoint boundary collars so that $h$ vanishes near the
genus-two boundary and agrees with the indicated linear maps
on smaller torus collars, independently of the collar coordinate.
The orientation-preserving diffeomorphism
\[
                 (\theta,z)\longmapsto(\theta+h(z),z)
\]
extends by the identity across the rest of $\widehat R$.
On the $i$th torus the meridian maps to $m_i-\alpha_i\theta$
and both $\theta$ and $\lambda_i$ remain fixed. The new
disk slope is therefore $m_i+\beta_i\lambda_i$.
Consequently the product fillings give the prescribed manifold
by the extension over the cap in Section~\ref{sec:handle-tests}.
The polygon markings remain fixed.

Fix a Heegaard surface of genus $g$ with $\partial R_3$ entirely
on the compression-body side. After the two product fillings,
each negative torus collar becomes a solid torus. Cutting along
the two meridian disks of the solid tori and the original
compression-body cocores leaves a genus-two collar and balls.
Absorbing the balls along a tree of joining handles yields a
compression body with the same positive surface and a single
negative component. Thus \eqref{eq:barcount} applies to both
knot bars with the same value of $g$.

\begin{lemma}\label{lem:nine}
The drilled piece $R_3$ admits Heegaard splittings of genera
eight and nine with all three boundary components on the
compression-body side.
\end{lemma}
\begin{proof}
Let $P$ again denote the disk with two holes in
\eqref{eq:barpath}. The genus bound follows from bridge
presentations of two fixed links. The bridge disks give handle
decompositions of the two link exteriors. Counting the additional
handles needed to join the exteriors and to attach $P\times I$
then gives a splitting of $R_3$.

To construct $R_3$, glue the two link exteriors of
Figure~\ref{fig:patternlinks} along the companion torus by the
meridian--longitude exchange. Next attach $P\times I$ along
the outer annulus $\partial_oP\times I$ to a meridional annulus
about $D_*$, as in \cite[(2.6)]{Kh}.

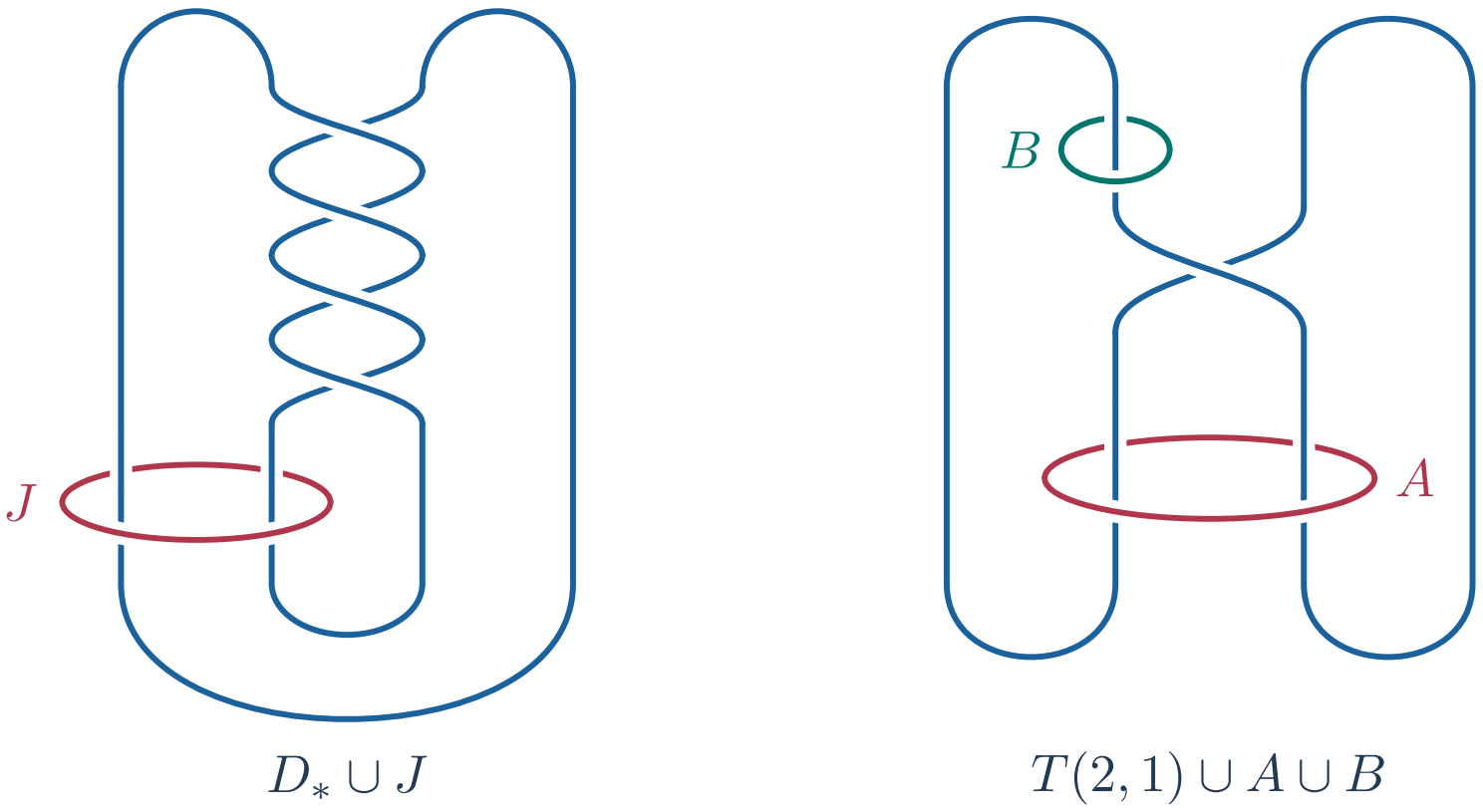
\begin{figure}[htbp]
\centering
\begin{tikzpicture}[x=1cm,y=1cm,font=\small,draw=patink,text=patink,
 line cap=round,line join=round,
 strand/.style={patblue,line width=1.12pt},
 front/.style={preaction={draw=white,line width=4.2pt,line cap=butt}}]
\begin{scope}
  \foreach \j in {0,2}{
    \draw[strand] (\j,3.3) arc[start angle=180,end angle=0,radius=.5];
  }
  \draw[strand] (0,3.3)--(0,0) .. controls (0,-1.2) and (3,-1.2) .. (3,0)--(3,3.3);
  \foreach \j in {0,1,2,3}{
   \begin{scope}[shift={(0,{3.3-.56*\j})}]
    \draw[strand] (2,0).. controls (2,-.24) and (1,-.32).. (1,-.56);
    \draw[strand,front] (1,0).. controls (1,-.24) and (2,-.32).. (2,-.56);
   \end{scope}
  }
  \draw[strand] (1,1.06)--(1,0) arc[start angle=180,end angle=360,x radius=.5,y radius=.34] --(2,1.06);
  \draw[patred,line width=1.1pt] (-.39,.54) arc[start angle=180,end angle=0,x radius=.89,y radius=.25];
  \foreach \j in {0,1}{\draw[strand,front] (\j,.63)--(\j,.98);}
  \draw[patred,line width=1.1pt,front] (-.39,.54) arc[start angle=180,end angle=360,x radius=.89,y radius=.25];
  \node[patred,left] at (-.42,.54) {$J$};
  \node at (1.5,-1.29) {$D_*\cup J$};
\end{scope}
\begin{scope}[shift={(6.6,0)}]
  \draw[strand] (0,3.3) .. controls (0,3.9) and (-1.12,3.9).. (-1.12,3.3)
      --(-1.12,0).. controls (-1.12,-.65) and (0,-.65)..(0,0)--(0,1.67);
  \draw[strand] (1.25,3.3) .. controls (1.25,3.9) and (2.37,3.9).. (2.37,3.3)
      --(2.37,0).. controls (2.37,-.65) and (1.25,-.65)..(1.25,0)--(1.25,1.67);
  \draw[strand] (0,3.3)--(0,2.5) (1.25,3.3)--(1.25,2.5);
  \draw[strand] (1.25,2.5).. controls (1.25,2.1) and (0,2.07) .. (0,1.67);
  \draw[strand,front] (0,2.5).. controls (0,2.1) and (1.25,2.07) .. (1.25,1.67);
  \draw[patred,line width=1.1pt] (-.47,.7) arc[start angle=180,end angle=0,x radius=1.095,y radius=.27];
  \foreach \j in {0,1.25}{\draw[strand,front] (\j,.79)--(\j,1.2);}
  \draw[patred,line width=1.1pt,front] (-.47,.7) arc[start angle=180,end angle=360,x radius=1.095,y radius=.27];
  \draw[patgreen,line width=1.1pt] (-.36,2.88) arc[start angle=180,end angle=0,x radius=.36,y radius=.21];
  \draw[strand,front] (0,2.96)--(0,3.21);
  \draw[patgreen,line width=1.1pt,front] (-.36,2.88) arc[start angle=180,end angle=360,x radius=.36,y radius=.21];
  \node[patgreen,left] at (-.35,2.88) {$B$};
  \node[patred,right] at (1.72,.7) {$A$};
  \node at (.62,-1.29) {$T(2,1)\cup A\cup B$};
\end{scope}
\end{tikzpicture}
\caption{The two fixed links. At left $J$ encloses the first two
strands below the two full twists. At right $A$ encircles both
braid strands and $B$ is a meridian at a different level. The
labels $A,B$ denote the surgery circles.}
\label{fig:patternlinks}
\end{figure}

To specify the bridges and tunnels, number the columns from
left to right at each level. Read a braid from top to bottom,
with $\sigma_i$ taking the incoming strand at $i$ over the
strand at $i+1$. The two links of Figure~\ref{fig:patternlinks}
have the following bridge presentations.
\[
\begin{array}{c|c|c}
 &D_*\cup J & U\cup A\cup B\\
\midrule
 \text{top pairs}&12,34,56&14,23,58,67\\
 \text{word}&\sigma_4^4\sigma_2^{-1}\sigma_3^{-2}\sigma_2^{-1}
       &\sigma_3^{-2}\sigma_4\sigma_5\sigma_4^2\sigma_5\\
 \text{bottom pairs}&12,36,45&14,23,58,67\\
 \text{tunnel feet}&23,45&12,45,78
\end{array}
\]
For example, $36$ joins positions three and six. Use nested
semicircles for nested pairs. In the left column the right
strand of $J$ passes under the first two strands of the four-plat
and returns over the same two strands. In the right column the
right strand of $B$ passes under and then over a single strand.
After the crossing of $U$, the left strand of $A$ passes under
both braid strands and returns over both strands. Contracting the
unused vertical segments recovers the two encircling constructions
of Figure~\ref{fig:patternlinks}.

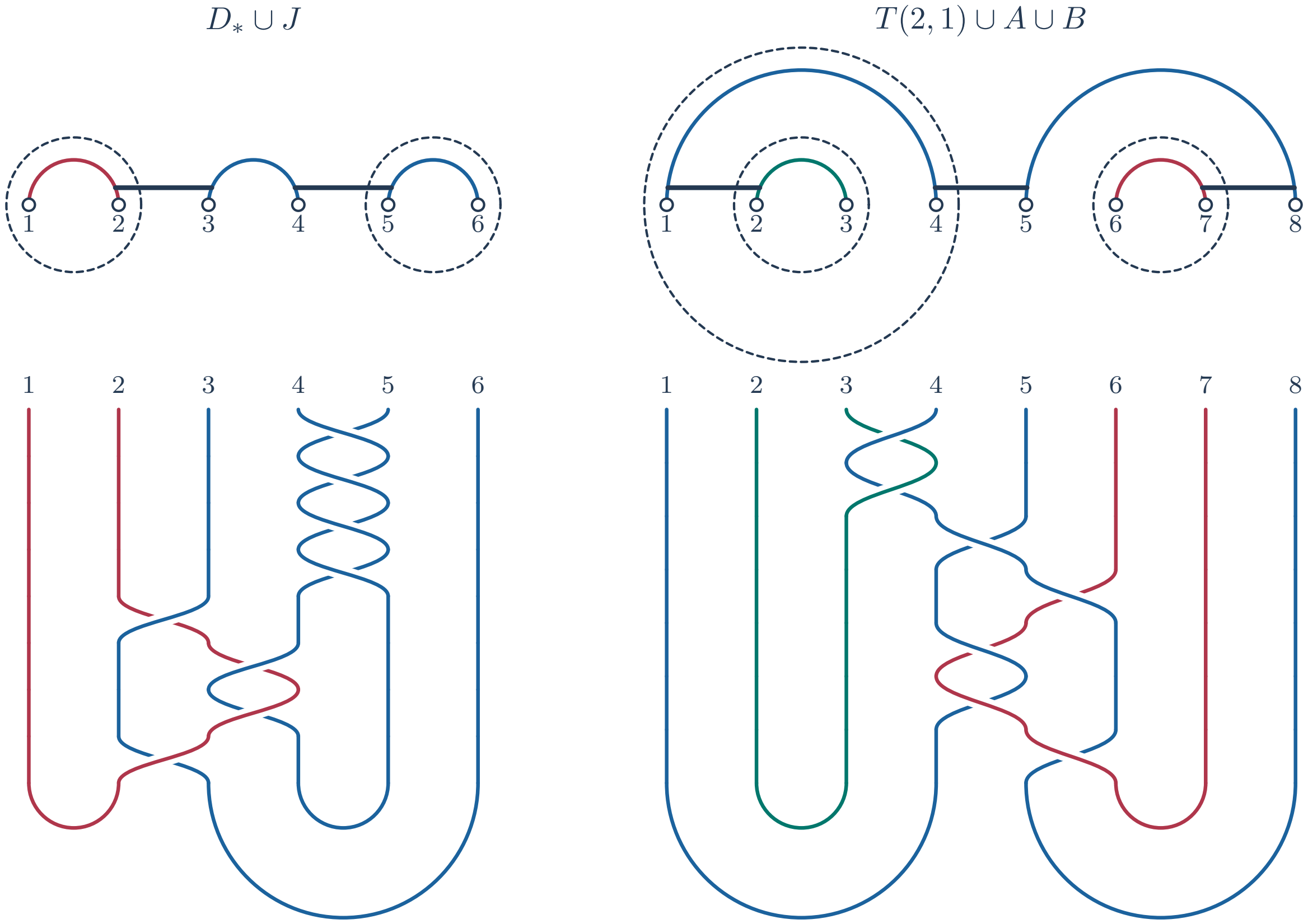
\begin{figure}[htbp]
\centering
\resizebox{.94\linewidth}{!}{%
\begin{tikzpicture}[x=1cm,y=1cm,line cap=round,line join=round,text=patink,strand/.style={line width=1.15pt},front/.style={preaction={draw=white,line width=4.4pt,line cap=butt}}]
\begin{scope}[shift={(0,0)}]
\node[font=\small] at (3.5,4.08) {$D_*\cup J$};
\draw[patred,strand] (1,2.03) arc[start angle=180,end angle=0,radius=0.5];
\draw[patblue,strand] (3,2.03) arc[start angle=180,end angle=0,radius=0.5];
\draw[patblue,strand] (5,2.03) arc[start angle=180,end angle=0,radius=0.5];
\draw[patink,line width=1.5pt] (1.96249,2.22)--(3.03751,2.22);
\draw[patink,line width=1.5pt] (3.96249,2.22)--(5.03751,2.22);
\draw[patink,dash pattern=on 2pt off 1.5pt,line width=.75pt] (1.5,2.03) circle (0.75);
\draw[patink,dash pattern=on 2pt off 1.5pt,line width=.75pt] (5.5,2.03) circle (0.75);
\filldraw[fill=white,draw=patink,line width=.75pt] (1,2.03) circle (.068) node[below=3pt,inner sep=0pt,font=\scriptsize]{1};
\filldraw[fill=white,draw=patink,line width=.75pt] (2,2.03) circle (.068) node[below=3pt,inner sep=0pt,font=\scriptsize]{2};
\filldraw[fill=white,draw=patink,line width=.75pt] (3,2.03) circle (.068) node[below=3pt,inner sep=0pt,font=\scriptsize]{3};
\filldraw[fill=white,draw=patink,line width=.75pt] (4,2.03) circle (.068) node[below=3pt,inner sep=0pt,font=\scriptsize]{4};
\filldraw[fill=white,draw=patink,line width=.75pt] (5,2.03) circle (.068) node[below=3pt,inner sep=0pt,font=\scriptsize]{5};
\filldraw[fill=white,draw=patink,line width=.75pt] (6,2.03) circle (.068) node[below=3pt,inner sep=0pt,font=\scriptsize]{6};
\node[font=\scriptsize,inner sep=0pt] at (1,.026){1};
\node[font=\scriptsize,inner sep=0pt] at (2,.026){2};
\node[font=\scriptsize,inner sep=0pt] at (3,.026){3};
\node[font=\scriptsize,inner sep=0pt] at (4,.026){4};
\node[font=\scriptsize,inner sep=0pt] at (5,.026){5};
\node[font=\scriptsize,inner sep=0pt] at (6,.026){6};
\draw[patred,strand] (1,-0.2500)--(1,-0.7700);
\draw[patred,strand] (2,-0.2500)--(2,-0.7700);
\draw[patblue,strand] (3,-0.2500)--(3,-0.7700);
\draw[patblue,strand] (6,-0.2500)--(6,-0.7700);
\draw[patblue,strand] (5,-0.2500) .. controls (5,-0.4736) and (4,-0.5464) .. (4,-0.7700);
\draw[patblue,strand,front] (4,-0.2500) .. controls (4,-0.4736) and (5,-0.5464) .. (5,-0.7700);
\draw[patred,strand] (1,-0.7700)--(1,-1.2900);
\draw[patred,strand] (2,-0.7700)--(2,-1.2900);
\draw[patblue,strand] (3,-0.7700)--(3,-1.2900);
\draw[patblue,strand] (6,-0.7700)--(6,-1.2900);
\draw[patblue,strand] (5,-0.7700) .. controls (5,-0.9936) and (4,-1.0664) .. (4,-1.2900);
\draw[patblue,strand,front] (4,-0.7700) .. controls (4,-0.9936) and (5,-1.0664) .. (5,-1.2900);
\draw[patred,strand] (1,-1.2900)--(1,-1.8100);
\draw[patred,strand] (2,-1.2900)--(2,-1.8100);
\draw[patblue,strand] (3,-1.2900)--(3,-1.8100);
\draw[patblue,strand] (6,-1.2900)--(6,-1.8100);
\draw[patblue,strand] (5,-1.2900) .. controls (5,-1.5136) and (4,-1.5864) .. (4,-1.8100);
\draw[patblue,strand,front] (4,-1.2900) .. controls (4,-1.5136) and (5,-1.5864) .. (5,-1.8100);
\draw[patred,strand] (1,-1.8100)--(1,-2.3300);
\draw[patred,strand] (2,-1.8100)--(2,-2.3300);
\draw[patblue,strand] (3,-1.8100)--(3,-2.3300);
\draw[patblue,strand] (6,-1.8100)--(6,-2.3300);
\draw[patblue,strand] (5,-1.8100) .. controls (5,-2.0336) and (4,-2.1064) .. (4,-2.3300);
\draw[patblue,strand,front] (4,-1.8100) .. controls (4,-2.0336) and (5,-2.1064) .. (5,-2.3300);
\draw[patred,strand] (1,-2.3300)--(1,-2.8500);
\draw[patblue,strand] (4,-2.3300)--(4,-2.8500);
\draw[patblue,strand] (5,-2.3300)--(5,-2.8500);
\draw[patblue,strand] (6,-2.3300)--(6,-2.8500);
\draw[patred,strand] (2,-2.3300) .. controls (2,-2.5536) and (3,-2.6264) .. (3,-2.8500);
\draw[patblue,strand,front] (3,-2.3300) .. controls (3,-2.5536) and (2,-2.6264) .. (2,-2.8500);
\draw[patred,strand] (1,-2.8500)--(1,-3.3700);
\draw[patblue,strand] (2,-2.8500)--(2,-3.3700);
\draw[patblue,strand] (5,-2.8500)--(5,-3.3700);
\draw[patblue,strand] (6,-2.8500)--(6,-3.3700);
\draw[patred,strand] (3,-2.8500) .. controls (3,-3.0736) and (4,-3.1464) .. (4,-3.3700);
\draw[patblue,strand,front] (4,-2.8500) .. controls (4,-3.0736) and (3,-3.1464) .. (3,-3.3700);
\draw[patred,strand] (1,-3.3700)--(1,-3.8900);
\draw[patblue,strand] (2,-3.3700)--(2,-3.8900);
\draw[patblue,strand] (5,-3.3700)--(5,-3.8900);
\draw[patblue,strand] (6,-3.3700)--(6,-3.8900);
\draw[patblue,strand] (3,-3.3700) .. controls (3,-3.5936) and (4,-3.6664) .. (4,-3.8900);
\draw[patred,strand,front] (4,-3.3700) .. controls (4,-3.5936) and (3,-3.6664) .. (3,-3.8900);
\draw[patred,strand] (1,-3.8900)--(1,-4.4100);
\draw[patblue,strand] (4,-3.8900)--(4,-4.4100);
\draw[patblue,strand] (5,-3.8900)--(5,-4.4100);
\draw[patblue,strand] (6,-3.8900)--(6,-4.4100);
\draw[patblue,strand] (2,-3.8900) .. controls (2,-4.1136) and (3,-4.1864) .. (3,-4.4100);
\draw[patred,strand,front] (3,-3.8900) .. controls (3,-4.1136) and (2,-4.1864) .. (2,-4.4100);
\draw[patred,strand] (1,-4.4100) arc[start angle=180,end angle=360,radius=0.5];
\draw[patblue,strand] (3,-4.4100) arc[start angle=180,end angle=360,radius=1.5];
\draw[patblue,strand] (4,-4.4100) arc[start angle=180,end angle=360,radius=0.5];
\end{scope}
\begin{scope}[shift={(7.1,0)}]
\node[font=\small] at (4.5,4.08) {$T(2,1)\cup A\cup B$};
\draw[patblue,strand] (1,2.03) arc[start angle=180,end angle=0,radius=1.5];
\draw[patgreen,strand] (2,2.03) arc[start angle=180,end angle=0,radius=0.5];
\draw[patblue,strand] (5,2.03) arc[start angle=180,end angle=0,radius=1.5];
\draw[patred,strand] (6,2.03) arc[start angle=180,end angle=0,radius=0.5];
\draw[patink,line width=1.5pt] (1.01208,2.22)--(2.03751,2.22);
\draw[patink,line width=1.5pt] (3.98792,2.22)--(5.01208,2.22);
\draw[patink,line width=1.5pt] (6.96249,2.22)--(7.98792,2.22);
\draw[patink,dash pattern=on 2pt off 1.5pt,line width=.75pt] (2.5,2.03) circle (0.75);
\draw[patink,dash pattern=on 2pt off 1.5pt,line width=.75pt] (2.5,2.03) circle (1.75);
\draw[patink,dash pattern=on 2pt off 1.5pt,line width=.75pt] (6.5,2.03) circle (0.75);
\filldraw[fill=white,draw=patink,line width=.75pt] (1,2.03) circle (.068) node[below=3pt,inner sep=0pt,font=\scriptsize]{1};
\filldraw[fill=white,draw=patink,line width=.75pt] (2,2.03) circle (.068) node[below=3pt,inner sep=0pt,font=\scriptsize]{2};
\filldraw[fill=white,draw=patink,line width=.75pt] (3,2.03) circle (.068) node[below=3pt,inner sep=0pt,font=\scriptsize]{3};
\filldraw[fill=white,draw=patink,line width=.75pt] (4,2.03) circle (.068) node[below=3pt,inner sep=0pt,font=\scriptsize]{4};
\filldraw[fill=white,draw=patink,line width=.75pt] (5,2.03) circle (.068) node[below=3pt,inner sep=0pt,font=\scriptsize]{5};
\filldraw[fill=white,draw=patink,line width=.75pt] (6,2.03) circle (.068) node[below=3pt,inner sep=0pt,font=\scriptsize]{6};
\filldraw[fill=white,draw=patink,line width=.75pt] (7,2.03) circle (.068) node[below=3pt,inner sep=0pt,font=\scriptsize]{7};
\filldraw[fill=white,draw=patink,line width=.75pt] (8,2.03) circle (.068) node[below=3pt,inner sep=0pt,font=\scriptsize]{8};
\node[font=\scriptsize,inner sep=0pt] at (1,.026){1};
\node[font=\scriptsize,inner sep=0pt] at (2,.026){2};
\node[font=\scriptsize,inner sep=0pt] at (3,.026){3};
\node[font=\scriptsize,inner sep=0pt] at (4,.026){4};
\node[font=\scriptsize,inner sep=0pt] at (5,.026){5};
\node[font=\scriptsize,inner sep=0pt] at (6,.026){6};
\node[font=\scriptsize,inner sep=0pt] at (7,.026){7};
\node[font=\scriptsize,inner sep=0pt] at (8,.026){8};
\draw[patblue,strand] (1,-0.2500)--(1,-0.8443);
\draw[patgreen,strand] (2,-0.2500)--(2,-0.8443);
\draw[patblue,strand] (5,-0.2500)--(5,-0.8443);
\draw[patred,strand] (6,-0.2500)--(6,-0.8443);
\draw[patred,strand] (7,-0.2500)--(7,-0.8443);
\draw[patblue,strand] (8,-0.2500)--(8,-0.8443);
\draw[patgreen,strand] (3,-0.2500) .. controls (3,-0.5055) and (4,-0.5887) .. (4,-0.8443);
\draw[patblue,strand,front] (4,-0.2500) .. controls (4,-0.5055) and (3,-0.5887) .. (3,-0.8443);
\draw[patblue,strand] (1,-0.8443)--(1,-1.4386);
\draw[patgreen,strand] (2,-0.8443)--(2,-1.4386);
\draw[patblue,strand] (5,-0.8443)--(5,-1.4386);
\draw[patred,strand] (6,-0.8443)--(6,-1.4386);
\draw[patred,strand] (7,-0.8443)--(7,-1.4386);
\draw[patblue,strand] (8,-0.8443)--(8,-1.4386);
\draw[patblue,strand] (3,-0.8443) .. controls (3,-1.0998) and (4,-1.1830) .. (4,-1.4386);
\draw[patgreen,strand,front] (4,-0.8443) .. controls (4,-1.0998) and (3,-1.1830) .. (3,-1.4386);
\draw[patblue,strand] (1,-1.4386)--(1,-2.0329);
\draw[patgreen,strand] (2,-1.4386)--(2,-2.0329);
\draw[patgreen,strand] (3,-1.4386)--(3,-2.0329);
\draw[patred,strand] (6,-1.4386)--(6,-2.0329);
\draw[patred,strand] (7,-1.4386)--(7,-2.0329);
\draw[patblue,strand] (8,-1.4386)--(8,-2.0329);
\draw[patblue,strand] (5,-1.4386) .. controls (5,-1.6941) and (4,-1.7773) .. (4,-2.0329);
\draw[patblue,strand,front] (4,-1.4386) .. controls (4,-1.6941) and (5,-1.7773) .. (5,-2.0329);
\draw[patblue,strand] (1,-2.0329)--(1,-2.6271);
\draw[patgreen,strand] (2,-2.0329)--(2,-2.6271);
\draw[patgreen,strand] (3,-2.0329)--(3,-2.6271);
\draw[patblue,strand] (4,-2.0329)--(4,-2.6271);
\draw[patred,strand] (7,-2.0329)--(7,-2.6271);
\draw[patblue,strand] (8,-2.0329)--(8,-2.6271);
\draw[patred,strand] (6,-2.0329) .. controls (6,-2.2884) and (5,-2.3716) .. (5,-2.6271);
\draw[patblue,strand,front] (5,-2.0329) .. controls (5,-2.2884) and (6,-2.3716) .. (6,-2.6271);
\draw[patblue,strand] (1,-2.6271)--(1,-3.2214);
\draw[patgreen,strand] (2,-2.6271)--(2,-3.2214);
\draw[patgreen,strand] (3,-2.6271)--(3,-3.2214);
\draw[patblue,strand] (6,-2.6271)--(6,-3.2214);
\draw[patred,strand] (7,-2.6271)--(7,-3.2214);
\draw[patblue,strand] (8,-2.6271)--(8,-3.2214);
\draw[patred,strand] (5,-2.6271) .. controls (5,-2.8827) and (4,-2.9659) .. (4,-3.2214);
\draw[patblue,strand,front] (4,-2.6271) .. controls (4,-2.8827) and (5,-2.9659) .. (5,-3.2214);
\draw[patblue,strand] (1,-3.2214)--(1,-3.8157);
\draw[patgreen,strand] (2,-3.2214)--(2,-3.8157);
\draw[patgreen,strand] (3,-3.2214)--(3,-3.8157);
\draw[patblue,strand] (6,-3.2214)--(6,-3.8157);
\draw[patred,strand] (7,-3.2214)--(7,-3.8157);
\draw[patblue,strand] (8,-3.2214)--(8,-3.8157);
\draw[patblue,strand] (5,-3.2214) .. controls (5,-3.4770) and (4,-3.5602) .. (4,-3.8157);
\draw[patred,strand,front] (4,-3.2214) .. controls (4,-3.4770) and (5,-3.5602) .. (5,-3.8157);
\draw[patblue,strand] (1,-3.8157)--(1,-4.4100);
\draw[patgreen,strand] (2,-3.8157)--(2,-4.4100);
\draw[patgreen,strand] (3,-3.8157)--(3,-4.4100);
\draw[patblue,strand] (4,-3.8157)--(4,-4.4100);
\draw[patred,strand] (7,-3.8157)--(7,-4.4100);
\draw[patblue,strand] (8,-3.8157)--(8,-4.4100);
\draw[patblue,strand] (6,-3.8157) .. controls (6,-4.0713) and (5,-4.1545) .. (5,-4.4100);
\draw[patred,strand,front] (5,-3.8157) .. controls (5,-4.0713) and (6,-4.1545) .. (6,-4.4100);
\draw[patblue,strand] (1,-4.4100) arc[start angle=180,end angle=360,radius=1.5];
\draw[patgreen,strand] (2,-4.4100) arc[start angle=180,end angle=360,radius=0.5];
\draw[patblue,strand] (5,-4.4100) arc[start angle=180,end angle=360,radius=1.5];
\draw[patred,strand] (6,-4.4100) arc[start angle=180,end angle=360,radius=0.5];
\end{scope}
\end{tikzpicture}%
}
\caption{Upper bridge trees and lower tangles in separate
coordinate charts. Equal numbers indicate corresponding
endpoints. The short horizontal edges are tunnels. Each dashed
circle crosses a single tunnel and represents the corresponding
belt circle on the punctured bridge sphere.}
\label{fig:bridgedisks}
\end{figure}

In coordinates $(x,z)$ on the bridge sphere take the punctures
at $(i,0)$, with $z$ directed toward the viewer in the braid
diagram. Draw the upper shadows in $z\ge0$. Near the indicated
endpoints join the two arcs horizontally at $z=0.19$ and
push the tree into the upper ball. The tunnel belts in
Figure~\ref{fig:bridgedisks} are circles with center $(c,0)$
and radius $r$. In tunnel order take
\[
 (c,r)=(1.5,.75),(5.5,.75)\quad\text{and}\quad
       (2.5,.75),(2.5,1.75),(6.5,.75).
\]
Each circle separates the two subtrees obtained by deleting
the specified edge. For the lower bridge disks, draw the bottom
pairings in $z\le0$ and pull the arcs back by $h^{-1}$, where
$h$ is the endpoint motion of the braid word. For $\sigma_i$,
rotate about $(i+\tfrac12,0)$ by $-\pi$ up to radius $.55$,
decreasing the rotation smoothly to zero by radius $.75$.
For a negative letter use the inverse rotation. Apply the
letters of $h$ in the displayed order. Truncate the pulled-back
arcs at the puncture disks and complete each arc along the
corresponding strand tube using the bridge disk. The resulting
curves are the boundaries of the lower bridge disks on the
splitting surface.

The two presentations have three and four bridges, respectively.
For a $t$-bridge link, join the upper bridges by $t-1$ tunnels
forming a tree. Flatten the upper bridges along disjoint bridge
disks, choose the tunnels between consecutive arcs and push the
tunnels slightly into the upper ball. The upper arcs and tunnels
form a boundary-parallel tree. Flattening a regular neighborhood
of the tree to a ball with radial feet at the endpoints identifies
the exterior of the tree in the upper ball with a collar of the
punctured bridge sphere. The exterior of the lower trivial tangle
therefore gives a handlebody of genus $t$, with meridian disks
obtained from the bridge disks. On the link side the tunnels are
one-handles relative to the link tori. The dual two-handles attach
along the tunnel belt circles, giving absolute counts $(1,t,t-1)$
for the link exterior.

Label the upper bridges in tunnel order $J,D_1,D_2$ on the
left and $B,U_1,U_2,A$ on the right. Thus $U_1,U_2$ have
endpoints $14,58$, respectively. Each tunnel gives a two-handle
in the absolute handle decomposition of the link exterior. The
two end disks of the handle on the completed boundary, called
\emph{scars}, lie on the tori of the link components joined by
the tunnel.

On the gluing torus take a disk and two bands about a
meridian--longitude bouquet, with the complementary disk last.
Use the meridian of $J$ first and the longitude of $J$ second,
interchanging meridian and longitude on the $U$ side.
Choose the common center of the first disk away from the
boundary traces of both sets of lower bridge disks, transferred
by the gluing map. The traces consist of finitely many arcs and
circles. Choose the bouquet through the common center and
disjoint from the centers of the scars. Shrinking the scars and
the widths of the bands places all scars on $J$ and $U$ inside
the complementary disk.

Choose the meridional gluing annulus on $D_*$ disjoint from
the scars. The gluing disk, the two bands and the annulus then
lift to the boundaries before attachment of the tunnel two-handles.

Relative to $\partial_oP$, the pair of pants $P$ consists
of an annular collar and one band attached along two arcs of
the inner edge of the collar. The product of the collar with
$I$ thickens the meridional annulus on $D_*$ and can be absorbed
into a boundary collar. The product of the band with $I$ is
a single three-dimensional one-handle. The gluing torus
crossed with an interval relative to both ends contributes
$(0,1,2,1)$. Thus the counts for $R_3$ are
\[
 (1,3,2,0)+(1,4,3,0)+(0,1,2,1)+(0,1,0,0)=(2,9,7,1).
\]
The joining one-handle at the gluing torus cancels one of
the two zero-handles. In the dual decomposition, let $Q$
be the ball given by the complementary disk of the gluing torus
crossed with the joining interval, and let $F$ be the genus-two
boundary collar. The tunnel $JD_1$ has one scar in the
complementary disk on $J$ and the other on $D_*$ outside
the meridional annulus. Hence the dual one-handle joins $Q$
to $F$. Slide the remaining feet off $Q$ along the joining
handle and absorb $Q$ into $F$. In the original decomposition
the corresponding two-handle cancels the unique three-handle.
The counts reduce to $(1,8,6,0)$, giving a genus-eight handlebody
and a compression body obtained from collars on $\partial R_3$
by adding six one-handles.

For the explicit disk systems, start instead with a separate
copy of $P\times I$ with counts $(1,2,0,0)$ and join along
the annulus by a product relative to both ends, contributing
$(0,1,1,0)$. Replacing $(0,1,0,0)$ by the sum of the last two
contributions gives $(3,11,8,1)$. The two joining one-handles
form a tree on the three zero-handles, and the edge $QF$ in
the dual graph is unchanged. After the two tree cancellations
and the cancellation at $QF$ the counts are $(1,9,7,0)$,
giving the genus-nine splitting.
\end{proof}

\begin{proof}[Completion of the proof of Proposition~\ref{prop:patterncounts}]
On each remaining three-torus complete the prescribed meridian
to a unimodular basis and use the other two directions as the
normal frame, as in Figure~\ref{fig:relcap}. The contributions are
\[
\begin{array}{r|ccccc}
 &0&1&2&3&4\\\hline
 O&1&5&7&1&0\\
 03,12&0&2g+2&4g+8&2g+8&2\\
 45&0&3&8&6&1\\
 67&0&1&3&3&1\\
 \text{four caps}&0&0&4&8&4\\\hline
 \text{total}&1&2g+11&4g+30&2g+26&8\\\hline
 g=8&1&27&62&42&8\\
 g=9&1&29&66&44&8
\end{array}
\]
Both alternating sums equal two. The counts give upper bounds
and do not distinguish smooth structures.
\end{proof}

\section{Braided triples of tori}\label{sec:triples}
\label{sec:brunnian}

The two-torus construction of \cite[\S10]{SteinAAY} admits a
three-component variation in which every proper sublink remains
fixed up to isotopy. The aim is to distinguish the triples by the
fundamental groups of the exteriors while keeping the result of
the three surgeries fixed. A commutator of pure braids gives
trivial subbraids on deletion of any strand. The exponent of the
commutator can nevertheless be recovered from the torsion in
$\Gamma_3G/\Gamma_4G$, where $G$ is the exterior group of the
triple.

Let $E$ be a compact connected oriented smooth four-manifold with
boundary a three-torus. Assume $H_1(E;\Z)\cong\Z$ and choose a
peripheral basis $(m,a,b)$ mapping to $(1,0,0)$ in homology.
In particular, $E$ may be the exterior of \emph{any} smoothly
embedded oriented torus in a homotopy four-sphere. The normal
bundle is trivial since the self-intersection is zero.
For a tubular neighborhood $N$ of the torus, Mayer--Vietoris gives
\[
 H_1(\partial N;\Z)\cong H_1(E;\Z)\oplus H_1(N;\Z).
\]
The meridian $m$ generates the kernel of the projection to
$H_1(N;\Z)$ and hence generates $H_1(E;\Z)$. Changing the
normal framing by a map from the torus to $S^1$ adds arbitrary
multiples of $m$ to the two longitudes. Choose the multiples
so that both longitudes vanish in $H_1(E;\Z)$.

Let
\[
  V=D^2\times S^1_u,\qquad N=V\times S^1_v,\qquad
  \Sigma_k=E(m+kb),
\]
where $E(s)$ denotes the filling of $E$ by $N$ with disk slope $s$.
Let $g_0\colon\partial N\to\partial E$ be the linear gluing
map for $\Sigma_0$ taking the outer disk boundary $c$ and the
product circles $u,v$ to $m,\pm a,b$, respectively. Choose
the sign of $a$ so that $g_0$ reverses the boundary orientation.
In the cyclic case $\pi_1E\cong\Z$ of \cite[Definition~3.1]{AkhZ},
the disk relation kills the generator for every $k$, so all the
fillings $\Sigma_k$ are simply connected. If in addition
$\chi(E)=2$, every $\Sigma_k$ is a homotopy four-sphere.
The distinction among the triples below requires only the
homology hypothesis.

\begin{theorem}\label{thm:brunnian}
Fix $k\in\mathbb Z$ and three nonzero integers $n_i$ with
$\sum n_i=k$. There are infinitely many triples of tori in the cap
of $\Sigma_0$ such that every one- or two-component sublink is
isotopic within the cap to parallel copies of the core. Surgery
with disk slopes $p_i+n_iv$, where $p_i$ denotes the positive
meridian of the $i$th torus, gives $\Sigma_k$ by a diffeomorphism
fixed on $E$. The exteriors of the triples have pairwise
nonisomorphic fundamental groups. The same conclusions about the
sublinks and exteriors hold for the triples of surgery cores in
$\Sigma_k$. No component of either triple bounds a smoothly
embedded solid torus disjoint from the remaining two components.
In particular, the coefficients $(1,1,-1)$ realize $\Sigma_1$.
\end{theorem}

\begin{proof}
Let $A=\sigma_1^2$ and $B=\sigma_2^2$ in the three-strand braid
group. For $q\ge2$ let $J_q$ be the closure in $V$ of the pure braid
$\beta_q=(ABA^{-1}B^{-1})^q$. The three components of
$J_q\times S^1_v$ are the required tori. Deleting any strand
makes at least one of the braids $A,B$ trivial. Hence the two
remaining strands form the trivial pure braid by an isotopy
supported away from $\partial V$.

To compute the disk slope after the three surgeries, apply
the construction of \cite[Lemma~10.1]{SteinAAY} to the three
degree-one components of $J_q$. Let
$C=V\setminus\operatorname{int}\nu J_q$. Identify $V$ with
the exterior of the braid axis in $S^3$ so that $u$ is a
meridian of the axis. Then $C$ is a four-component link
exterior, and $u,p_1,p_2,p_3$ freely generate $H_1(C)$.
A punctured meridian disk gives $[c]=\sum [p_i]$. Choose a map
$h\colon C\to\mathbb R/\mathbb Z$ of degrees $0,-n_1,-n_2,-n_3$
on the ordered generators. The prescribed degrees determine an
integral first cohomology class. A representing map can be
chosen linear on each boundary torus and independent of the
normal coordinate in a collar. In particular, the degree on $c$
is $-\sum n_i=-k$. The shear $(x,t)\mapsto(x,t+h(x))$ on
$C\times S^1_v$ takes $p_i+n_iv$ to $p_i$ on each inner
boundary component. The induced linear maps therefore extend
over the three caps, carrying the surgery cores to the original
three tori.

On the outer boundary the shear restricts to
$L(c,u,v)=(c,u,v-kc)$. Let $g_k=g_0\circ L^{-1}$. Then
\[
    (g_k)_*[c]=(g_0)_*([c]+k[v])=m+kb,\qquad g_k\circ L=g_0 .
\]
Thus the extended shear gives a diffeomorphism to $\Sigma_k$
equal to the identity on $E$. The sublink isotopies in the
target cap apply to the images of the surgery cores.

To distinguish the triples for arbitrary $\pi_1E$, the key
observation is that replacing $\pi_1E$ by $H_1(E;\Z)$ preserves
all the lower central quotients of the triple exterior group.
Let $H=\pi_1E$ and let $G_q$ denote the exterior group.
The Seifert--van Kampen theorem gives $G_q$ as the quotient of
\[
       H*(\pi_1(C)\times\langle v\rangle)
\]
by the peripheral identifications $c=m$, $u=a^{\pm1}$, $v=b$
in multiplicative notation.
The exterior of the surgery cores differs from the original
exterior only by boundary collars.

For a group $G$ let $\Gamma_1G=G$ and
$\Gamma_{j+1}G=[G,\Gamma_jG]$. The commutator pairing gives
a surjection
\[
 \bigwedge\nolimits^2(H/[H,H])\longrightarrow
                   \Gamma_2H/\Gamma_3H.
\]
Indeed, modulo $\Gamma_3H$ all commutators are central and
depend bilinearly on the two abelianized classes. Since
$H/[H,H]\cong\Z$, the exterior square vanishes. Consequently
$\Gamma_2H=\Gamma_3H$ and, by induction, $\Gamma_2H=\Gamma_jH$
for all $j\ge2$. Let $\overline G_q$ be the quotient obtained
by replacing $H$ by $H/[H,H]$ in the gluing. The kernel of
$G_q\to\overline G_q$ is normally generated by the image of
$\Gamma_2H$, hence lies in every $\Gamma_jG_q$. Thus
\[
 G_q/\Gamma_jG_q\cong
       \overline G_q/\Gamma_j\overline G_q\qquad(j\ge2).
\]

In $\overline G_q$ the relation $m=c$ eliminates the generator
of $H/[H,H]$, and the other two identifications kill $u,v$.
The circle $u$ is the stable letter of the punctured-disk
bundle $C$. Setting $u=1$ imposes the monodromy relations on
the free group $F=\langle x,y,z\rangle$ of fiber meridians.
Hence
\[
 \overline G_q=\langle x,y,z\mid\beta_q(w)=w,\ w=x,y,z\rangle .
\]
The first two successive quotients of the lower central series
of $G_q$ agree with the corresponding quotients of $F$. The
third quotient is
\begin{equation}\label{eq:brun-torsion}
  \Gamma_3G_q/\Gamma_4G_q
  \cong\mathbb Z^6\oplus(\mathbb Z/q)^2 .
\end{equation}
To prove \eqref{eq:brun-torsion}, use the convention
$[x,y]=xyx^{-1}y^{-1}$ and the Artin action in which $A$
conjugates $x,y$ by $xy$ and fixes $z$, while $B$ conjugates
$y,z$ by $yz$ and fixes $x$. Both automorphisms induce the
identity on the abelianization of $F$. Modulo $\Gamma_3F$,
each automorphism multiplies the generators by central
commutators fixed by both automorphisms. Thus the induced
automorphisms commute on $F/\Gamma_3F$, and the three relators
belong to $\Gamma_3F$.

To compute the images of the relators modulo $\Gamma_4F$,
substitute $x=1+X$, $y=1+Y$, $z=1+Z$ in the ring of
noncommutative power series over $\mathbb Z$ and discard
terms of degree at least four. The leading term of an iterated
commutator is the corresponding Lie bracket, with $[X,Y]=XY-YX$.
The degree-three part identifies $\Gamma_3F/\Gamma_4F$ with
the free abelian group on
\[
 [[U,V],U],\ [[U,V],V]\quad(U<V,\ U,V\in\{X,Y,Z\}),
 \qquad [[Y,Z],X],\ [[X,Y],Z] .
\]
Bilinearity, antisymmetry and the Jacobi identity in the
associated graded group give generation. The six brackets with
a repeated letter have distinct multidegrees. For the last
two brackets the coefficient matrix of the words $YZX,YXZ$
is $\operatorname{diag}(1,-1)$. Hence the eight brackets are
linearly independent over $\mathbb Z$.

The terms of the substitutions for $A,B$ that raise degree by
one are the derivations $D_A,D_B$ given on $(X,Y,Z)$ by
\[
 D_A=([Y,X],[X,Y],0),\qquad D_B=(0,[Z,Y],[Y,Z]).
\]
In the product of the two substitutions and the two inverse
substitutions, the second-order corrections for $A$ and $B$
cancel separately. The part of the commutator raising degree by
two is therefore $D_AD_B-D_BD_A$. Evaluation on the generators
gives
\[
\begin{aligned}
 (D_AD_B-D_BD_A)(X)&=[[Y,Z],X]=YZX-ZYX-XYZ+XZY,\\
 (D_AD_B-D_BD_A)(Y)&=[[Z,X],Y]=ZXY-XZY-YZX+YXZ,\\
 (D_AD_B-D_BD_A)(Z)&=[[X,Y],Z]=XYZ-YXZ-ZXY+ZYX.
\end{aligned}
\]
The sum of the three cubic terms vanishes by the Jacobi
identity. Raising the commutator to the $q$th power multiplies
each cubic term by $q$. Thus the images of the three relators
$\beta_q(w)w^{-1}$, $w=x,y,z$, generate $q$ times the direct
summand spanned by the last two basis elements.
Since $\Gamma_3F/\Gamma_4F$ is central in
$F/\Gamma_4F$, taking the normal closure introduces no further
relations in degree three. Equation~\eqref{eq:brun-torsion}
follows. The exponent of the torsion subgroup determines $q$
independently of any marking of the tori.

For the exterior group $P$ of any two components, the same
argument with the trivial two-strand braid gives
\[
             P/\Gamma_jP\cong F_2/\Gamma_jF_2\qquad(j\ge2),
\]
where $F_2$ is free of rank two. For the surgery cores the
outer gluing $g_k$ still sends $c,u,v$ to $1,0,0$ in $H_1(E;\Z)$,
so the calculation applies to both sets of sublinks.
For the full triple the relators lie in $\Gamma_3F$, so
$\Gamma_2G_q/\Gamma_3G_q$ has rank three, and
\eqref{eq:brun-torsion} gives rank six for
$\Gamma_3G_q/\Gamma_4G_q$. Proposition~\ref{prop:solid} below now
excludes a solid torus bounded by one component and disjoint
from the other two.
\end{proof}

\subsection{An absolute product presentation for the three surgeries}
\label{sec:brunhandles}
In the unknotted case of Theorem~\ref{thm:brunnian}, an
absolute handle decomposition can be given directly from the
braid. Keeping the three inner caps separate makes explicit
the dependence of the attaching maps on $q$ and on the three
surgery coefficients before replacing the three caps by a
single cap.

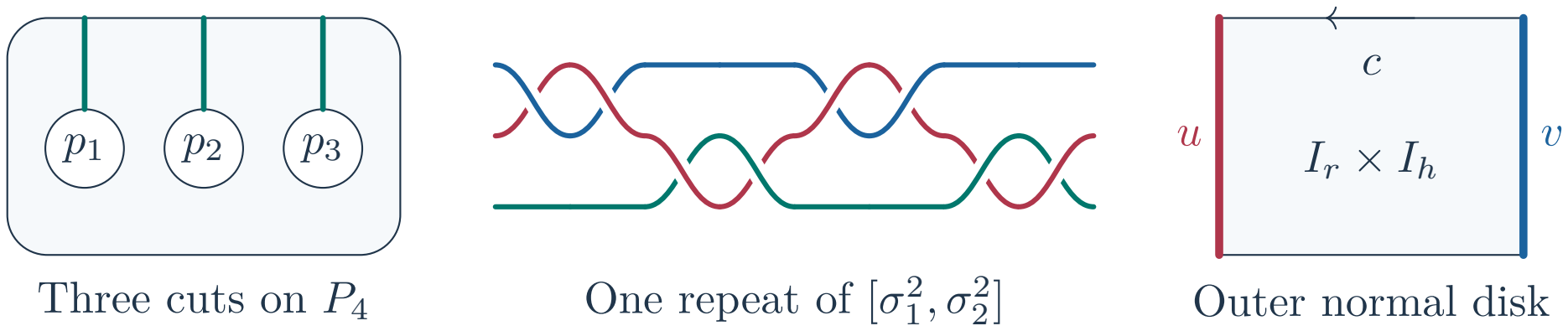
\begin{figure}[htbp]
\centering
\begin{tikzpicture}[x=1cm,y=1cm,font=\small,draw=hink,text=hink,
 line cap=round,line join=round]
\begin{scope}
 \draw[fill=hblue!4,rounded corners=9pt] (0,0) rectangle (3.1,1.87);
 \foreach \x/\i in {.61/1,1.55/2,2.49/3}{
   \draw[fill=white] (\x,.84) circle (.31);
   \node at (\x,.84) {$p_{\i}$};
   \draw[hteal,line width=1.25pt] (\x,1.15)--(\x,1.87);
 }
 \node at (1.55,-.36) {Three cuts on $P_4$};
\end{scope}
\begin{scope}[shift={(3.85,.94)},x=.59cm,y=.56cm]
\draw[hteal,line width=1.15pt] (0,-1) .. controls (0.42,-1) and (0.58,-1) .. (1,-1);
\draw[hred,line width=1.15pt] (0,0) .. controls (0.42,0) and (0.58,1) .. (1,1);
\draw[hblue,preaction={draw=white,line width=4.4pt,line cap=butt},line width=1.15pt] (0,1) .. controls (0.42,1) and (0.58,0) .. (1,0);
\draw[hteal,line width=1.15pt] (1,-1) .. controls (1.42,-1) and (1.58,-1) .. (2,-1);
\draw[hblue,line width=1.15pt] (1,0) .. controls (1.42,0) and (1.58,1) .. (2,1);
\draw[hred,preaction={draw=white,line width=4.4pt,line cap=butt},line width=1.15pt] (1,1) .. controls (1.42,1) and (1.58,0) .. (2,0);
\draw[hblue,line width=1.15pt] (2,1) .. controls (2.42,1) and (2.58,1) .. (3,1);
\draw[hteal,line width=1.15pt] (2,-1) .. controls (2.42,-1) and (2.58,0) .. (3,0);
\draw[hred,preaction={draw=white,line width=4.4pt,line cap=butt},line width=1.15pt] (2,0) .. controls (2.42,0) and (2.58,-1) .. (3,-1);
\draw[hblue,line width=1.15pt] (3,1) .. controls (3.42,1) and (3.58,1) .. (4,1);
\draw[hred,line width=1.15pt] (3,-1) .. controls (3.42,-1) and (3.58,0) .. (4,0);
\draw[hteal,preaction={draw=white,line width=4.4pt,line cap=butt},line width=1.15pt] (3,0) .. controls (3.42,0) and (3.58,-1) .. (4,-1);
\draw[hteal,line width=1.15pt] (4,-1) .. controls (4.42,-1) and (4.58,-1) .. (5,-1);
\draw[hblue,line width=1.15pt] (4,1) .. controls (4.42,1) and (4.58,0) .. (5,0);
\draw[hred,preaction={draw=white,line width=4.4pt,line cap=butt},line width=1.15pt] (4,0) .. controls (4.42,0) and (4.58,1) .. (5,1);
\draw[hteal,line width=1.15pt] (5,-1) .. controls (5.42,-1) and (5.58,-1) .. (6,-1);
\draw[hred,line width=1.15pt] (5,1) .. controls (5.42,1) and (5.58,0) .. (6,0);
\draw[hblue,preaction={draw=white,line width=4.4pt,line cap=butt},line width=1.15pt] (5,0) .. controls (5.42,0) and (5.58,1) .. (6,1);
\draw[hblue,line width=1.15pt] (6,1) .. controls (6.42,1) and (6.58,1) .. (7,1);
\draw[hred,line width=1.15pt] (6,0) .. controls (6.42,0) and (6.58,-1) .. (7,-1);
\draw[hteal,preaction={draw=white,line width=4.4pt,line cap=butt},line width=1.15pt] (6,-1) .. controls (6.42,-1) and (6.58,0) .. (7,0);
\draw[hblue,line width=1.15pt] (7,1) .. controls (7.42,1) and (7.58,1) .. (8,1);
\draw[hteal,line width=1.15pt] (7,0) .. controls (7.42,0) and (7.58,-1) .. (8,-1);
\draw[hred,preaction={draw=white,line width=4.4pt,line cap=butt},line width=1.15pt] (7,-1) .. controls (7.42,-1) and (7.58,0) .. (8,0);
\node at (4,-2.32) {One repeat of $[\sigma_1^2,\sigma_2^2]$};
\end{scope}
\begin{scope}[shift={(9.56,0)}]
 \draw[fill=hblue!4] (0,0) rectangle (2.4,1.87);
 \draw[hred,line width=1.8pt] (0,0)--(0,1.87);
 \draw[hblue,line width=1.8pt] (2.4,0)--(2.4,1.87);
 \node[hred,left] at (0,.94) {$u$};
 \node[hblue,right] at (2.4,.94) {$v$};
 \draw[->,hink] (1.54,1.87)--(.84,1.87);
 \node at (1.2,1.5) {$c$};
 \node at (1.2,.75) {$I_r\times I_h$};
 \node at (1.2,-.36) {Outer normal disk};
\end{scope}
\end{tikzpicture}
\caption{The middle panel shows the braid from left to right.
For a positive generator the upper incoming strand passes over
the lower strand. The colored vertical edges in the right panel
indicate the disjoint intervals of the outer meridian along which
the $u$- and $v$-circles are compressed.}
\label{fig:producthandles}
\end{figure}

Let $P_4$ be a disk with the interiors of three smaller disks
removed. Cutting $P_4$ along the three disjoint arcs in
Figure~\ref{fig:producthandles} gives a disk and specifies three
bands for reconstructing $P_4$. Let $\phi_q$ be the return
map of the point motion $[\sigma_1^2,\sigma_2^2]^q$. Choose
the radii sufficiently small to allow translation of slightly
enlarged disks along the three strands without rotation or
intersection. Extend the translations to an ambient isotopy
fixed near the outer boundary. Since the braid is pure, each
enlarged disk returns by the identity. Thus $\phi_q$ is the
identity on collars of all four boundary circles. The translations
specify the product longitudes of the three inner tori.

To construct the braid exterior $C$, thicken $P_4$ over a
short interval in $S^1_u$. Attach the product of $P_4$ with the
complementary interval by the identity at one end and $\phi_q$
at the other. Relative to the two ends of the complementary
interval, the disk gives a one-handle and each band gives a
two-handle with core the product of the band core and the
interval. The attaching regions at the two ends are the original
band and the image under $\phi_q$, including the full width of
the band. The handle counts for $C$ are $(1,4,3)$ in indices
$0,1,2$. For the product with $S^1_v$, use a short interval
followed by the complementary interval relative to both ends,
with both identifications given by the identity. Each handle
of index $j$ in $C$ contributes a handle of index $j$ and a
handle of index $j+1$ in $C\times S^1_v$. The resulting counts
are $(1,5,7,3,0)$. At the $i$th inner torus use
\eqref{eq:capchart} with $(m,a,b,k)$ replaced by
$(p_i,\lambda_i,v,n_i)$, where $\lambda_i$ denotes the product
longitude of the $i$th component of $J_q$. Complete each cap
using the two arcs and the four-handle in Figure~\ref{fig:relcap}.

For the outer torus, take the equatorial torus in $S^3$ with
normal rectangle $I_r\times I_h$, where $r$ is the normal
coordinate in $S^3$ and $h$ is the height in $S^4$. Use the
product marking $(m,a,b)=(c,\pm u,v)$, with the sign chosen
as in Theorem~\ref{thm:brunnian}. Removing
an open collar of the torus from $S^3$ leaves the solid tori
$D^2_u\times S^1_v$ and $S^1_u\times D^2_v$. Attach the
products of the two solid tori with $I_h$ along the left and
right vertical edges, respectively, using the indicated
product coordinates. The product of each disk relative to the
boundary with the vertex and edge of the complementary circle
gives a two-handle and a three-handle after thickening by $I_h$.
The complementary circle direction and the height direction
specify the framing. Each remaining boundary component is $S^3$,
since the two solid tori are joined along $T^2\times I_r$ with
meridians meeting once. Attach the two hemispherical four-balls.
The total handle counts are
\[
 (1,5,7,3,0)+3(0,0,1,2,1)+(0,0,2,2,2)
        =(1,5,12,11,5).
\]
The alternating sum is two. Varying $q$ changes the images of
the bands under the return map and leaves the attachments along
the outer boundary fixed. In the product marking, $b=v$ is the
product longitude of $D^2_u\times S^1_v$. Hence the solid
torus case of Proposition~\ref{prop:period-two} gives
$\Sigma_k\cong\Sigma_0=S^4$ for every $k$. By
Theorem~\ref{thm:brunnian}, every resulting presentation gives
$S^4$.

\subsection{The polygon and fourth companion fillings}
\label{sec:fourth-braid}
Two applications of Theorem~\ref{thm:brunnian} involve
$X_{5,7}$. In the first application a braid in a polygon cap
changes the polygon filling. In the second, a braid in a
companion cap supplies the last surgery leading to $X_{5,7}$.

\smallskip\noindent\emph{The polygon cap.}
Restore all four companion tubes with coefficients $(-2,8,-3,12)$
and omit the cap on polygon
$0$. Let $E_{\rm pol}$ denote the resulting exterior, as in
\cite[\S9.1]{SteinAAY}. Let $m$ be the positive polygon circuit and
let $a,b$ be the ordered torus coordinates at the initial
interface of the circuit, with signs chosen according to the
orientation.

\begin{corollary}\label{cor:polygon-triples}
For each $k\in\Z$ the filling
$Z_k=E_{\rm pol}(m+kb)$ is a homotopy sphere with a product
handle presentation having counts $(1,27,62,42,8)$.
For every $k$, surgery on each of infinitely many triples of
tori in $X_{5,7}$ gives $Z_k$. The corresponding one- and
two-component sublinks are isotopic, and the exterior groups of
the triples are pairwise nonisomorphic. The zero filling is
$Z_0=X_{5,7}$.
\end{corollary}
\begin{proof}
In the exterior $\widehat R$ of Theorem~\ref{main:drill},
fill the four companion boundaries with the prescribed slopes
and cap polygons $1,2,3$. By Proposition~\ref{prop:free}, the
seven disk relations kill precisely the seven corresponding
free generators. Hence $\pi_1E_{\rm pol}\cong\Z$ is generated
by $m$, with $a,b$ trivial. Theorem~\ref{main:drill} gives the
homotopy sphere assertion. The handle counts follow from
Proposition~\ref{prop:patterncounts}.
Theorem~\ref{thm:brunnian} applies, for example, with
$(n_1,n_2,n_3)=(d,d,k-2d)$ and $d>|k|+1$.
\end{proof}

The coefficients $(-2,8,-3,12)$ determine the two companions.
After the companions have been fixed, $k$ determines the
slope of the polygon filling, and $q$ distinguishes the triples
realizing the same surgery from $Z_0$ to $Z_k$. In particular,
the choice of $q$ alone gives no identification of $Z_k$ with
the filling in \cite[Corollary~10.3]{SteinAAY}. A diffeomorphism
of exteriors taking $m+kb$ to $\pm(3z-\delta)$ would extend
to a diffeomorphism of the filled pairs carrying core to core.
Preserving a disk slope need not preserve a full boundary
parametrization. Conversely, a diffeomorphism of closed
manifolds need not preserve the chosen core. In the exterior
of \cite[\S9.1]{SteinAAY}, the classes $\mu$ and $\delta-4z$
vanish in first homology. Hence the image of
$z+r\mu+s(\delta-4z)$ determines neither $r$ nor $s$.

\smallskip\noindent\emph{The fourth companion cap.}
Let $E$ be the exterior following Example~\ref{ex:57}, with
$(m,a,b)=(\mu,\theta,\lambda)$ at $B_1$. In the fourth cap
of $R[-2,8,-3,0]$ take the triple of
Theorem~\ref{thm:brunnian} with $(n_1,n_2,n_3)=(4,4,4)$.
Since $h$ has degree $-12$ on $c$, the gluing $g_0\circ L^{-1}$
sends $c$ to $\mu+12\lambda$. Thus for every $q\ge2$ the three
surgeries give
\[
       R[-2,8,-3,0]\ \longrightarrow\
       R[-2,8,-3,12]\cong X_{5,7}
\]
relative to $E$. The three inner boundary components surround
the braided tori inside the fourth cap. The trace estimate in
Part~II \cite[\S7.2, (7.4)]{PartII} concerns the outer boundary
of the cap, with disk slope $\mu+12\lambda$.

\subsection{A restriction on solid tori}\label{sec:solid}
The solid torus obstruction uses only the quotients modulo
the fourth terms of the lower central series. A solid torus
disjoint from two components would introduce a single commutator
relation when the third component is removed.

\begin{proposition}\label{prop:solid}
Let $L=L_1\sqcup L_2\sqcup L_3$ be a triple of disjoint tori
in a connected oriented four-manifold, and let $G$ be the
fundamental group of the exterior of $L$.
Suppose every two-component exterior group $P$ satisfies
$P/\Gamma_4P\cong F_2/\Gamma_4F_2$ and
\[
 \operatorname{rank}(\Gamma_2G/\Gamma_3G)=3,\qquad
 \operatorname{rank}(\Gamma_3G/\Gamma_4G)<7 .
\]
No $L_i$ bounds a smoothly embedded solid torus disjoint from
the other two components, even after puncturing the ambient
manifold away from $L$ and attaching a Euclidean end.
\end{proposition}
\begin{proof}
Puncturing and attaching a Euclidean end preserve the fundamental
groups of all the complements by the Seifert--van Kampen theorem.
Fix $i$, let $Y$ be the complement of the other two components,
and let $P=\pi_1Y$.
Suppose $L_i$ bounds a smoothly embedded solid torus in $Y$.
Extend the solid torus slightly across $L_i$ and thicken the
extended solid torus along the trivial normal line bundle.
Rounding the corners gives a neighborhood pair
\[
             (U,L_i)\cong S^1\times(D^3,C),
\]
where $C$ is a round circle in the interior of a disk in $D^3$.
The inclusion $\partial U\to U$ induces an isomorphism on
fundamental groups, so $\pi_1(Y\setminus\Int U)\cong\pi_1 Y$.
The image of a generator of $\pi_1(\partial U)$ and the
meridian $z$ of $C$ form a basis of
$\pi_1(U\setminus L_i)\cong\Z^2$. Let $w\in P$ be the image
of the same boundary generator in $\pi_1(Y\setminus\Int U)$.
The Seifert--van Kampen theorem gives
\[
       G\cong(P*\langle z\rangle)/
                  \langle\!\langle [z,w]\rangle\!\rangle .
\]
The image of $\Gamma_4P$ lies in $\Gamma_4G$. Thus in computing
$G/\Gamma_4G$ first replace $P$ by
$P/\Gamma_4P\cong F_2/\Gamma_4F_2$. Let $x,y$ freely generate
$F_2$ and choose a word $w(x,y)$ representing the image of $w$.
For the free group $F=\langle x,y,z\rangle$, the relations in
$\Gamma_4F_2$ already lie in $\Gamma_4F$. Consequently
\[
 G/\Gamma_4G\cong
 (F/\Gamma_4F)/\langle\!\langle[z,w(x,y)]\rangle\!\rangle .
\]

Modulo $\Gamma_3F$, the relator represents $z\wedge[w]$ in
$\bigwedge^2\Z^3$. A nonzero class $[w]$ in the span of $x,y$
would reduce the rank in degree two from three to two. Thus the
relator lies in $\Gamma_3F$, and the normal closure modulo
$\Gamma_4F$ is cyclic and central. Since $\Gamma_3F/\Gamma_4F$
has rank eight, the degree-three quotient of $G$ has rank at
least seven, a contradiction.
\end{proof}

For triples in a punctured homotopy four-sphere, the solid
torus obstruction precludes a simultaneous Lagrangian realization.
Let $W=\Sigma\setminus\Int B^4$ for a coordinate ball in a
smooth oriented homotopy four-sphere $\Sigma$. Identify a collar
of $\partial W$ with the shell $1-\epsilon<|z|\le1$ in
$\mathbb C^2$ by an orientation-preserving diffeomorphism.
A form on $W$ is \emph{standard on the outer collar} if the
form agrees with $dx_1\wedge dx_2+dx_3\wedge dx_4$ on a
smaller shell, in the usual real coordinates.

\begin{corollary}\label{cor:no-lagrangian}
Let $L\subset\Int W$ be one of the triples of
Theorem~\ref{thm:brunnian}, including the case of a triple
of surgery cores. No symplectic form on $W$ standard on the
outer collar makes all three components of $L$ Lagrangian.
\end{corollary}
\begin{proof}
Attach the standard exterior of a ball along the outer collar.
The second cohomology of the completion vanishes, so the
symplectic form is exact and the completion is minimal.
The standard-at-infinity theorem of Gromov and McDuff
\cite[Theorem~0.2]{Wendl} identifies the completion
symplectically with standard $\mathbb R^4$. By C\^ot\'e and
Dimitroglou Rizell \cite[Proposition~4.1]{CDR}, every finite
collection of pairwise disjoint Lagrangian tori in
$\mathbb R^4$ contains a torus bounding a smooth solid torus
disjoint from the remaining components. Proposition~\ref{prop:solid}
excludes such a solid torus for $L$. No monotonicity assumption
on the tori is necessary.
\end{proof}

\section{Applications to families of homotopy four-spheres}
\label{sec:conditional}

The Stein construction allows several surgery descriptions
to be realized along one irreducible homology sphere. In
particular, a comparison of two members of the companion
family can be made with one Stein piece fixed on one side
and the gluing map arbitrary.

\begin{corollary}\label{cor:stein-surgery}
Fix $r\ge2$ and prescribe integers $u_{ab},v_{ab}$ for
$1\le a<b\le r$. There are an irreducible integral homology
three-sphere $Y$ and $r$ infinite families of contractible
Stein fillings $P_{a,i}$ of $Y$, $i\in\Z$, with a fixed
contact structure in each family. All the fillings are
pairwise absolutely exotic. For $a<b$ and every $i,j$,
\[
        P_{a,i}\cup_g(-P_{b,j})\cong X(u_{ab},v_{ab})
\]
for every orientation-preserving boundary identification $g$.
\end{corollary}
\begin{proof}
By Theorem~\ref{main:drill}, every $X(u_{ab},v_{ab})$ is
a homotopy four-sphere. Apply Theorem~\ref{cor:contactarray}
with $\Sigma_{ab}=X(u_{ab},v_{ab})$.
\end{proof}

For example, take $r=3$, prescribe $X_*$ for the pair $(1,2)$
and $X_{5,7}$ for $(1,3)$, and fix $P_{1,0}$. Gluing to any
member of the second family gives $X_*$, and gluing to any
member of the third gives $X_{5,7}$. The choice of the sphere
for $(2,3)$ remains free within the companion family.

\subsection{A conditional application}
The preceding construction requires no distinction among
the smooth types of the prescribed spheres. An infinite
family of distinct smooth types would give an additional
conclusion about compression disks. For a related conditional
application to projective planes, see Akhmedov and Park
\cite{AP}.

Let $X_i=X(K(p_i),K(q_i))$ denote a sequence satisfying all
the restrictions of \cite[Theorem~1.1 and Proposition~3.3]{Kh}
and the sequence requirements for connected sums in
\cite{Monoid}. Use the polygon markings of \cite{Kh}, including
the straightening paths of Section~\ref{sec:pattern}.

\begin{corollary}\label{cor:outside}
Assume the nonstandardness of the $X_i$ announced in
\cite{Kh} and the separation of connected sums over disjoint
index sets announced in \cite{Monoid}, with at least one sum
nonempty.
Then infinitely many pairwise nondiffeomorphic exotic four-spheres
admit the handle descriptions of Section~\ref{sec:patternhandles}.
Every finite selection admits simultaneous Stein splittings
along one irreducible boundary as in Theorem~\ref{main:stein}.
At least one of the four specified longitudes in $R$
has no smoothly embedded compression of framing difference
$0$ or $\pm1$. For each individual sphere,
Corollary~\ref{cor:contact-two} gives infinitely many choices
of either contractible Stein piece.
\end{corollary}
\begin{proof}
Let $u_i=(p_i-1)/2$ and $v_i=(q_i-1)/2$ in \eqref{eq:family}.
Distinct singleton sets are disjoint, so the separation
hypothesis distinguishes the corresponding oriented spheres.
Each unoriented diffeomorphism type contains at most two
oriented types. Hence an infinite subsequence remains pairwise
nondiffeomorphic after forgetting orientation.
Theorem~\ref{main:drill} gives the handle counts. The obstruction
to compression follows from Proposition~\ref{prop:fourcompression}
applied to two distinct members. The assertions on Stein pieces
follow from Theorem~\ref{main:stein} and
Corollary~\ref{cor:contact-two}.
\end{proof}

The conditions of \cite[Proposition~3.3]{Kh} require a common
odd prime $\ell$ such that $\ell^i$ divides both $p_i-1$ and
$q_i-1$. Since $\gcd(5-1,7-1)=2$, the pair $(5,7)$ cannot
occur in the prescribed sequence. The prime-selection argument
therefore gives no conclusion about the smooth type of
$X_{5,7}$.

\section*{AI disclosure}
This paper continues the four authors' joint work on contractible
fillings and braided surface bundles~\cite{AAPY}. The Stein splittings
build on the work of Akbulut, Akhmedov and Y{\i}ld{\i}z on absolutely
exotic Stein domains~\cite{SteinAAY}. Akhmedov and Park's work on
braided tori goes back to their 2007 preprint~\cite[\S3]{APodd},
in which they used a two-strand braid to construct a torus in $T^4$.
The surgery constructions also draw on Akhmedov's work on torus
exteriors and braided multisections~\cite{AkhZ,AkhStein} and on
more recent work of Akhmedov and Park on circle surgery and
braided tori~\cite{AP,APBraided}.

The authors used ChatGPT (OpenAI) to help draft the manuscript,
prepare the figures, revise the exposition, and check the references.
All mathematical ideas developed in this paper are due to the authors,
who take full responsibility for its contents.

\end{document}